\documentclass[11pt,reqno]{article}
\usepackage{pifont}
\usepackage{amsmath}
\usepackage{mathrsfs}
\usepackage{amsfonts,bm}
\usepackage{amsthm}
\usepackage{epsfig}
\usepackage[]{harpoon}
\usepackage[active]{srcltx}
\usepackage{indentfirst,latexsym}
\usepackage{psfrag}
\usepackage[]{amssymb}
\usepackage{cite}
\newcommand{\new}{\newcommand*}\new{\rnew}{\renewcommand*}
\new{\newe}{\newenvironment*}\new{\stl}{\setlength}
\stl{\textwidth}{155mm}\stl{\textheight}{22cm}\stl{\headheight}{0cm}
\stl{\topmargin}{0cm}\stl{\oddsidemargin}{0.5cm}\stl{\evensidemargin}{0cm}
\rnew{\arraystretch}{0.9}\rnew{\baselinestretch}{0.89}
\renewcommand{\thefootnote}{\ding{73}}
\newtheorem{thm}{Theorem}

\newtheorem{lem}{Lemma}[section]
\newtheorem{prop}{Proposition}

\newtheorem{rem}{Remark}

\newcommand{\eps}{\varepsilon}

\newcommand{\dps}{\displaystyle}

\newcommand{\fr}{\frac}

\newcommand{\pa}{\partial}

\numberwithin{equation}{section}
\newe{keywords}
   {\begin{quote}{\bf Keywords:}}
      {\end{quote}}
\newe{AMS}
   {\begin{quote}{\bf MSC subject classification 2020:}}
      {\end{quote}}
\newe{MSC}{\vspace*{5mm}
    {\noindent\it Mathematics Subject Classification(2020):}}{}
\new{\sect}[1]{\section{#1}\setcounter{equation}{0}
 \setcounter{thm}{0}\setcounter{lmm}{0}\setcounter{rmk}{0} }

\begin{document}
%% ==================== Title =======================================

\title{ Global self-similar rarefaction-wave interactions with vacuum for the two-dimensional relativistic Euler equations}

\author{ Yanbo Hu$^{a}$,\ \ Yinghui Zhang$^{b}$
\\{\small \it $^{a}$School of Science, Zhejiang University of Science and Technology, Hangzhou 310023, PR China}
\\{\small \it $^{b}$School of Mathematics and Statistics, Guangxi Normal University, Guilin 541004, PR China}}

\rnew{\thefootnote}{\fnsymbol{footnote}}

\footnotetext{ Email addresses: yanbo.hu@hotmail.com (Y. Hu), yinghuizhang@mailbox.gxnu.edu.cn (Y. Zhang). }

\date{}

\maketitle
%%========================= abstract ==================================
\begin{abstract}
We construct global self-similar solutions of two-dimensional Riemann problems for the isentropic relativistic Euler equations,
in the presence of rarefaction-wave interaction and vacuum.  The analysis relies on a novel pseudo-Bernoulli law for irrotational self-similar relativistic flows. With this law and the associated characteristic decompositions in the angle variables, we obtain uniform bounds, up to vacuum, for the angles and the characteristic derivatives of the sound speed.
Under suitable restrictions on the adiabatic exponent and the Riemann data, and for sufficiently small dimensionless relativistic parameters, we prove two global existence theorems. Specifically, for a polytropic gas expanding from a wedge into vacuum, we establish the existence of a unique smooth solution up to a Lipschitz vacuum boundary. In this scenario, the gas-side velocity satisfies the kinematic condition, and the gradient of the squared sound speed vanishes at vacuum. Furthermore, for the bi-symmetric interaction of four rarefaction waves, we construct a global bounded self-similar weak solution that is classical in each gas region and continuous across their common boundaries. Notably, the central vacuum region is rigorously enclosed by a rectifiable Jordan curve.
\end{abstract}

\begin{keywords}
Relativistic Euler equations, two-dimensional Riemann problem, interaction of rarefaction waves, vacuum, characteristic decomposition
\end{keywords}

\begin{AMS}
35L65, 35Q31, 35R35, 35L80
\end{AMS}

\tableofcontents

%%$$$$$$$$$$$$$$$$$$$$$$$$$$$$$$$$ section 1 %$$$$$$$$$$$$$$$$$$$$$$$$$$$$$$$
\section{Introduction}\label{S1}

The interaction of rarefaction waves and the formation of vacuum
are fundamental problems in the theory of multidimensional
compressible flows. While substantial progress has been made for
the classical Euler equations, much less is understood about the
corresponding self-similar solutions of the relativistic Euler
equations. In particular, it is not clear how the characteristic
decomposition method developed for classical gas dynamics can be
adapted to relativistic flows in a manner that remains effective
near vacuum. The purpose of this paper is to address this difficulty
and to construct global self-similar solutions for two representative
two-dimensional Riemann problems: the expansion of a wedge of gas
into vacuum and the bi-symmetric interaction of four planar
rarefaction waves.

We consider the two-dimensional isentropic relativistic Euler
equations in Minkowski spacetime (see, e.g., \cite{JChen1, Pant1, ST}),

\begin{align}\label{1.1}
\left\{
\begin{array}{l}
\dps  \bigg(\fr{\rho+\eps p}{1-\eps|\boldsymbol{u}|^2}-\eps p\bigg)_t +\bigg(\fr{\rho+\eps p}{1-\eps|\boldsymbol{u}|^2}u\bigg)_x+\bigg(\fr{\rho+\eps p}{1-\eps|\boldsymbol{u}|^2}v\bigg)_y=0,
\\[12pt]
\dps  \bigg(\fr{\rho+\eps p}{1-\eps|\boldsymbol{u}|^2}u\bigg)_t +\bigg(\fr{\rho+\eps p}{1-\eps|\boldsymbol{u}|^2}u^2+p\bigg)_x+\bigg(\fr{\rho+\eps p}{1-\eps|\boldsymbol{u}|^2}uv\bigg)_y=0,
\\[12pt]
\dps  \bigg(\fr{\rho+\eps p}{1-\eps|\boldsymbol{u}|^2}v\bigg)_t +\bigg(\fr{\rho+\eps p}{1-\eps|\boldsymbol{u}|^2}uv\bigg)_x +\bigg(\fr{\rho+\eps p}{1-\eps|\boldsymbol{u}|^2}v^2+p\bigg)_y=0,
\end{array}
\right.
\end{align}
where $\rho$ is the mass-energy density, $p=p(\rho)$ is the
pressure, $\boldsymbol u=(u,v)$ is the fluid velocity, and
$\varepsilon=1/c^2$ with $c$ the speed of light. The first
equation expresses conservation of energy, while the other
two express conservation of momentum. We adopt the polytropic
equation of state

\begin{align}\label{1.2}
p(\rho)=\fr{1}{\gamma}\rho^{\gamma},
\end{align}
where $\gamma>1$ is the adiabatic exponent. The admissible
physical state space is
\[
 \Pi=\left\{(\rho,\boldsymbol u):\
 0\leq\rho<\rho^*,\quad
 |\boldsymbol u|<\frac{1}{\sqrt{\varepsilon}}\right\},
\]
where $\rho^*$ is determined by $p'(\rho^*)=1/\varepsilon$.
In particular, both the fluid velocity and the sound speed
are subluminal in the gas region. In the Newtonian limit
$\varepsilon\to0$, system \eqref{1.1} formally reduces to
the classical isentropic Euler equations in two space dimensions,

\begin{align}\label{1.3}
\left\{
\begin{array}{l}
\dps  \rho_t +(\rho u)_x+(\rho v)_y=0,
\\[5pt]
\dps (\rho u)_t+(\rho u^2+p)_x+(\rho uv)_y=0, \\[5pt]
\dps (\rho v)_t +(\rho uv)_x+(\rho v^2+p)_y=0.
\end{array}
\right.
\end{align}

\subsection{Background and analytical difficulties}

\paragraph{The classical theory.}
The interaction of two-dimensional rarefaction waves has been studied for a long time. Early results on the expansion of a gas into vacuum include the explicit solutions of Suchkov \cite{Suc} and the geometric analysis of Mackie \cite{Mac}. Motivated by the analysis of degenerate Goursat problems for the pressure-gradient system \cite{Dai}, Li \cite{Li} investigated global interactions of rarefaction waves in the hodograph plane. Li, Zhang and Zheng \cite{LZZ} then developed characteristic decomposition identities for the classical Euler equations. These identities became a basic tool for the later analysis of rarefaction waves.

The following three papers are particularly relevant to the present work. Li and Zheng \cite{Li-Zheng1} constructed classical self-similar solutions for the interaction of two arbitrary planar rarefaction waves, including the expansion of a wedge of gas into vacuum. Their argument combines a hodograph transformation with a phase-space analysis, and the solution is then recovered in the self-similar plane. In \cite{Li-Zheng2}, they constructed global solutions for the interaction of four sufficiently strong planar rarefaction waves with two reflection symmetries. The resolution of successive
interactions, including those between simple waves, is essential
to this four-wave construction. Later, following the direct approach of Chen and Zheng \cite{CZ}, Li, Yang and Zheng \cite{LYZ} derived characteristic decompositions for the sound speed and the characteristic angles. With these decompositions, binary interactions of rarefaction waves can be treated directly in the self-similar plane. These three works are the starting point of our analysis.
Related results on the interaction of rarefaction waves and simple waves can be found in \cite{Li-Xiao,Lai-Sheng2,Chen-Qu,Lai-Sheng1,Lai-Sheng4,Sheng-You}. Further applications of characteristic decomposition methods are given in \cite{Hu,HGQ,Hu-Li1,Lai-Sheng3,Lim,SWZ}.
In addition, there are also a series of results on the shock reflection and diffraction problems, see among others \cite{BCF, CF1, CF2, CFX1, CFX2, SChen, EL}.

\paragraph{The relativistic theory.}
The mathematical theory of the relativistic Euler equations has developed substantially in the study of one-dimensional Riemann problems \cite{CL1,CL2,JChen1,JChen2,MM}, smooth solutions and singularity formation \cite{ABZ,AZ,RZ}, and weak solutions \cite{CCF,CS,FP,Pant2,ST}; see also \cite{CL1,CS} for alternative formulations of the equations. Self-similar flows with radial symmetry have been analyzed in \cite{HLM,Lai1,Lai2}, and global smooth flows for non-isentropic Chaplygin gases with spherical symmetry in \cite{Lei}. In several space dimensions, local well-posedness and finite-time breakdown have been studied in \cite{MU1,MU2,GL,PS,Wei,Chr,DS}, while self-similar implosion has been investigated in \cite{Shao}. The relativistic vacuum free-boundary problem has also received considerable attention; see \cite{Oli,HSS,JLM,DIT,Miao,DHL}.

For two-dimensional steady relativistic flows, characteristic decomposition methods have already been used to analyze rarefaction waves and sonic degeneracy \cite{FGHY,Lai-Shen}. The standard steady Bernoulli law plays an essential role in those analyses. The problems considered in this paper are unsteady and self-similar, and the vacuum boundary has to be determined together with the flow. The steady Bernoulli law and the characteristic decompositions for the classical self-similar Euler equations therefore cannot be applied directly.
A further difficulty appears in the estimates. A regular perturbation of the classical characteristic estimates is not sufficient for the global construction. Even when the relativistic correction is small, a small error in the characteristic angular equations may be amplified by division by the sound speed and produce a logarithmically divergent bound as the sound speed tends to zero. This difficulty is particularly acute near the angle at which the leading angular coefficient vanishes. To the best of our knowledge, a closed self-similar formulation for these unsteady relativistic problems, together with characteristic estimates that remain uniform up to vacuum, has not been established.

The main purpose of this work is to resolve this problem for two representative Riemann problems: the expansion of a wedge of gas into vacuum, and the bi-symmetric interaction of four planar rarefaction waves. The first step is a new closed formulation of the self-similar flow. We discover and propose a relativistic pseudo-Bernoulli relation, and from it we discover and propose a relativistic first-order potential-flow system. Both the relation and the system are introduced in this paper for the first time. The pseudo-Bernoulli relation closes the potential-flow system, so that the density and the velocity can be recovered in the gas region. We then derive characteristic decompositions adapted to this new formulation. The subsequent estimates are carried out in the relativistic variables themselves. In this way, the construction remains effective up to vacuum.

\paragraph{Self-similar reduction.}
Our first step is to find a suitable pseudo-Bernoulli law
and derive characteristic decompositions adapted to it.
The relativistic irrotationality condition is
(see, e.g., \cite{Gou,Teu,Dis})

\begin{align}\label{1.4}
(h\Gamma u)_y=(h\Gamma v)_x,
\end{align}
where $h$ is the specific enthalpy normalized by $h(0)=1$
and $\Gamma=(1-\varepsilon|\boldsymbol u|^2)^{-1/2}$ is the
Lorentz factor. Unlike in the classical theory, the
irrotational variable is the weighted velocity
$\boldsymbol w=h\Gamma\boldsymbol u$, rather than the
physical velocity $\boldsymbol u$.
Our key observation is that, for self-similar flows, \eqref{1.1} and \eqref{1.4} in the gas region can be reduced to the following first-order potential-flow system in terms of the variables $\boldsymbol x=(\xi,\eta)=(x/t,y/t)$, as shown in Section~\ref{S2}:
\begin{align}\label{1.5}
\left\{
\begin{array}{l}
[a^2(1-\varepsilon\xi^2)-(1-\varepsilon a^2)\Gamma^2U^2](h\Gamma u)_{\xi} \\[6pt]
\quad -[\varepsilon a^2\xi\eta+(1-\varepsilon a^2)\Gamma^2UV]((h\Gamma u)_{\eta}+(h\Gamma v)_{\xi})\\[6pt]
\quad +[a^2(1-\varepsilon\eta^2)-(1-\varepsilon a^2)\Gamma^2V^2](h\Gamma v)_{\eta}=0,\\[6pt]
 (h\Gamma u)_{\eta}=(h\Gamma v)_{\xi},
\end{array}
\right.
\end{align}
together with the pseudo-Bernoulli relation

\begin{align}\label{1.6}
\begin{split}
 \frac{h\Gamma-1}{\varepsilon}-h\Gamma(\xi u+\eta v)
 +\frac{\xi^2+\eta^2}{2}&=-\varphi,\\
 \varphi_\xi=h\Gamma u-\xi,\qquad
 \varphi_\eta&=h\Gamma v-\eta.
\end{split}
\end{align}
Here $a=\sqrt{p'(\rho)}$ is the sound speed, $(U,V)=(u-\xi,v-\eta)$
is the pseudo-velocity, and $\varphi$ is a pseudo-potential.
This relation closes \eqref{1.5}: the density and the velocity
can be recovered from $(\boldsymbol x,\varphi,\nabla\varphi)$
in the gas region. When $\varepsilon$ tends to zero, \eqref{1.6}
reduces formally to the familiar classical pseudo-Bernoulli law
\[
 \frac12(U^2+V^2)+\frac{a^2}{\gamma-1}+\varphi=0.
\]
Here the denominator is nonzero, the characteristic slopes of \eqref{1.5} are

\begin{align}\label{1.7}
\Lambda_\pm
=\frac{(1-\varepsilon a^2)\Gamma^2UV+\varepsilon a^2\xi\eta\ \pm\ a\sqrt{\triangle}}
     {(1-\varepsilon a^2)\Gamma^2U^2-a^2(1-\varepsilon\xi^2)},
\end{align}
where
\[
\triangle
=(1-\varepsilon a^2)\Gamma^2\Big[U^2+V^2-\varepsilon(\eta U-\xi V)^2\Big]
-a^2\Big[1-\varepsilon|\boldsymbol x|^2\Big].
\]
Vertical directions are interpreted using the characteristic normal in \eqref{4.1a}. For positive sound speed, \eqref{1.5} is hyperbolic when
$\triangle>0$, elliptic when $\triangle<0$, and degenerate
when $\triangle=0$.
The discriminant reveals an important
difference from the classical case. For a fixed nonzero fluid velocity, the sonic locus in the self-similar plane is an ellipse rather than a circle. Additionally, the relativistic characteristic coefficients
contain an explicit dependence on the self-similar position
beyond that entering through the pseudo-velocity.
More importantly, the pseudo-flow direction no longer coincides, in general,
with the arithmetic mean of the two characteristic angles.

\paragraph{Characteristic estimates uniform up to vacuum.}
The main analytical contribution of this paper is a novel relativistic form of the characteristic decomposition for the classical Euler equations in \cite{LZZ, LYZ, Li-Zheng1, Li-Zheng2}, together with estimates that remain uniform as the sound speed tends to zero.
The classical decomposition cannot be applied directly to the relativistic equations. More precisely, the relativistic angular equations contain several essential difficulties, and the global construction has to be carried out according to these difficulties.

The first difficulty is the dependence on the self-similar position. Write $\alpha,\beta$ for the inclination angles of the $\Lambda_+$- and $\Lambda_-$-characteristics, respectively, and set $\delta=(\alpha-\beta)/2$ and $\kappa=(\gamma-1)/2$. In the range $1<\gamma<3$ considered below, the classical angular factor
\[
 \frac{\cos(2\delta)}{\kappa}-1
\]
determines the sign changes in the characteristic angular equations. The classical comparison arguments depend only on this half-angle. However, the relativistic analogue $\Omega_{\rm rel}$ in \eqref{4.18} depends on both the angles and the self-similar position. Therefore, a comparison based only on the half-angle is no longer available. To overcome this difficulty, we correct the characteristic angles by the position-dependent acoustic geometry. On a patch where $\varepsilon|\boldsymbol x|^2<1$, the unit normal $n_\vartheta=(-\sin\vartheta,\cos\vartheta)$ is replaced by
\[
 n_{\widehat\vartheta}
 =\frac{(I-\varepsilon\boldsymbol x\boldsymbol x^{\mathsf T})^{1/2}
 n_\vartheta}{\sqrt{1-\varepsilon(\boldsymbol x\cdot n_\vartheta)^2}},
 \qquad \vartheta=\alpha,\beta .
\]
In the corrected angles, the comparison can again be made through the corrected half-angle.

The second difficulty is that a regular perturbation fails near vacuum. Let $a_0$ be the initial sound speed in the wedge problem. Even if $\varepsilon a_0^2$ is small, replacing $\Omega_{\rm rel}$ by its classical expression, with a uniform error of order $O(\varepsilon a_0^2)$, may give a logarithmically divergent estimate as $a\downarrow0$. The reason is that the characteristic angular equations contain division by $a$. Thus, a small relativistic correction is not enough to control the estimates near vacuum. The corrected angles give a sharper estimate. In these angles, the relativistic angular coefficient satisfies
\[
\begin{aligned}
 \widehat\alpha-\widehat\beta\geq2\theta_s
 &\ \Longrightarrow\ \Omega_{\rm rel}\leq C\varepsilon a^2,\\
 \widehat\alpha-\widehat\beta\leq2\theta_s
 &\ \Longrightarrow\ \Omega_{\rm rel}\geq-C\varepsilon a^2,
\end{aligned}
\]
where $\cos(2\theta_s)=\kappa$; see \eqref{5.13}. One of the key observations here is that, at a first contact, the part of $\Omega_{\rm rel}$ which can push an angle across its comparison bound is of order $\varepsilon a^2$. This factor of $a^2$ compensates the division by $a$, and the estimate remains finite as $a\downarrow0$.

The third difficulty occurs where the leading angular coefficient vanishes. Near $\delta=\theta_s$, the classical comparison loses its leading term. In the relativistic equations, this degeneracy is coupled with the self-similar position. The one-sided estimates above are adapted to this threshold: they control the sign of $\Omega_{\rm rel}$ according to whether the corrected angle difference lies above or below $2\theta_s$. Furthermore, the extra position derivatives of the corrected angles are controlled by moving comparison bounds.
Particularly, the interaction region is not known in advance to be bounded. A rapidity estimate from the relativistic characteristic identities, together with the acoustic relation, gives
$|\boldsymbol u-\boldsymbol x|\leq Ca$ and $|\boldsymbol x|\leq Ca_0$ on the wedge interaction. Therefore, the angular bounds and the position bounds can be proved at the same time, without assuming a priori that the interaction stays in a bounded subset of the self-similar plane.

Combined with the characteristic decompositions, these arguments yield upper bounds for the characteristic derivatives of the sound speed, and they also keep the characteristic directions separated. Both bounds remain uniform down to vacuum. On each fixed layer of positive sound speed, higher-order estimates then allow the solution to be continued across that layer, and hence through every layer of positive sound speed. The construction is carried out directly from the relativistic equations. This is a new point of the paper: the relativistic solution is obtained up to vacuum without passing through continuous dependence on a classical solution already constructed away from vacuum.

\subsection{Main results}

We consider two-dimensional Riemann data that are constant along rays from the origin, and seek solutions depending only on the self-similar variables $(\xi,\eta)=(x/t,y/t)$. The two configurations studied below serve as the relativistic counterparts to the classical constructions in \cite{Li-Zheng1,Li-Zheng2,LYZ}. In contrast to the classical case, the solutions presented here are constructed specifically for the relativistic Euler equations, with the vacuum boundaries obtained concurrently with the flow by virtue of the proposed relativistic formulation and the new estimates derived in this work.

%++++++++++++++++++++++++++++++++++++++++++++++++++++++++++++++++++++++++++++
\begin{figure}[htbp]
\begin{center}
\includegraphics[scale=0.56]{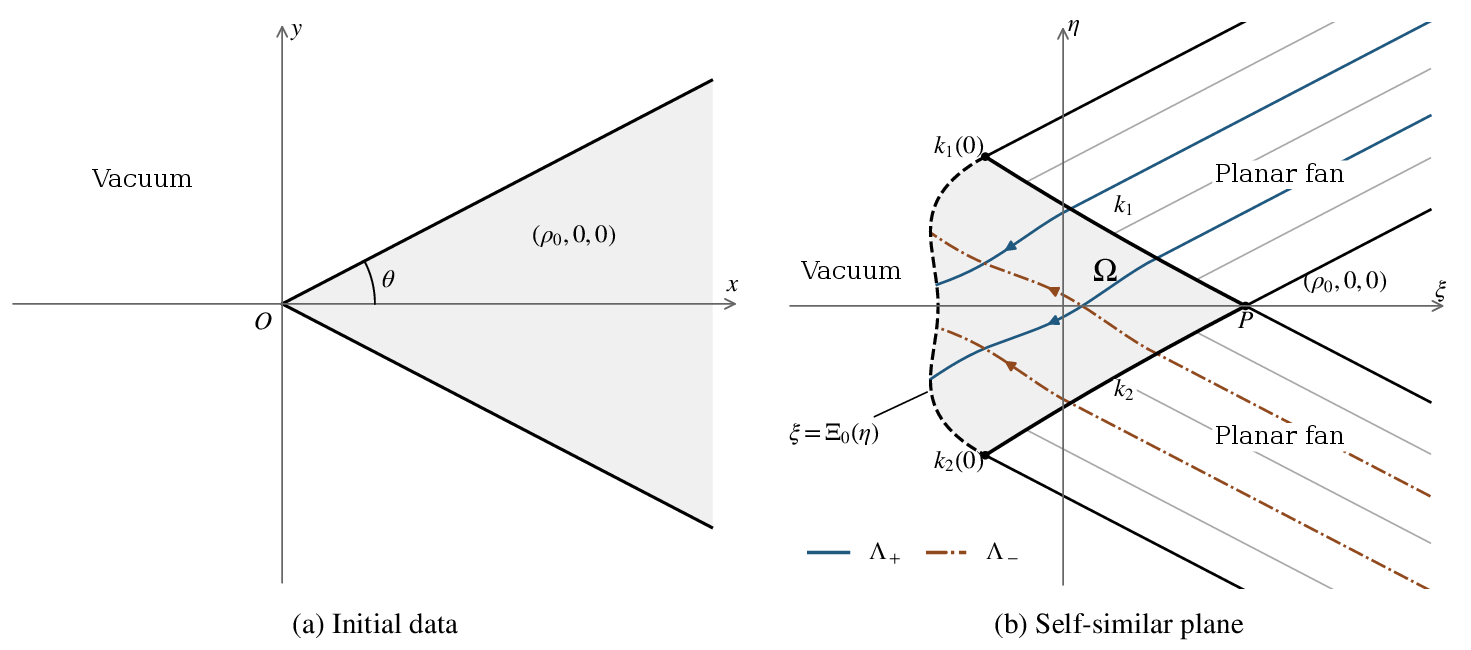}
\caption{\footnotesize Expansion of a relativistic gas from a wedge into vacuum.
  (a) At the initial time, gas at rest occupies a wedge of half-angle
  $\theta$, with vacuum outside.
  (b) In the self-similar plane, the heads of the planar rarefaction
  waves meet at $P=(a_0\csc\theta,0)$. The characteristics $k_1$ and
  $k_2$ bound the interaction region $\Omega$ together with the vacuum
  boundary $\xi=\Xi_0(\eta)$ (dashed). The vacuum boundary is a symmetric Lipschitz curve. The highlighted solid and
  dash-dotted curves illustrate the $\Lambda_+$ and $\Lambda_-$
  families, respectively. Arrows point toward decreasing sound speed.
  The convexity of the interior characteristics and the vacuum boundary is schematic.}
 \label{fig1}
\end{center}
\end{figure}
%++++++++++++++++++++++++++++++++++++++++++++++++++++++++++++++++++++++++++++

\paragraph{The gas expansion problem.}
Suppose that a polytropic gas with constant density and zero
initial velocity occupies a wedge of half-angle $\theta$,
with vacuum outside it. Away from the vertex, the expansion
is governed by two planar rarefaction waves. In the region
reached by both waves, however, neither a planar profile nor
a prescribed vacuum boundary is available. The characteristic
curves $k_1$ and $k_2$, issuing from the intersection of the
wave heads and passing through the upper and lower fans,
respectively, provide the data for a degenerate Goursat problem
(see Figure~\ref{fig1}). The interaction region and its terminal
vacuum boundary must be determined together.

Whereas the classical gas-expansion problem was addressed via
 hodograph inversion in \cite{Li-Zheng1} or direct characteristic analysis in \cite{LYZ},
we employ the newly developed relativistic characteristic estimates to continue the Goursat solution directly in the self-similar variables. This direct approach not only guarantees the existence of the solution up to the vacuum interface, but also captures crucial quantitative properties: the exact limiting velocity on the vacuum boundary and the vanishing gradient of the squared sound speed. Our first result is summarized below.

\begin{thm}[Global interaction of two expansion waves]\label{thm}
Let $1<\gamma<3$ and $0<\theta<2\theta_s$, where $\theta_s\in(0,\pi/4)$ is determined by $\cos(2\theta_s)=(\gamma-1)/2$.
There exists
$\nu_0=\nu_0(\gamma,\theta)>0$ small enough, such that the planar fan data on $k_1$ and $k_2$, with $a_0>0$ and $0<\varepsilon a_0^2\le\nu_0<1$, generate a unique smooth
solution of the self-similar isentropic irrotational relativistic Euler equations \eqref{1.5} together with \eqref{1.6}
in the entire interaction region bounded by $k_1$, $k_2$ and the vacuum boundary.
Moreover, the vacuum boundary is a Lipschitz graph $\xi=\Xi_0(\eta)$ over $\eta(k_2(0))<\eta<\eta(k_1(0))$, where $k_i(0)$ is the vacuum endpoint of $k_i$. There the density $\rho$ extends continuously by zero, the gas-side
velocity trace is $(\Xi_0(\eta),\eta)$, and $\nabla a^2$ tends
to zero from the gas. The corresponding physical boundary satisfies
the kinematic condition for every $t>0$.
In addition, $\Lambda_+$-characteristic curves are increasing, while $\Lambda_-$-characteristic curves are decreasing in the interaction region.
\end{thm}

\begin{rem}\label{rem0}
For the classical Euler equations, the relative size of $\delta$ and $\theta_s$ determines the signs of the characteristic curvatures in the gas-expansion problem \cite{LYZ,Li-Zheng1}. The relativistic problem is essentially different. The coefficient $\Omega_{\rm rel}$ depends on the self-similar position, and this correction is of the same order as the leading angular term when $\delta$ is close to $\theta_s$. Consequently, the signs of the characteristic curvatures cannot be determined throughout the neighborhood $|\delta-\theta_s|\leq C\varepsilon a_0^2$; see Lemma~\ref{lem5}. The classical curvature criterion therefore does not pass to the relativistic case. The new point is that this loss of the curvature signs does not prevent the global construction: Lemma~\ref{lem5} still gives that the $\Lambda_+$-characteristics are increasing and the $\Lambda_-$-characteristics are decreasing throughout the interaction region.
\end{rem}

\begin{rem}\label{rem1}
The condition $\theta<2\theta_s$ in Theorem~\ref{thm} suffices to ensure the uniform separation of characteristic angles down to vacuum in our comparison argument. Unlike the classical case \cite{Li-Zheng1,LYZ}, the regime $2\theta_s\leq\theta<\pi/2$ presents distinct relativistic challenges, as the incoming data no longer admit separate positive lower bounds for $\alpha$ and $-\beta$ (see Remark~\ref{rem2}). Resolving this may require exploiting the characteristic decompositions of $\sigma$ in \eqref{4.40}, particularly given the broken symmetry $\sigma\ne(\alpha+\beta)/2$.
We leave this problem for future study.
\end{rem}

\paragraph{Bi-symmetric 4R Riemann problem.}
We next consider four constant states in the four quadrants
that generate four outward planar rarefaction waves.
This is a special case of Configuration B in the classification
of two-dimensional Riemann problems \cite{LSZZ,LZY,Zhang-Zheng,Zheng},
in contrast with Configuration A, which has a single axis
of symmetry. Sonic curves and shocks can complicate four-wave
interactions \cite{Gli,Lax,LZY}. For sufficiently strong
bi-symmetric rarefactions, Li and Zheng \cite{Li-Zheng2}
constructed a classical solution with successive interaction
regions separated by simple waves. Here, we construct the corresponding relativistic solution, wherein a closed central vacuum boundary is determined simultaneously with the flow.

\begin{figure}[htbp]
\begin{center}
\includegraphics[scale=0.375]{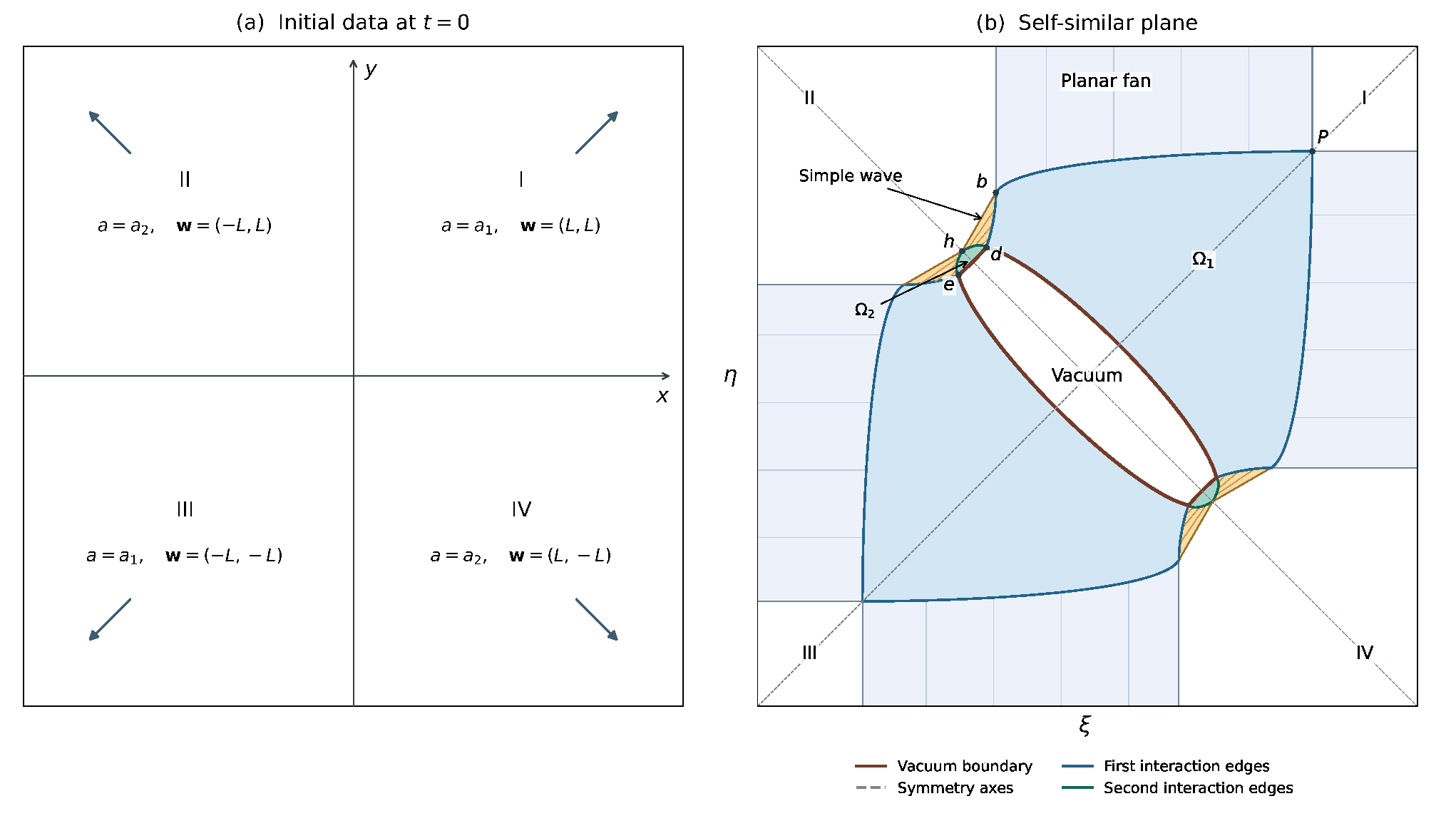}
\caption{\footnotesize Bi-symmetric interaction of four planar rarefaction waves. (a) The initial data consist of four constant states. (b) The interaction of bi-symmetric four rarefaction waves.
The planar rarefaction waves meet at $P$, forming the first interaction region $\Omega_1$ (blue). The simple waves (yellow) connect the first and second interaction regions. The straight characteristic from $b$ meets the symmetry axis at $h$, where the second interaction region $\Omega_2$ (green) begins. The points $d$ and $e$ are the vacuum endpoints of its characteristic boundaries. By symmetry, the four vacuum arcs join to form a closed vacuum boundary (brown) enclosing the origin. The dashed lines indicate the two symmetry axes. The shapes of the characteristics and vacuum boundary are schematic.}
 \label{fig2}
\end{center}
\end{figure}

Let $(\rho_i,\boldsymbol u_i)$ $(i={\rm I,II,III,IV})$ denote
the four positive-density states, numbered counterclockwise
from the first quadrant. Write $a_i=\sqrt{p'(\rho_i)}$ and
$\boldsymbol w_i=h_i\Gamma_i\boldsymbol u_i$.
Invariance under reflection in both $y=x$ and $y=-x$ gives
$\rho_{\rm I}=\rho_{\rm III}$ and
$\rho_{\rm II}=\rho_{\rm IV}$. Since the weighted velocity
transforms under reflections in the same way as the physical
velocity, the general outward configuration has the form
\[
 \boldsymbol w_{\rm I}=(L_1,L_1),\quad
 \boldsymbol w_{\rm II}=(-L_2,L_2),\quad
 \boldsymbol w_{\rm III}=(-L_1,-L_1),\quad
 \boldsymbol w_{\rm IV}=(L_2,-L_2),
\]
with $L_1,L_2>0$. Assume that
$a_{\rm I}=a_{\rm III}=a_1>a_2=a_{\rm II}=a_{\rm IV}>0$.
To connect states I and II by a single planar rarefaction
depending only on $\xi$, the irrotationality condition
\eqref{1.4} requires continuity of the tangential component
of $\boldsymbol w$, so $L_1=L_2=:L$. By symmetry, it suffices
to match this one wave. Thus, the initial data take the form

\begin{align}\label{four-data}
(a, \boldsymbol w)|_{t=0}=\left\{
\begin{array}{ll}
(a_1, (L,L)) & \quad (x,y)\in \ {\rm Quadrant\ I}, \\[4pt]
(a_2, (-L,L)) &  \quad (x,y)\in \ {\rm Quadrant\ II}, \\[4pt]
(a_1, (-L,-L)) &  \quad (x,y)\in \ {\rm Quadrant\ III}, \\[4pt]
(a_2, (L,-L)) &  \quad (x,y)\in \ {\rm Quadrant\ IV}.
\end{array}
\right.
\end{align}
The parameter $L$ is chosen so that the neighboring states
are connected by the centered rarefaction waves
$R_{12}^+,R_{23}^-,R_{34}^+,R_{41}^-$, respectively
(see Figure~\ref{fig2}). Here the signs refer to the acoustic
families with respect to the oriented normal coordinates
$\xi,\eta,-\xi,-\eta$ on the upper, left, lower and right
half-axes, respectively. In the classical case,
$L=(a_1-a_2)/(\gamma-1)$ in \cite{Li-Zheng2}. For positive
$\varepsilon$, the matching must instead be carried out
along a relativistic one-dimensional rarefaction profile
with constant tangential weighted velocity. We obtain
the locally unique matching value through an implicit
function argument in Lemma~\ref{four-fan}.

The construction of the relativistic four-wave solution extends beyond a direct application of Theorem~\ref{thm}. Essential analytical obstacles arise at three distinct stages of the global construction.

The first obstacle stems from the angular range. For $1+\sqrt2<\gamma<3$, the condition $\theta=\pi/4>2\theta_s$ invalidates the comparison argument of Theorem~\ref{thm}. Unlike the wedge problem, the characteristic angles in the initial interaction need not have opposite signs.
To overcome this difficulty, we establish a simultaneous comparison for the angles and sound-speed derivatives. A key estimate is the sharpened upper bound
\[
 \bar\partial^\pm a<
 \kappa\tan\delta(1+\lambda_0e^{-\varkappa\delta}),
\]
where $\lambda_0,\varkappa>0$ are independent of the positive sound-speed cutoff. This estimate, stronger than a constant bound, successfully propagates the incoming derivative control into the second interaction.

%++++++++++++++++++++++++++++++++++++++++++++++++++++++++++++++++++++++++++++
%++++++++++++++++++++++++++++++++++++++++++++++++++++++++++++++++++++++++++++

The second challenge is dictated by the intervening simple waves. Their positions, governed by relativistic acoustic lines and sonic envelopes, couple the second interaction to the first. To keep adjacent vacuum arcs separated, characteristic directions near the outgoing edge of the first interaction must be controlled within a sufficiently wide neighborhood. Exploiting the sonic envelope of constant-state characteristic lines, we construct the connecting simple-wave regions. Along these, the incoming characteristics of the second interaction maintain a distance of at least $\mu a$ from sonic tangency ($\mu>0$ independent of the cutoff), transferring tangential derivative bounds to the second Goursat problem. Continuation here requires only positive lower bounds on fixed sound-speed layers, avoiding any uniform positive lower bound assumption at vacuum.

The final difficulty lies in synthesizing local interaction patches into a global solution. We must ensure the four limiting vacuum arcs form a single closed boundary and the gas regions exactly cover its exterior. Employing the weighted velocity plane and the gas-side limiting relation
\[
 \boldsymbol x=\boldsymbol u
 =\frac{\boldsymbol w}{\sqrt{1+\varepsilon|\boldsymbol w|^2}}
 \qquad\text{as a gas-side vacuum trace},
\]
we prove the four arcs intersect solely at their common endpoints, enclosing the origin. Through local invertibility, compactness on positive sound-speed layers, and arc separation, the exact single covering of the exterior region is established. The weak formulation across interfaces and the vacuum boundary is subsequently verified.

Now, we are in a position to state our secend result.

\begin{thm}[A global solution of the bi-symmetric problem]\label{four-global}
Let $r=a_2/a_1$ and $\nu=\varepsilon a_1^2$.
For each $1+\sqrt2<\gamma<3$ there exists $r_*(\gamma)>0$ such that
for each $0<r<r_*$ there exists $\nu_*(\gamma,r)>0$ with the following
property. If the four given states satisfy \eqref{four-data},
where $L$ is the matching value determined in
Lemma~\ref{four-fan}, and
$0<\varepsilon a_1^2<\nu_*$, then the bi-symmetric Riemann problem for \eqref{1.1} admits a global bounded
self-similar weak solution. The solution is classical on
each gas patch and has equal state traces on the common gas
boundaries. The central vacuum is bounded by a rectifiable Jordan
curve surrounding the origin.
The conservative variables attain their
four-quadrant initial values in $L^1_{\rm loc}$.
\end{thm}

\begin{rem}\label{rem3}
As in the classical four-wave construction \cite{Li-Zheng2},
the condition $\gamma>1+\sqrt2$ is used to secure
the transversality of the characteristics at $h$ before
sonic tangency. The present estimates do not address
the possible sonic degeneracy and shock formation outside
the assumed parameter range.
\end{rem}

\begin{rem}\label{rem4}
Since $\theta=\pi/4>2\theta_s$ in Theorem~\ref{four-global},
the first interaction between $R_{12}^+$ and $R_{41}^-$
lies outside the angular range in Theorem~\ref{thm}.
The separate estimates established in Section~\ref{S62}
are therefore essential.
\end{rem}

\begin{rem}\label{rem5}
The relativistic characteristic decompositions derived here
may also be useful in the analysis of other two-dimensional
Riemann configurations, including semi-hyperbolic patches
and sonic degeneracy. Such problems would require further
estimates beyond those developed in this paper.
\end{rem}

The rest of the paper is organized as follows.
Section \ref{S2} derives the self-similar isentropic irrotational equations \eqref{1.5} together with the pseudo-Bernoulli law \eqref{1.6}.
Section \ref{S4} introduces the angle variables and derives their characteristic decompositions. In Section \ref{S5}, we establish the a priori estimates for the solution and then solve the gas expansion problem for system \eqref{1.1}. In Section \ref{S50}, we formulate the gas expansion problem and identify the two characteristic boundaries $k_1$ and $k_2$.
Section \ref{S51} is devoted to deriving estimates for the boundary data on $k_1$ and $k_2$. In Section \ref{S52}, we establish uniform first-order estimates for
the sound speed and velocity, together with
weighted first-order estimates for the angles, and analyze the properties of the characteristic curves and the sound-speed levels in the interaction region. The higher-order estimates for the solution in the interaction region are derived in Section \ref{S53}. In Section \ref{S54}, we apply the previous estimates and properties to continue the solution through every positive sound-speed level and prove Theorem \ref{thm}. In Section \ref{S6}, we solve the problem of the interaction of bi-symmetric four rarefaction waves for system \eqref{1.1}. Section \ref{S61} is devoted to verifying that the Riemann data in \eqref{four-data} can give rise to four centered rarefaction waves for some value $L$.
In Section \ref{S62}, we derive the a priori estimates for the solution and then establish the global existence in the first interaction region. In Section \ref{S63}, we analyze the properties of the solution on the outgoing characteristic $\widetilde{bd}$.
The properties of the simple waves between the two interactions are discussed
in Section \ref{S64}, and their interaction is handled in Section \ref{S65}. In Section \ref{S66}, we show the properties of the vacuum boundary. Finally, we complete the proof of Theorem \ref{four-global} in Section \ref{S67}.

\section{Self-similar reduction}\label{S2}

In this section, we derive the first-order system for irrotational self-similar flow
and the pseudo-Bernoulli law that closes it.

\paragraph{Particle number conservation.}
Let $\Gamma=(1-\varepsilon|\boldsymbol u|^2)^{-1/2}$ and
$D_t=\partial_t+\boldsymbol u\cdot\nabla$.
Expanding system \eqref{1.1} gives
\begin{align*}
 D_t[(\rho+\varepsilon p)\Gamma^2]+(\rho+\varepsilon p)\Gamma^2\nabla\cdot\boldsymbol u-\varepsilon p_t&=0,\\
 (\rho+\varepsilon p)\Gamma^2 D_t\boldsymbol u+\boldsymbol u[D_t((\rho+\varepsilon p)\Gamma^2)+(\rho+\varepsilon p)\Gamma^2\nabla\cdot\boldsymbol u]+\nabla p&=0.
\end{align*}
Subtracting the scalar product of the second equation with
$\varepsilon\boldsymbol u$ from the first gives
\[
 \Gamma^{-2}[D_t((\rho+\varepsilon p)\Gamma^2)+(\rho+\varepsilon p)\Gamma^2\nabla\cdot\boldsymbol u]
 -\varepsilon (\rho+\varepsilon p)\Gamma^2\boldsymbol u\cdot D_t\boldsymbol u-\varepsilon D_tp=0,
\]
from which and the relations
\begin{align*}
\begin{split}
\fr{D_t\Gamma}{\Gamma}=&\varepsilon\Gamma^2\boldsymbol u\cdot D_t\boldsymbol u, \\
\Gamma^{-2}D_t[(\rho+\varepsilon p)\Gamma^2]=&D_t\rho+\varepsilon D_tp+
2(\rho+\varepsilon p)\fr{D_t\Gamma}{\Gamma},
\end{split}
\end{align*}
we obtain
\begin{align}\label{2.2}
D_t\rho+(\rho+\varepsilon p)
 \left(\nabla\cdot\boldsymbol u+\frac{D_t\Gamma}{\Gamma}\right)=0.
\end{align}
Now we define the particle number density $n$ by
$$
\fr{\mathrm dn}{n}=\fr{\mathrm d\rho}{\rho+\varepsilon p}.
$$
It follows by \eqref{2.2} that
\begin{equation}\label{2.3}
 \partial_t(n\Gamma)+\nabla\cdot(n\Gamma\boldsymbol u)=0.
\end{equation}

\paragraph{Momentum equations under the irrotationality condition.}
We introduce the specific enthalpy
$$
h=\fr{\rho+\varepsilon p}{n},
$$
which satisfies
\[
 \frac{\mathrm dh}{h}
 =\frac{\mathrm d\rho+\varepsilon\,\mathrm dp}{\rho+\varepsilon p}
 -\frac{\mathrm dn}{n}
 =\frac{\varepsilon\,\mathrm dp}{\rho+\varepsilon p}.
\]
Choosing the normalization $h(0)=1$ and integrating the polytropic law gives
\begin{equation}\label{2.3a}
 h=\left(1+ \fr{\varepsilon}{\gamma}\rho^{\gamma-1}\right)^{\gamma/(\gamma-1)}
   =\left(1+\fr{\varepsilon a^2}{\gamma}\right)^{\gamma/(\gamma-1)},
\end{equation}
where $a=\sqrt{p'(\rho)}=\rho^{\kappa}$ is the sound speed and $\kappa=(\gamma-1)/2$.
Set
$$
\boldsymbol w=(w_1,w_2)=h\Gamma\boldsymbol u.
$$
Since $(\rho+\varepsilon p)\Gamma^2\boldsymbol u=n\Gamma\boldsymbol w$, the $i$th momentum
equation and \eqref{2.3} give
$$
n\Gamma D_tw_i+\partial_i p=0.
$$
Using $\mathrm dh=\varepsilon\,\mathrm dp/n$, we obtain
\[
 D_tw_i+\frac{1}{\varepsilon\Gamma}\partial_i h=0.
\]
On the other hand, $(h\Gamma)^2-\varepsilon|\boldsymbol w|^2=h^2$, so that
\[
 \frac1\varepsilon\partial_i (h\Gamma)
 =\frac1{\varepsilon\Gamma}\partial_i h+\sum_{j=1}^2 u_j\partial_i w_j.
\]
Combining these identities yields
\[
 \partial_t w_i+\frac1\varepsilon\partial_i (h\Gamma)
 +\sum_{j=1}^2 u_j(\partial_j w_i-\partial_i w_j)=0.
\]
We now impose relativistic irrotationality, $\partial_yw_1=\partial_xw_2$.
The last sum vanishes, leaving
\begin{equation}\label{2.4}
 \varepsilon\partial_t\boldsymbol w+ \nabla (h\Gamma)=0.
\end{equation}

\paragraph{Pseudo-Bernoulli law.}
In the similarity coordinates $(\xi,\eta)=(x/t,y/t)$, the time derivative
of a self-similar profile satisfies $t\partial_t=-\xi\partial_\xi-\eta\partial_\eta$.
Thus the momentum equations \eqref{2.4} give
\begin{equation}\label{2.5}
 (h\Gamma)_\xi=\varepsilon(\xi w_{1\xi}+\eta w_{1\eta}),\qquad
 (h\Gamma)_\eta=\varepsilon(\xi w_{2\xi}+\eta w_{2\eta}).
\end{equation}
Moreover, the relativistic irrotational equation $\partial_yw_1=\partial_xw_2$ is transformed to
$w_{1\eta}=w_{2\xi}$. Thus we have by \eqref{2.5}
\begin{equation}\label{eq:dB}
 \mathrm d(h\Gamma)=\varepsilon(\xi\,\mathrm dw_1+\eta\,\mathrm dw_2).
\end{equation}
From the irrotationality, we further introduce a pseudo-potential $\varphi$ satisfying
$$
\varphi_\xi=w_1-\xi,\qquad \varphi_\eta=w_2-\eta.
$$
By \eqref{eq:dB}, one finds that
\begin{align*}
 \mathrm d\left(\frac{h\Gamma-1}{\varepsilon}-\xi w_1-\eta w_2
                 +\frac{\xi^2+\eta^2}{2}\right)=-\mathrm d\varphi.
\end{align*}
Choosing the additive constant of $\varphi$ gives a pseudo-Bernoulli law for the relativistic flow
\begin{align}\label{eq:Be}
 \frac{h\Gamma-1}{\varepsilon}-h\Gamma(\xi u+\eta v)+\frac{\xi^2+\eta^2}{2}=-\varphi,\quad {\rm with}\
 \varphi_\xi=h\Gamma u-\xi,\ \ \varphi_\eta=h\Gamma v-\eta .
\end{align}

\paragraph{First-order system.} Denote $\boldsymbol x=(\xi,\eta)$.
Write $(U,V)=(u-\xi, v-\eta)=\boldsymbol u-\boldsymbol x$. Substitution of
$n\Gamma=(n/h)h\Gamma$ and $n\Gamma\boldsymbol u=(n/h)\boldsymbol w$ into
\eqref{2.3} gives
\begin{equation}\label{b1}
 \partial_\xi\Big(\fr{n w_1}{h}\Big)+\partial_\eta\Big(\fr{n w_2}{h}\Big)
 -\xi\partial_\xi\Big(\fr{n h\Gamma}{h}\Big)-\eta\partial_\eta\Big(\fr{n h\Gamma}{h}\Big)=0,
\end{equation}
from which we obtain
\begin{equation}\label{2.6}
 w_{1\xi}+w_{2\eta}-\xi (h\Gamma)_\xi-\eta (h\Gamma)_\eta
 +h\Gamma(U\partial_\xi+V\partial_\eta)\ln\fr{n}{h}=0 .
\end{equation}

To eliminate the last derivative in \eqref{2.6}, note that
\[
 \mathrm d\ln\fr{n}{h}=\frac{1-\varepsilon a^2}{\varepsilon a^2}\frac{\mathrm dh}{h}.
\]
Differentiating $h^2=(h\Gamma)^2-\varepsilon|\boldsymbol w|^2$ and using \eqref{eq:dB} gives
\begin{equation}\label{2.6a}
 h\,\mathrm dh
 =h\Gamma\,\mathrm d(h\Gamma)-\varepsilon(w_1\,\mathrm dw_1+w_2\,\mathrm dw_2)
 =-\varepsilon h\Gamma(U\,\mathrm dw_1+V\,\mathrm dw_2).
\end{equation}
Consequently, we have
\begin{equation}\label{2.7}
 h\Gamma\,\mathrm d\ln\fr{n}{h}=-\frac{K}{a^2}(U\,\mathrm dw_1+V\,\mathrm dw_2),
\end{equation}
where
$$
K=(1-\varepsilon a^2)\Gamma^2
=\fr{1-\varepsilon a^2}{1-\varepsilon|\boldsymbol u|^2}.
$$
Moreover, \eqref{eq:dB} gives
\begin{equation}\label{2.8}
\xi (h\Gamma)_\xi+\eta (h\Gamma)_\eta
 =\varepsilon\big[\xi^2w_{1\xi}+\xi\eta(w_{1\eta}+w_{2\xi})+\eta^2w_{2\eta}\big].
\end{equation}
Substituting \eqref{2.7} and \eqref{2.8} in \eqref{2.6} yields
\begin{align}\label{2.9}
\left\{
\begin{array}{l}
[a^2(1-\varepsilon\xi^2)-KU^2]w_{1\xi}
 -[\varepsilon a^2\xi\eta+KUV](w_{1\eta}+w_{2\xi})\\[6pt]
\qquad +[a^2(1-\varepsilon\eta^2)-KV^2]w_{2\eta}=0,\\[6pt]
 w_{1\eta}=w_{2\xi},
\end{array}
\right.
\end{align}
which is the desired system \eqref{1.5}. System \eqref{2.9} together with the pseudo-Bernoulli law \eqref{eq:Be} forms a closed system.
The eigenvalues of \eqref{2.9} are given in \eqref{1.7}.

\paragraph{Sonic curve with constant state.} Recall
\[
\triangle
=K\Big[U^2+V^2-\varepsilon(\eta U-\xi V)^2\Big]
-a^2\Big[1-\varepsilon|\boldsymbol x|^2\Big].
\]
By \eqref{1.7}, the sonic curve for system \eqref{1.5} corresponds to the set where $\triangle=0$.

For a fixed fluid state $(u, v, a)$ with $a>0$, if $|\boldsymbol u|=0$, it is easy to see that the sonic curve $\triangle=0$ is a circle.
For the case $|\boldsymbol u|>0$, we claim that the sonic curve $\triangle=0$ is an ellipse.
To show this conclusion, we resolve the self-similar coordinates along and across the
fluid velocity
\[
 \xi_\parallel=\frac{u\xi+v\eta}{|\boldsymbol u|},\qquad
 \xi_\perp=\frac{-v\xi+u\eta}{|\boldsymbol u|}.
\]
Then one has
$$
U^2+V^2=(|\boldsymbol u|-\xi_\parallel)^2+\xi_\perp^2,\qquad \eta U-\xi V=|\boldsymbol u|\xi_\perp.
$$
Putting the above into the expression of $\triangle$ yields
\begin{align}
 \triangle=&(K+\varepsilon a^2)\xi_\parallel^2
 -2K|\boldsymbol u|\xi_\parallel+\xi_\perp^2+K|\boldsymbol u|^2-a^2 \\
 =&\frac{1-\varepsilon^2a^2|\boldsymbol u|^2}{1-\varepsilon |\boldsymbol u|^2}
 \left(\xi_\parallel-
 \frac{|\boldsymbol u|(1-\varepsilon a^2)}{1-\varepsilon^2a^2|\boldsymbol u|^2}\right)^2
 +\xi_\perp^2-
 \frac{a^2(1-\varepsilon |\boldsymbol u|^2)}{1-\varepsilon^2a^2|\boldsymbol u|^2}.
\end{align}
Thus the sonic curve $\triangle=0$ is the ellipse
\[
\frac{(\xi_\parallel-\xi_{o})^2}{b_\parallel^2}
 +\frac{\xi_\perp^2}{b_\perp^2}=1,
\]
where
\[
 \xi_{o}
 =\frac{|\boldsymbol u|(1-\varepsilon a^2)}{1-\varepsilon^2a^2|\boldsymbol u|^2},\qquad
 b_\parallel=\frac{a(1-\varepsilon |\boldsymbol u|^2)}{1-\varepsilon^2a^2|\boldsymbol u|^2},
 \qquad
 b_\perp=a\sqrt{\frac{1-\varepsilon |\boldsymbol u|^2}{1-\varepsilon^2a^2|\boldsymbol u|^2}}.
\]
In the original coordinates, the center is
\[
 (\xi_{\mathrm c},\eta_{\mathrm c})
 =\frac{1-\varepsilon a^2}{1-\varepsilon^2a^2|\boldsymbol u|^2}(u,v).
\]
In particular, if $v=0$ and $u\ne0$, the ellipse is
\[
\frac{(\xi-\xi_{\mathrm c})^2}{b_\parallel^2}
 +\frac{\eta^2}{b_\perp^2}=1.
\]

\section{Characteristic decompositions}\label{S4}

In this section, we introduce inclination angles of characteristics and derive their characteristic decompositions.
Throughout this section, we work in the hyperbolic
region with $a>0$, $0<\alpha-\beta<\pi$ and
$\varepsilon|\boldsymbol x|^2<1$.

\subsection{Characteristic analysis in original variables}\label{S41}

We derive the characteristic form for \eqref{2.9}. The first
equation of \eqref{2.9}, after using the second one, reads
\[
 [a^2(1-\varepsilon\xi^2)-KU^2]w_{1\xi}
 -2[\varepsilon a^2\xi\eta+KUV]w_{1\eta}
 +[a^2(1-\varepsilon\eta^2)-KV^2]w_{2\eta}=0 .
\]
Since $(w_1,w_2)$ is locally a gradient, the three derivatives here
are the entries of the Hessian of its potential. Evaluating the principal
quadratic form on the characteristic normal $(-\Lambda,1)$ gives
\begin{align}\label{4.1a}
 [a^2(1-\varepsilon\xi^2)-KU^2]\Lambda^2
 +2[\varepsilon a^2\xi\eta+KUV]\Lambda
 +a^2(1-\varepsilon\eta^2)-KV^2=0 .
\end{align}
When both slopes are finite, the two roots satisfy
\[
 \Lambda_++\Lambda_-=
 \frac{-2(\varepsilon a^2\xi\eta+KUV)}{a^2(1-\varepsilon\xi^2)-KU^2},
 \qquad
 \Lambda_+\Lambda_-=
 \frac{a^2(1-\varepsilon\eta^2)-KV^2}{a^2(1-\varepsilon\xi^2)-KU^2}.
\]
Denote
$$
\partial^\pm=\partial_\xi+\Lambda_\pm\partial_\eta.
$$
We utilize the irrotationality once more to achieve
\begin{align}\label{4.1}
 \partial^\pm w_1+\Lambda_\mp\partial^\pm w_2
 &=w_{1\xi}+\Lambda_\pm w_{1\eta}+\Lambda_\mp w_{2\xi}
 +\Lambda_+\Lambda_-w_{2\eta} \notag \\
 &=w_{1\xi}+(\Lambda_++\Lambda_-)w_{1\eta}
 +\Lambda_+\Lambda_-w_{2\eta}=0.
\end{align}

Moreover, it follows by \eqref{2.3a} that
\[
 \frac{\mathrm dh}{h}
 =\frac{\gamma}{\gamma-1}
 \frac{\varepsilon/\gamma}{1+\varepsilon a^2/\gamma}\,\mathrm d(a^2)
 =\frac{\varepsilon}{2\kappa(1+\varepsilon a^2/\gamma)}\,\mathrm d(a^2),
\]
which together with \eqref{2.6a} leads to
\[
\frac{\varepsilon h^2}{2\kappa(1+\varepsilon a^2/\gamma)}\,\mathrm d(a^2)=-\eps h\Gamma(U \mathrm d w_1 +V\mathrm d w_2).
\]
Evaluating the above on $(1,\Lambda_\pm)$ gives
\begin{align}\label{4.2}
\partial^\pm(a^2)&=-2\kappa(1+\varepsilon a^2/\gamma)
 \frac{\Gamma}{h}(U\,\partial^\pm w_1+V\,\partial^\pm w_2).
\end{align}

We combine \eqref{4.1} and \eqref{4.2} to obtain the characteristic form for \eqref{2.9}
\begin{align}\label{4.3}
\left\{
\begin{array}{l}
\dps \partial^\pm w_1+\Lambda_\mp\partial^\pm w_2=0,\\[6pt] \dps
\partial^\pm(a^2)=-2\kappa(1+\varepsilon a^2/\gamma)
 \frac{\Gamma}{h}(U\,\partial^\pm w_1+V\,\partial^\pm w_2).
\end{array}
\right.
\end{align}

\subsection{Characteristic analysis in angle variables}\label{S42}

In this subsection, we introduce angle variables and derive the characteristic form corresponding to \eqref{4.3}.

\paragraph{Characteristic form in terms of angle variables.}
For the angle decompositions below, we work on a strictly hyperbolic gas patch with
$\varepsilon|\boldsymbol x|^2<1$. We choose continuous lifts of the two directions
so that $0<\alpha-\beta<\pi$ and $U_{n_\alpha}>0>U_{n_\beta}$,
with the normals defined below. We introduce the angular variables
\[
 \Lambda_+=\tan\alpha,\qquad
 \Lambda_-=\tan\beta,\qquad
 2\delta=\alpha-\beta,\qquad
 \sigma=\arg(-U,-V),
\]
and the characteristic fields
\[
\bar\partial^+=\cos\alpha\pa_\xi+\sin\alpha\pa_\eta,\quad \bar\partial^-=\cos\beta\pa_\xi+\sin\beta\pa_\eta,\quad \bar\partial^0=-\cos\sigma\pa_\xi-\sin\sigma\pa_\eta.
\]
It is emphasized that, due to relativistic effects, \(\sigma\) generally does not satisfy \(\sigma=(\alpha+\beta)/2\) as in the classical compressible Euler equations.

We adopt the following shorthand notation:
\begin{align*}
\begin{split}
e_\vartheta=&(\cos\vartheta,\sin\vartheta),\qquad \qquad \quad \
 n_\vartheta=(-\sin\vartheta,\cos\vartheta), \\
 x_{n_\vartheta}=&-\xi\sin\vartheta+\eta\cos\vartheta,\qquad \ \
 x_{t_\vartheta}=\xi\cos\vartheta+\eta\sin\vartheta,\\
 U_{n_\vartheta}=&-U\sin\vartheta+V\cos\vartheta,\qquad
 U_{t_\vartheta}=U\cos\vartheta+V\sin\vartheta,
\end{split}
\qquad \vartheta=\alpha,\beta.
\end{align*}
Thus $\bar\partial^+=e_\alpha\cdot\nabla$ and $\bar\partial^-=e_\beta\cdot\nabla$, and then by the first equation in \eqref{4.3}
\[
 e_\beta\cdot\bar\partial^+\boldsymbol w=0,\qquad
 e_\alpha\cdot\bar\partial^-\boldsymbol w=0.
\]
Consequently, along a $\Lambda_+$-characteristic $d\boldsymbol w$ is
parallel to $n_\beta$, and along a $\Lambda_-$-characteristic it is
parallel to $n_\alpha$. In the following calculation, we take
$\psi=\beta$ in the first case and $\psi=\alpha$ in the second. The characteristic directions are understood
through the unit vectors $e_\alpha$ and $e_\beta$.
The identities in angle variables extend by
continuity to vertical characteristic directions
as long as the two characteristic directions
remain distinct.

From \eqref{2.5}, one has ${\rm d}(h\Gamma)=\varepsilon\boldsymbol x\cdot {\rm d}\boldsymbol w$, and then inserts it into \eqref{2.6a} to obtain
\begin{align}\label{4.5}
 h{\rm d}h=-\varepsilon h\Gamma(U, V)\cdot {\rm d}\boldsymbol w =-\varepsilon h\Gamma((U, V)\cdot n_\psi) n_\psi\cdot {\rm d}\boldsymbol w
 =-\varepsilon h\Gamma U_{n_\psi}\,n_\psi\cdot {\rm d}\boldsymbol w.
\end{align}
Since ${\rm d}\boldsymbol w=(n_\psi\cdot {\rm d}\boldsymbol w)n_\psi$,
differentiation of $\boldsymbol u=\boldsymbol w/(h\Gamma)$ gives
\[
 {\rm d}\boldsymbol u
 =\frac{n_\psi\cdot {\rm d}\boldsymbol w}{h\Gamma}
   (n_\psi-\varepsilon x_{n_\psi}\boldsymbol u).
\]
Combining these identities with \eqref{4.5} and the formula for $\mathrm dh/h$ gives
\begin{equation}\label{4.6}
 {\rm d}\boldsymbol u
 =-\frac{a[1-\varepsilon(u^2+v^2)]}
         {\kappa(1+\varepsilon a^2/\gamma)U_{n_\psi}}
   (n_\psi-\varepsilon x_{n_\psi}\boldsymbol u)\,{\rm d}a.
\end{equation}

By \eqref{4.1a}, we have for $\vartheta=\alpha,\beta$
\[
\begin{aligned}
0={}&[a^2(1-\varepsilon\xi^2)-KU^2]\sin^2\vartheta\\
&+2[\varepsilon a^2\xi\eta+KUV]\sin\vartheta\cos\vartheta\\
&+[a^2(1-\varepsilon\eta^2)-KV^2]\cos^2\vartheta\\
={}&a^2\!\left[1-\varepsilon(-\xi\sin\vartheta+\eta\cos\vartheta)^2\right]
-K(-U\sin\vartheta+V\cos\vartheta)^2,
\end{aligned}
\]
which means that
\[
K U_{n_\vartheta}^2=a^2(1-\varepsilon x_{n_\vartheta}^2).
\]
Thus
\begin{equation}\label{4.7}
 U_{n_\alpha}=\frac{a\sqrt{1-\varepsilon x_{n_\alpha}^2}}{\sqrt K},\qquad
 U_{n_\beta}=-\frac{a\sqrt{1-\varepsilon x_{n_\beta}^2}}{\sqrt K}.
\end{equation}
Here, depending on the specific problem, we take the former quantity positive and the latter negative.

For either $\vartheta=\alpha$ or $\vartheta=\beta$, one has by \eqref{4.7}
\[
 U_{n_\vartheta}^2=
 \frac{a^2[1-\varepsilon(u^2+v^2)]}{1-\varepsilon a^2}
 (1-\varepsilon x_{n_\vartheta}^2),
\]
from which we obtain
\begin{align}\label{4.8}
 \frac{{\rm d}U_{n_\vartheta}}{U_{n_\vartheta}}
 =\frac{{\rm d}a}{a(1-\varepsilon a^2)}
  -\frac{\varepsilon\boldsymbol u\cdot {\rm d}\boldsymbol u}
         {1-\varepsilon(u^2+v^2)}
  -\frac{\varepsilon x_{n_\vartheta}\,{\rm d}x_{n_\vartheta}}{1-\varepsilon x_{n_\vartheta}^2}.
\end{align}
Note that
\begin{align*}
 {\rm d}U_{n_\vartheta}
 &=n_\vartheta\cdot({\rm d}\boldsymbol u-{\rm d}\boldsymbol x)
   -U_{t_\vartheta}\,{\rm d}\vartheta,\\
 {\rm d}x_{n_\vartheta}
 &=n_\vartheta\cdot {\rm d}\boldsymbol x-x_{t_\vartheta}\,{\rm d}\vartheta.
\end{align*}
Substituting these expressions into \eqref{4.8} yields
\begin{equation}\label{4.9}
\begin{aligned}
 a{\rm d}\vartheta
 ={}&\fr{a}{H_\vartheta}\left(n_\vartheta+
 \frac{\varepsilon U_{n_\vartheta}\boldsymbol u}
      {1-\varepsilon(u^2+v^2)}\right)\cdot {\rm d}\boldsymbol u
 -\frac{U_{n_\vartheta}}{H_\vartheta(1-\varepsilon a^2)}\,{\rm d}a\\
 &-\fr{a}{H_\vartheta}\left(1-\frac{\varepsilon U_{n_\vartheta}x_{n_\vartheta}}
                       {1-\varepsilon x_{n_\vartheta}^2}\right)
      n_\vartheta\cdot {\rm d}\boldsymbol x,
\end{aligned}
\end{equation}
where
\[
 H_\vartheta=U_{t_\vartheta}
       +\frac{\varepsilon U_{n_\vartheta}x_{n_\vartheta}x_{t_\vartheta}}
              {1-\varepsilon x_{n_\vartheta}^2}.
\]
Now we insert \eqref{4.6} into \eqref{4.9} to obtain
\begin{equation}\label{4.10}
\begin{aligned}
 a{\rm d}\vartheta
 =&A(\vartheta,\psi)\,{\rm d}a -\fr{a}{H_\vartheta}\left(1-\frac{\varepsilon U_{n_\vartheta}x_{n_\vartheta}}
                       {1-\varepsilon x_{n_\vartheta}^2}\right)
      n_\vartheta\cdot {\rm d}\boldsymbol x.
\end{aligned}
\end{equation}
where
\begin{align*}
A(\vartheta,\psi)=-\frac{1}{H_\vartheta}\bigg\{&
 \frac{a^2[1-\varepsilon(u^2+v^2)]
       [\cos(\vartheta-\psi)-\varepsilon x_{n_\vartheta}x_{n_\psi}]}
      {\kappa(1+\varepsilon a^2/\gamma)U_{n_\psi}} \\
 &+U_{n_\vartheta}\left[
  \frac{\varepsilon a^2}{\kappa(1+\varepsilon a^2/\gamma)}
  +\frac{1}{1-\varepsilon a^2}\right]\bigg\}.
\end{align*}
Here the following relation is used
\begin{align*}
 &[1-\varepsilon(u^2+v^2)]
 \left(n_\vartheta+
 \frac{\varepsilon U_{n_\vartheta}\boldsymbol u}
      {1-\varepsilon(u^2+v^2)}\right)
 \cdot(n_\psi-\varepsilon x_{n_\psi}\boldsymbol u)\\
=&[1-\varepsilon(u^2+v^2)]
  [\cos(\vartheta-\psi)-\varepsilon x_{n_\vartheta}x_{n_\psi}]
  +\varepsilon U_{n_\vartheta}U_{n_\psi}.
\end{align*}
The last term in \eqref{4.10} determines the inhomogeneous terms. Indeed,
$\bar\partial^+\boldsymbol x=e_\alpha$ and $\bar\partial^-\boldsymbol x=e_\beta$, while
\[
 n_\alpha\cdot e_\alpha=n_\beta\cdot e_\beta=0,\qquad
 n_\beta\cdot e_\alpha=\sin(2\delta),\qquad
 n_\alpha\cdot e_\beta=-\sin(2\delta).
\]

We have thus derived the four first-order relations
\begin{equation}\label{4.11}
\left\{
\begin{array}{ll}
 a\bar\partial^+\alpha=A_{++}\bar\partial^+a, \qquad \qquad \quad \
 a\bar\partial^+\beta=A_{+-}\bar\partial^+a+F_{+-},\\[6pt]
 a\bar\partial^-\alpha=A_{-+}\bar\partial^-a+F_{-+}, \qquad
 a\bar\partial^-\beta=A_{--}\bar\partial^-a,
\end{array}
\right.
\end{equation}
where
\begin{align}\label{4.12}
\begin{split}
A_{++}=&A(\alpha,\beta),\quad A_{+-}=A(\beta,\beta),\quad A_{-+}=A(\alpha,\alpha),\quad A_{--}=A(\beta,\alpha), \\
F_{+-}=&-\frac{a\sin(2\delta)}{H_\beta}
 \left(1-\frac{\varepsilon U_{n_\beta}x_{n_\beta}}{1-\varepsilon x_{n_\beta}^2}\right), \quad F_{-+}
 =\frac{a\sin(2\delta)}{H_\alpha}
 \left(1-\frac{\varepsilon U_{n_\alpha}x_{n_\alpha}}{1-\varepsilon x_{n_\alpha}^2}\right).
\end{split}
\end{align}
Moreover, it follows by \eqref{4.6} that
\begin{equation}\label{4.12a}
\bar\partial^+\boldsymbol u=\boldsymbol{P}_+\,\bar\partial^+a,\qquad
\bar\partial^-\boldsymbol u=\boldsymbol{P}_-\,\bar\partial^-a,
\qquad \boldsymbol u=(u,v),
\end{equation}
where
\begin{align}\label{4.12b}
\begin{split}
\boldsymbol{P}_+
&=-\frac{a[1-\varepsilon(u^2+v^2)]}
        {\kappa(1+\varepsilon a^2/\gamma)\,U_{n_\beta}}
   \bigl(n_\beta-\varepsilon x_{n_\beta}\boldsymbol u\bigr),\\[4pt]
\boldsymbol{P}_-
&=-\frac{a[1-\varepsilon(u^2+v^2)]}
        {\kappa(1+\varepsilon a^2/\gamma)\,U_{n_\alpha}}
   \bigl(n_\alpha-\varepsilon x_{n_\alpha}\boldsymbol u\bigr).
\end{split}
\end{align}

Since $\sigma=\arg(-U,-V)$, the unit pseudo-flow direction is $-e_\sigma$. Resolving this vector along $e_\alpha,e_\beta$ gives
\begin{equation}\label{4.13}
 \bar\partial^0
 =-\frac{\sin(\sigma-\beta)}{\sin(2\delta)}\bar\partial^+
  -\frac{\sin(\alpha-\sigma)}{\sin(2\delta)}\bar\partial^-.
\end{equation}
Moreover, we also have by \eqref{4.11}
\[
 \bar\partial^+a
 =\frac{a\bar\partial^+\beta-F_{+-}}{A_{+-}},\qquad
 \bar\partial^-a
 =\frac{a\bar\partial^-\alpha-F_{-+}}{A_{-+}}.
\]
Hence we obtain
\begin{equation}\label{4.15}
\left\{
\begin{aligned}
 a\bar\partial^+\alpha
 &=\frac{A_{++}}{A_{+-}}
   \bigl(a\bar\partial^+\beta-F_{+-}\bigr),\\[3pt]
 a\bar\partial^-\beta
 &=\frac{A_{--}}{A_{-+}}
   \bigl(a\bar\partial^-\alpha-F_{-+}\bigr),\\[3pt]
 \bar\partial^0 a
 &=-\frac{1}{\sin(2\delta)}
 \left\{
 \sin(\sigma-\beta)\,
 \frac{a\bar\partial^+\beta-F_{+-}}{A_{+-}}
 +
 \sin(\alpha-\sigma)\,
 \frac{a\bar\partial^-\alpha-F_{-+}}{A_{-+}}
 \right\}.
\end{aligned}
\right.
\end{equation}

\paragraph{Evaluation of the coefficients.} The coefficients in \eqref{4.15} depend on $\boldsymbol x$, $a$, $\alpha$ and $\beta$. Resolving $(U,V)$ along $e_\alpha,e_\beta$
and using \eqref{4.7} gives
\begin{equation}\label{4.16}
 (U,V)
 =\frac{U_{n_\beta}e_\alpha-U_{n_\alpha}e_\beta}{\sin(2\delta)}
 =-\frac{a}{\sqrt K}\,
   \frac{\sqrt{1-\varepsilon x_{n_\beta}^2} e_\alpha+\sqrt{1-\varepsilon x_{n_\alpha}^2} e_\beta}{\sin(2\delta)},
\end{equation}
from which we obtain
\[
 \frac{U_{t_\alpha}}{U_{n_\alpha}}
 =-\frac{\sqrt{1-\varepsilon x_{n_\beta}^2}/\sqrt{1-\varepsilon x_{n_\alpha}^2}+\cos(2\delta)}{\sin(2\delta)},\quad
 \frac{U_{t_\beta}}{U_{n_\beta}}
 = \frac{\sqrt{1-\varepsilon x_{n_\alpha}^2}/\sqrt{1-\varepsilon x_{n_\beta}^2}+\cos(2\delta)}{\sin(2\delta)}.
\]
Thus we have
\begin{equation}\label{4.17}
\begin{aligned}
\frac{H_\alpha}{U_{n_\alpha}}
 &=-\frac{\sqrt{1-\varepsilon x_{n_\beta}^2}/\sqrt{1-\varepsilon x_{n_\alpha}^2}+\cos(2\delta)}{\sin(2\delta)}
   +\frac{\varepsilon x_{n_\alpha}x_{t_\alpha}}{1-\varepsilon x_{n_\alpha}^2},\\[3pt]
 \frac{H_\beta}{U_{n_\beta}}
 &= \frac{\sqrt{1-\varepsilon x_{n_\alpha}^2}/\sqrt{1-\varepsilon x_{n_\beta}^2}+\cos(2\delta)}{\sin(2\delta)}
   +\frac{\varepsilon x_{n_\beta}x_{t_\beta}}{1-\varepsilon x_{n_\beta}^2}.
\end{aligned}
\end{equation}

It follows by \eqref{4.7} that
\[
 \frac{a^2[1-\varepsilon(u^2+v^2)]}
      {U_{n_\alpha}U_{n_\beta}}
 =-\frac{1-\varepsilon a^2}{\sqrt{1-\varepsilon x_{n_\alpha}^2}\sqrt{1-\varepsilon x_{n_\beta}^2}}.
\]
Accordingly, the common factor in $A_{++}$ and $A_{--}$ is
\begin{equation}\label{4.18}
 \Omega_{\mathrm{rel}}
 =\frac{1-\varepsilon a^2}{\kappa(1+\varepsilon a^2/\gamma)}
  \frac{\cos(2\delta)-\varepsilon x_{n_\alpha}x_{n_\beta}}
       {\sqrt{1-\varepsilon x_{n_\alpha}^2}\sqrt{1-\varepsilon x_{n_\beta}^2}}
 -\frac{\varepsilon a^2}{\kappa(1+\varepsilon a^2/\gamma)}
 -\frac{1}{1-\varepsilon a^2}.
\end{equation}
Applying \eqref{4.7} again gives
\begin{equation}\label{4.19}
 a^2[1-\varepsilon(u^2+v^2)](1-\varepsilon x_{n_\vartheta}^2)
 =(1-\varepsilon a^2)U_{n_\vartheta}^2.
\end{equation}
One puts \eqref{4.18} and \eqref{4.19} into \eqref{4.12} to deduce the four coefficients:
\begin{equation}\label{4.20}
\begin{aligned}
 A_{++}
 &=\frac{\Omega_{\mathrm{rel}}}{H_\alpha/U_{n_\alpha}},
 & A_{--}
 &=\frac{\Omega_{\mathrm{rel}}}{H_\beta/U_{n_\beta}},\\[4pt]
 A_{+-}
 &=-\frac{\displaystyle
    \frac{1}{\kappa(1+\varepsilon a^2/\gamma)}
    +\frac{1}{1-\varepsilon a^2}}
    {H_\beta/U_{n_\beta}},
 & A_{-+}
 &=-\frac{\displaystyle
    \frac{1}{\kappa(1+\varepsilon a^2/\gamma)}
    +\frac{1}{1-\varepsilon a^2}}
    {H_\alpha/U_{n_\alpha}}.
\end{aligned}
\end{equation}
For the two inhomogeneous terms $F_{+-}$ and $F_{-+}$, we also have
\begin{equation}\label{4.21}
\begin{aligned}
 F_{+-}
 &=\frac{\sin(2\delta)}{H_\beta/U_{n_\beta}}
   \left(\frac{\sqrt K}{\sqrt{1-\varepsilon x_{n_\beta}^2}}
         +\frac{\varepsilon a\,x_{n_\beta}}{1-\varepsilon x_{n_\beta}^2}\right),\\[3pt]
 F_{-+}
 &=\frac{\sin(2\delta)}{H_\alpha/U_{n_\alpha}}
   \left(\frac{\sqrt K}{\sqrt{1-\varepsilon x_{n_\alpha}^2}}
         -\frac{\varepsilon a\,x_{n_\alpha}}{1-\varepsilon x_{n_\alpha}^2}\right).
\end{aligned}
\end{equation}

It remains to eliminate the physical velocity from $K$.
For this calculation only, we write
\[
 \boldsymbol d
 =\frac{\sqrt{1-\varepsilon x_{n_\beta}^2} e_\alpha+\sqrt{1-\varepsilon x_{n_\alpha}^2} e_\beta}{\sin(2\delta)}.
\]
Then one has by \eqref{4.7}
\begin{align}\label{4.7a}
\boldsymbol u=\boldsymbol x-\fr{a\boldsymbol d}{\sqrt K}.
\end{align}
Substituting the above into the relation $K(1-\varepsilon|\boldsymbol u|^2)
=1-\varepsilon a^2$ yields a quadratic equation in $\sqrt K$:
\[
 (1-\varepsilon|\boldsymbol x|^2)K
 +2\varepsilon a[(\xi,\eta)\cdot\boldsymbol d]\sqrt K
 -(1-\varepsilon a^2+\varepsilon a^2|\boldsymbol d|^2)=0,
\]
from which we obtain for $\eps (\xi^2+\eta^2)<1$
\begin{equation}\label{4.22}
 \sqrt K=
 \frac{
 \sqrt{\varepsilon^2a^2(\boldsymbol x\cdot\boldsymbol d)^2
 +(1-\varepsilon|\boldsymbol x|^2)
  (1-\varepsilon a^2+\varepsilon a^2|\boldsymbol d|^2)}
 -\varepsilon a(\boldsymbol x\cdot\boldsymbol d)}
 {1-\varepsilon|\boldsymbol x|^2}.
\end{equation}

Finally, for the coefficients in the third equation of \eqref{4.15}, we directly calculate
\begin{equation}\label{4.23}
\begin{aligned}
 \frac{\sin(\sigma-\beta)}{\sin(2\delta)}
 &=\frac{\sqrt{1-\varepsilon x_{n_\beta}^2}}
 {\sqrt{(1-\varepsilon x_{n_\alpha}^2)+(1-\varepsilon x_{n_\beta}^2)+2\sqrt{1-\varepsilon x_{n_\alpha}^2} \sqrt{1-\varepsilon x_{n_\beta}^2}\cos(2\delta)}},\\[3pt]
 \frac{\sin(\alpha-\sigma)}{\sin(2\delta)}
 &=\frac{\sqrt{1-\varepsilon x_{n_\alpha}^2}}
 {\sqrt{(1-\varepsilon x_{n_\alpha}^2)+(1-\varepsilon x_{n_\beta}^2)+2\sqrt{1-\varepsilon x_{n_\alpha}^2} \sqrt{1-\varepsilon x_{n_\beta}^2}\cos(2\delta)}}.
\end{aligned}
\end{equation}

\subsection{Characteristic decompositions for angle variables}\label{S43}

\begin{prop}
For the variable $a$, we have the following characteristic decompositions
\begin{equation}\label{4.24}
\begin{aligned}
 a\bar\partial^+\bar\partial^-a
 &=
 \bar\partial^-a
 \left\{
 \frac{F_{-+}-\cos(2\delta)F_{+-}}{\sin(2\delta)}
 +\frac{A_{-+}}{\sin(2\delta)}\,\bar\partial^-a
 +M_+\,\bar\partial^+a
 \right\},\\[4pt]
 a\bar\partial^-\bar\partial^+a
 &=
 \bar\partial^+a
 \left\{
 \frac{\cos(2\delta)F_{-+}-F_{+-}}{\sin(2\delta)}
 -\frac{A_{+-}}{\sin(2\delta)}\,\bar\partial^+a
 +M_-\,\bar\partial^-a
 \right\}.
\end{aligned}
\end{equation}
where
\begin{equation}\label{4.25}
\begin{aligned}
 M_+
 ={}&-\cot(2\delta)(A_{+-}+A_{++})
 -\frac{\sqrt{1-\varepsilon x_{n_\alpha}^2}}{\sqrt{1-\varepsilon x_{n_\beta}^2}}\frac{A_{--}}{\sin(2\delta)}
 +\frac{\varepsilon x_{n_\alpha}x_{t_\alpha}}{1-\varepsilon x_{n_\alpha}^2}A_{++}\\
 &+\frac{\varepsilon a^2}{1-\varepsilon a^2}
 -\frac{2\varepsilon a^2}
        {\gamma(\gamma-1)(1+\varepsilon a^2/\gamma)},\\[4pt]
 M_-
 ={}&\cot(2\delta)(A_{-+}+A_{--})
 +\frac{\sqrt{1-\varepsilon x_{n_\beta}^2}}{\sqrt{1-\varepsilon x_{n_\alpha}^2}}\frac{A_{++}}{\sin(2\delta)}
 +\frac{\varepsilon x_{n_\beta}x_{t_\beta}}{1-\varepsilon x_{n_\beta}^2}A_{--}\\
 &+\frac{\varepsilon a^2}{1-\varepsilon a^2}
 -\frac{2\varepsilon a^2}
        {\gamma(\gamma-1)(1+\varepsilon a^2/\gamma)} .
\end{aligned}
\end{equation}
\end{prop}
\begin{proof}
The proof is divided into several steps.

\paragraph{Characteristic derivatives of the weighted velocity.}
The basic relation
\[
 \frac{{\rm d}h}{h}
 =\frac{\varepsilon a}{\kappa(1+\varepsilon a^2/\gamma)}\,{\rm d}a
\]
together with \eqref{4.5} gives
\[
 {\rm d}\boldsymbol w
 =-\frac{ah}{\kappa(1+\varepsilon a^2/\gamma)\Gamma U_{n_\psi}}\,
   n_\psi\,{\rm d}a.
\]
Thus we have by \eqref{4.7}
\begin{align}\label{4.26}
\begin{split}
 \bar\partial^+\boldsymbol w
 =&\frac{G(a)n_\beta}{\sqrt{1-\varepsilon x_{n_\beta}^2}}\,\bar\partial^+a,\\
 \bar\partial^-\boldsymbol w
 =&-\frac{G(a)n_\alpha}{\sqrt{1-\varepsilon x_{n_\alpha}^2}}\,\bar\partial^-a,
 \end{split} \qquad
 G(a)=\frac{h\sqrt{1-\varepsilon a^2}}
            {\kappa(1+\varepsilon a^2/\gamma)}.
\end{align}

\paragraph{The commutator of the second-order derivatives.}
For a twice differentiable scalar function $f$, the Cartesian
second derivatives cancel in the commutator. Differentiating the
two tangent vectors gives
\begin{align*}
 [\bar\partial^+,\bar\partial^-]f
 &:=\bar\partial^+\bar\partial^-f-\bar\partial^-\bar\partial^+f=\big[(\bar\partial^+\beta)n_\beta
       -(\bar\partial^-\alpha)n_\alpha\big]\cdot\nabla f.
\end{align*}
To resolve the normals along the two acoustic tangents, one can use
\[
 n_\beta=\frac{e_\alpha-\cos(2\delta)e_\beta}{\sin(2\delta)},
 \qquad
 n_\alpha=\frac{\cos(2\delta)e_\alpha-e_\beta}{\sin(2\delta)}.
\]
It follows that
\begin{equation}\label{4.27}
[\bar\partial^+,\bar\partial^-]f =
 \frac{\bar\partial^+\beta-\cos(2\delta)\bar\partial^-\alpha}
      {\sin(2\delta)}\,\bar\partial^+f +\frac{\bar\partial^-\alpha-\cos(2\delta)\bar\partial^+\beta}
       {\sin(2\delta)}\,\bar\partial^-f.
\end{equation}
We apply this identity componentwise to $\boldsymbol w$. Projection
onto $e_\beta$ isolates $\bar\partial^+\bar\partial^-a$, whereas
projection onto $e_\alpha$ isolates $\bar\partial^-\bar\partial^+a$.

\paragraph{Projection onto \(e_\beta\).}
Differentiate the second equation in \eqref{4.26} along the plus
direction and the first equation along the minus direction. Applying
the product rule and using ${\rm d} n_\theta=-e_\theta\,{\rm d}\theta$, we obtain
\begin{align}\label{4.28}
 \bar\partial^+\bar\partial^-\boldsymbol w
 ={}&
 -\frac{G(a)}{\sqrt{1-\varepsilon x_{n_\alpha}^2}}n_\alpha\,\bar\partial^+\bar\partial^-a
 -\bar\partial^+\!\left(\frac{G(a)}{\sqrt{1-\varepsilon x_{n_\alpha}^2}}\right)
       n_\alpha\,\bar\partial^-a \notag \\
 &+\frac{G(a)}{\sqrt{1-\varepsilon x_{n_\alpha}^2}}e_\alpha
       (\bar\partial^+\alpha)\bar\partial^-a,
\end{align}
and
\begin{align}\label{4.29}
 \bar\partial^-\bar\partial^+\boldsymbol w
 ={}&
 \frac{G(a)}{\sqrt{1-\varepsilon x_{n_\beta}^2}}n_\beta\,\bar\partial^-\bar\partial^+a
 +\bar\partial^-\!\left(\frac{G(a)}{\sqrt{1-\varepsilon x_{n_\beta}^2}}\right)
       n_\beta\,\bar\partial^+a \notag \\
 &-\frac{G(a)}{\sqrt{1-\varepsilon x_{n_\beta}^2}}e_\beta
       (\bar\partial^-\beta)\bar\partial^+a.
\end{align}
Taking the difference of \eqref{4.28} and \eqref{4.29} and projecting onto $e_\beta$, we obtain
\begin{align}\label{4.30}
 e_\beta\cdot[\bar\partial^+,\bar\partial^-]\boldsymbol w
 ={}&
 \frac{G(a)\sin(2\delta)}{\sqrt{1-\varepsilon x_{n_\alpha}^2}}\,\bar\partial^+\bar\partial^-a +\sin(2\delta)\bar\partial^+\!\left(\frac{G(a)}{\sqrt{1-\varepsilon x_{n_\alpha}^2}}\right)
        \bar\partial^-a \notag
 \\&
 +\frac{G(a)\cos(2\delta)}{\sqrt{1-\varepsilon x_{n_\alpha}^2}}
        (\bar\partial^+\alpha)\bar\partial^-a+\frac{G(a)}{\sqrt{1-\varepsilon x_{n_\beta}^2}}(\bar\partial^-\beta)\bar\partial^+a.
\end{align}
Here the following relations are used
\[
 e_\beta\cdot n_\alpha=-\sin(2\delta),\qquad
 e_\beta\cdot n_\beta=0,\qquad
 e_\beta\cdot e_\alpha=\cos(2\delta).
\]
Moreover, \eqref{4.26} gives
\[
 e_\beta\cdot\bar\partial^+\boldsymbol w=0,\qquad
 e_\beta\cdot\bar\partial^-\boldsymbol w
 =\frac{G(a)}{\sqrt{1-\varepsilon x_{n_\alpha}^2}}\sin(2\delta)\,\bar\partial^-a,
\]
which together with \eqref{4.27} and \eqref{4.30} yields
\begin{equation}\label{4.31}
\begin{aligned}
 \bar\partial^+\bar\partial^-a
 ={}&
 \left\{
 \frac{\bar\partial^-\alpha-\cos(2\delta)\bar\partial^+\beta}
      {\sin(2\delta)}
 -\bar\partial^+\ln\frac{G(a)}{\sqrt{1-\varepsilon x_{n_\alpha}^2}}
 -\cot(2\delta)\bar\partial^+\alpha
 \right\}\bar\partial^-a\\
 &-\frac{\sqrt{1-\varepsilon x_{n_\alpha}^2}}{\sqrt{1-\varepsilon x_{n_\beta}^2}}
   \frac{\bar\partial^-\beta}{\sin(2\delta)}\,\bar\partial^+a.
\end{aligned}
\end{equation}

Similarly, one has
\begin{equation}\label{4.32}
\begin{aligned}
 \bar\partial^-\bar\partial^+a
 ={}&
 \left\{
 -\frac{\bar\partial^+\beta-\cos(2\delta)\bar\partial^-\alpha}
       {\sin(2\delta)}
 -\bar\partial^-\ln\frac{G(a)}{\sqrt{1-\varepsilon x_{n_\beta}^2}}
 +\cot(2\delta)\bar\partial^-\beta
 \right\}\bar\partial^+a\\
 &+\frac{\sqrt{1-\varepsilon x_{n_\beta}^2}}{\sqrt{1-\varepsilon x_{n_\alpha}^2}}
   \frac{\bar\partial^+\alpha}{\sin(2\delta)}\,\bar\partial^-a.
\end{aligned}
\end{equation}

\paragraph{Evaluation of the logarithmic derivatives.}
First, since $\bar\partial^+(\xi,\eta)=e_\alpha$ and
$\bar\partial^+n_\alpha=-e_\alpha\bar\partial^+\alpha$, we have
\[
 \bar\partial^+x_{n_\alpha}
 =e_\alpha\cdot n_\alpha
  -[(\xi,\eta)\cdot e_\alpha]\bar\partial^+\alpha
 =-x_{t_\alpha}\bar\partial^+\alpha .
\]
Then we directly compute
\begin{equation}\label{4.33}
 \bar\partial^+\ln \sqrt{1-\varepsilon x_{n_\alpha}^2}
 =\frac{\varepsilon x_{n_\alpha}x_{t_\alpha}}{1-\varepsilon x_{n_\alpha}^2}
    \bar\partial^+\alpha,\qquad
 \bar\partial^-\ln \sqrt{1-\varepsilon x_{n_\beta}^2}
 =\frac{\varepsilon x_{n_\beta}x_{t_\beta}}{1-\varepsilon x_{n_\beta}^2}
    \bar\partial^-\beta.
\end{equation}
Next, using the explicit expression for $h$,
\[
 G(a)=\frac{1}{\kappa}
       (1-\varepsilon a^2)^{1/2}
       (1+\varepsilon a^2/\gamma)^{1/(\gamma-1)}.
\]
Logarithmic differentiation with respect to $a$ gives
\begin{equation}\label{4.34}
 -\frac{aG'(a)}{G(a)}
 =\frac{\varepsilon a^2}{1-\varepsilon a^2}
  -\frac{2\varepsilon a^2}
         {\gamma(\gamma-1)(1+\varepsilon a^2/\gamma)}.
\end{equation}

\paragraph{Substitution of the first-order equations.}
We calculate by \eqref{4.11},
\begin{align*}
 \frac{a\bar\partial^-\alpha-\cos(2\delta)a\bar\partial^+\beta}
      {\sin(2\delta)}
 ={}&
 \frac{F_{-+}-\cos(2\delta)F_{+-}}{\sin(2\delta)}
 +\frac{A_{-+}}{\sin(2\delta)}\,\bar\partial^-a
 -\cot(2\delta)A_{+-}\bar\partial^+a.
\end{align*}
Moreover, one has
\begin{align*}
 &-a\bar\partial^+\log\frac{G(a)}{\sqrt{1-\varepsilon x_{n_\alpha}^2}}
 -a\cot(2\delta)\bar\partial^+\alpha \\
 =&\left(
 -\frac{aG'(a)}{G(a)}
 +\frac{\varepsilon x_{n_\alpha}x_{t_\alpha}}{1-\varepsilon x_{n_\alpha}^2}A_{++}
 -\cot(2\delta)A_{++}
 \right)\bar\partial^+a.
\end{align*}
Finally, the last term in \eqref{4.31}, multiplied
by $a$, is
\[
 -\frac{\sqrt{1-\varepsilon x_{n_\alpha}^2}}{\sqrt{1-\varepsilon x_{n_\beta}^2}}\,
   \frac{A_{--}}{\sin(2\delta)}
   (\bar\partial^+a)(\bar\partial^-a).
\]
Collecting the above relations and substituting them into \eqref{4.31} yields the first equation for \eqref{4.24}. The second one follows similarly.
\end{proof}

\begin{prop}
For the variables $\alpha$ and $\beta$, we have the following characteristic decompositions
\begin{equation}\label{4.35}
\begin{aligned}
 a\bar\partial^+\bar\partial^-\alpha
 +\mathcal M_1\bar\partial^-\alpha
 &=\mathcal N_1\bar\partial^+a,\\[4pt]
 a\bar\partial^-\bar\partial^+\beta
 +\mathcal M_2\bar\partial^+\beta
 &=\mathcal N_2\bar\partial^-a,
\end{aligned}
\end{equation}
where
\begin{equation}\label{4.36}
\begin{aligned}
 \mathcal M_1
 ={}&-a\fr{\bar\partial^+A_{-+}}{A_{-+}}
 +(1-M_+)\bar\partial^+a
 +\frac{F_{-+}+\cos(2\delta)F_{+-}-a\bar\partial^-\alpha}
       {\sin(2\delta)},\\[4pt]
 \mathcal M_2
 ={}&-a\fr{\bar\partial^-A_{+-}}{A_{+-}}
 +(1-M_-)\bar\partial^-a
 +\frac{a\bar\partial^+\beta-F_{+-}-\cos(2\delta)F_{-+}}
       {\sin(2\delta)},
\end{aligned}
\end{equation}
and
\begin{equation}\label{4.37}
\begin{aligned}
 \mathcal N_1
 ={}& A_{-+}
 \left(\partial_a+\boldsymbol{P}_+\cdot\nabla_{\boldsymbol u}
       +\frac{A_{++}}a\partial_\alpha
       +\frac{A_{+-}}a\partial_\beta\right)
       \left(\frac{F_{-+}}{A_{-+}}\right)
 -\frac{F_{-+}M_+}{a},\\[4pt]
 \mathcal N_2
 ={}& A_{+-}
 \left(\partial_a+\boldsymbol{P}_-\cdot\nabla_{\boldsymbol u}
       +\frac{A_{-+}}a\partial_\alpha
       +\frac{A_{--}}a\partial_\beta\right)
       \left(\frac{F_{+-}}{A_{+-}}\right)
 -\frac{F_{+-}M_-}{a}.
\end{aligned}
\end{equation}
Here the coefficients $\mathcal M_i$ and $\mathcal N_i$ depend only on the local state and its derivatives.
\end{prop}
\begin{proof}
We derive the equations \eqref{4.35} from the first-order angle
relations in \eqref{4.11}.

From \eqref{4.11}, we first write
\[
 a\bar\partial^-\alpha
 =A_{-+}\left(\bar\partial^-a+\frac{F_{-+}}{A_{-+}}\right).
\]
Differentiating the above along $\bar\partial^+$ gives
\begin{equation}\label{4.38}
\begin{aligned}
a\bar\partial^+\bar\partial^-\alpha
 =
 \left(a\fr{\bar\partial^+A_{-+}}{A_{-+}}-\bar\partial^+a\right)
       \bar\partial^-\alpha
+A_{-+}\bar\partial^+\bar\partial^-a
  +A_{-+}\bar\partial^+\left(\frac{F_{-+}}{A_{-+}}\right).
\end{aligned}
\end{equation}

To calculate the last term in \eqref{4.38}, we obtain by \eqref{4.20} and \eqref{4.21}
\begin{align}\label{4.39}
 \frac{F_{-+}}{A_{-+}}
 &=
 -\frac{a\sin(2\delta)}
 {\displaystyle\frac{1}{\kappa(1+\varepsilon a^2/\gamma)}
  +\displaystyle\frac{1}{1-\varepsilon a^2}}
 \left(\frac{1}{U_{n_\alpha}}
       -\frac{\varepsilon x_{n_\alpha}}{1-\varepsilon x_{n_\alpha}^2}\right).
\end{align}
In differentiating this explicit function, we first regard
$(\xi,\eta,\boldsymbol u,a,\alpha,\beta)$ as independent
arguments and then evaluate the result along the solution.

In \eqref{4.39}, the only explicit dependence on $\beta$ is through $\sin(\alpha-\beta)$. Hence
\[
 \partial_\beta\left(\frac{F_{-+}}{A_{-+}}\right)
 =-\cot(2\delta)\frac{F_{-+}}{A_{-+}}.
\]
The explicit spatial derivatives along the respective characteristic
tangents vanish as well. Indeed, with $\boldsymbol u$ and $\theta$
fixed,
\[
 e_\theta\cdot\nabla_{\boldsymbol x}x_{n_\theta}
 =e_\theta\cdot n_\theta=0,\qquad
 e_\theta\cdot\nabla_{\boldsymbol x}U_{n_\theta}
 =-e_\theta\cdot n_\theta=0.
\]
Thus
\[
 e_\alpha\cdot\nabla_{\boldsymbol x}
       \left(\frac{F_{-+}}{A_{-+}}\right)=0.
\]

By \eqref{4.12a} and \eqref{4.11},
\begin{align*}
 \bar\partial^+\left(\frac{F_{-+}}{A_{-+}}\right)
 ={}&
 (\bar\partial^+a)
 \left(\partial_a+\boldsymbol{P}_+\cdot\nabla_{\boldsymbol u}
       +\frac{A_{++}}a\partial_\alpha
       +\frac{A_{+-}}a\partial_\beta\right)
       \left(\frac{F_{-+}}{A_{-+}}\right)\\
 &+\frac{F_{+-}}a\,
       \partial_\beta\left(\frac{F_{-+}}{A_{-+}}\right).
\end{align*}
Putting the above into \eqref{4.38} and utilizing \eqref{4.11} and \eqref{4.24} yields the first desired equation in \eqref{4.35}. The second one can be derived similarly.
\end{proof}

We next derive the characteristic decomposition of $\sigma$. Although these will not be used in the subsequent construction of a priori estimates for the solution, they continue the discussion on characteristic decompositions of \eqref{2.9} and may be applied to other problems in future work.

\begin{prop}
For the variable $\sigma$, we have the following characteristic decompositions
\begin{equation}\label{4.40}
\begin{aligned}
 a\bar\partial^-\bar\partial^+\sigma
 +\mathcal{A}_1\bar\partial^+\sigma
 &=\mathcal{B}_1\bar\partial^-\sigma,\\[3pt]
 a\bar\partial^+\bar\partial^-\sigma
 +\mathcal{A}_2\bar\partial^-\sigma
 &=\mathcal{B}_2\bar\partial^+\sigma,
\end{aligned}
\end{equation}
where
\begin{align}\label{4.41}
\begin{split}
 \mathcal{A}_1=&a\fr{\bar\partial^-W}{W}-M_-\bar\partial^-a+\frac{F_{+-}-\cos(2\delta)F_{-+}
        +A_{+-}(2\bar\partial^+a+W\bar\partial^+\sigma)}
       {\sin(2\delta)}, \\
 \mathcal{A}_2=&a\fr{\bar\partial^+W}{W}-M_+\bar\partial^+a +\frac{\cos(2\delta)F_{+-}-F_{-+}
        -A_{-+}(2\bar\partial^-a-W\bar\partial^-\sigma)}
       {\sin(2\delta)},
\end{split}
\end{align}
and
\begin{align}\label{4.42}
\begin{split}
 \mathcal{B}_1=&
 a\left(\partial_a+\boldsymbol{P}_-\cdot\nabla_{\boldsymbol u}
       +\frac{A_{-+}}a\partial_\alpha
       +\frac{A_{--}}a\partial_\beta\right)
       \left(\frac{WU_{n_\alpha}}{U^2+V^2}\right)
 -M_-\frac{WU_{n_\alpha}}{U^2+V^2}, \\
\mathcal{B}_2=&
 -a\left(\partial_a+\boldsymbol{P}_+\cdot\nabla_{\boldsymbol u}
       +\frac{A_{++}}a\partial_\alpha
       +\frac{A_{+-}}a\partial_\beta\right)
       \left(\frac{WU_{n_\beta}}{U^2+V^2}\right)
 +M_+\frac{WU_{n_\beta}}{U^2+V^2}.
\end{split}
\end{align}
Here
\begin{equation}\label{4.43}
 W=
 \frac{\kappa(1+\varepsilon a^2/\gamma)a
       [(1-\varepsilon x_{n_\alpha}^2)+(1-\varepsilon x_{n_\beta}^2)+2\sqrt{1-\varepsilon x_{n_\alpha}^2} \sqrt{1-\varepsilon x_{n_\beta}^2}\cos(2\delta)]}
 {(1-\varepsilon a^2)\sin(2\delta)
       [\sqrt{1-\varepsilon x_{n_\alpha}^2} \sqrt{1-\varepsilon x_{n_\beta}^2}+\cos(2\delta)
                  -\varepsilon x_{n_\alpha}x_{n_\beta}]}.
\end{equation}
\end{prop}
\begin{proof}
Thanks to the definition $\sigma=\arg(-U,-V)$, one has
\[
 d\sigma
 =-\frac{n_\sigma\cdot({\rm d}\boldsymbol u-{\rm d}\boldsymbol x)}
         {\sqrt{U^2+V^2}}.
\]
Using \eqref{4.12a}, we obtain
\begin{align}\label{4.44}
\begin{split}
 \bar\partial^+\sigma
 &=-\frac{n_\sigma\cdot \boldsymbol{P}_+}{\sqrt{U^2+V^2}}\,\bar\partial^+a
   +\frac{U_{n_\alpha}}{U^2+V^2},\\
 \bar\partial^-\sigma
 &=-\frac{n_\sigma\cdot \boldsymbol{P}_-}{\sqrt{U^2+V^2}}\,\bar\partial^-a
   +\frac{U_{n_\beta}}{U^2+V^2}.
\end{split}
\end{align}
The velocity coefficients can be evaluated by \eqref{4.16}, that is
\begin{equation*}
 (U,V)
 =-\frac{a}{\sqrt K}\,
   \frac{\sqrt{1-\varepsilon x_{n_\beta}^2} e_\alpha+\sqrt{1-\varepsilon x_{n_\alpha}^2} e_\beta}{\sin(2\delta)},
\end{equation*}
which leads to
\[
 n_\sigma=
 \frac{\sqrt{1-\varepsilon x_{n_\beta}^2} n_\alpha+\sqrt{1-\varepsilon x_{n_\alpha}^2} n_\beta}
      {|\sqrt{1-\varepsilon x_{n_\beta}^2} e_\alpha+\sqrt{1-\varepsilon x_{n_\alpha}^2} e_\beta|}.
\]
Since $n_\sigma\cdot\boldsymbol u=x_{n_\sigma}$, we obtain
\begin{align*}
 \frac{n_\sigma\cdot(n_\beta-\varepsilon x_{n_\beta}\boldsymbol u)}
      {\sqrt{1-\varepsilon x_{n_\beta}^2}}
 &=
 \frac{n_\sigma\cdot(n_\alpha-\varepsilon x_{n_\alpha}\boldsymbol u)}
      {\sqrt{1-\varepsilon x_{n_\alpha}^2}}\\
 &=
 \frac{\sqrt{1-\varepsilon x_{n_\alpha}^2} \sqrt{1-\varepsilon x_{n_\beta}^2}+\cos(2\delta)
                    -\varepsilon x_{n_\alpha}x_{n_\beta}}
      {|\sqrt{1-\varepsilon x_{n_\beta}^2} e_\alpha+\sqrt{1-\varepsilon x_{n_\alpha}^2} e_\beta|}.
\end{align*}
Combining \eqref{4.44} and \eqref{4.12b} gives
\begin{equation}\label{4.45}
\begin{aligned}
 \bar\partial^+a
 &=-W\bar\partial^+\sigma+\frac{WU_{n_\alpha}}{U^2+V^2},\\
 \bar\partial^-a
 &= W\bar\partial^-\sigma-\frac{WU_{n_\beta}}{U^2+V^2}.
\end{aligned}
\end{equation}
Here $W$ is given in \eqref{4.43}. The positivity of the denominator of $W$ follows from
\[
 (1-\varepsilon x_{n_\alpha}^2)(1-\varepsilon x_{n_\beta}^2)-
 [\cos(2\delta)-\varepsilon x_{n_\alpha}x_{n_\beta}]^2
 =(1-\varepsilon|\boldsymbol x|^2)\sin^2(2\delta)>0.
\]

Differentiating the first equation of \eqref{4.45} yields
\begin{align}\label{4.46}
 a\bar\partial^-\bar\partial^+\sigma
 ={}&-a \fr{\bar\partial^-W}{W}\bar\partial^+\sigma
 -\frac{a}{W}\bar\partial^-\bar\partial^+a
 +\frac{a}{W}\bar\partial^-
       \left(\frac{WU_{n_\alpha}}{U^2+V^2}\right).
\end{align}
According to \eqref{4.24} and \eqref{4.45}, the middle term of \eqref{4.46} equals
\begin{align}\label{4.47}
 \left(\bar\partial^+\sigma-\frac{U_{n_\alpha}}{U^2+V^2}\right)
 \left[
 \frac{\cos(2\delta)F_{-+}-F_{+-}
                    -A_{+-}\bar\partial^+a}{\sin(2\delta)}
 +M_-\bar\partial^-a
 \right].
\end{align}
Putting \eqref{4.47} into \eqref{4.46}, and collecting the terms proportional to $\bar\partial^+\sigma$ yields
\begin{align}\label{4.48}
\begin{split}
 a\bar\partial^-\bar\partial^+\sigma +\mathcal{A}_1\bar\partial^+\sigma
 =& \frac{a}{W}\bar\partial^-
       \left(\frac{WU_{n_\alpha}}{U^2+V^2}\right)
 -\frac{U_{n_\alpha}}{U^2+V^2}M_-\bar\partial^-a \\
 &+\frac{U_{n_\alpha}}{(U^2+V^2)\sin(2\delta)}
\left(
F_{+-}-\cos(2\delta)F_{-+}
+\frac{A_{+-}WU_{n_\alpha}}{U^2+V^2}
\right).
\end{split}
\end{align}
Here $\mathcal{A}_1$ is given in \eqref{4.41}.

For a state function $f=f(\boldsymbol x,\boldsymbol u,a,\alpha,\beta)$,
we see that
\begin{align*}
 \bar\partial^-f
 ={}&e_\beta\cdot\nabla_{\boldsymbol x}f
     +\frac{F_{-+}}{a}\partial_\alpha f\\
 &+(\bar\partial^-a)
 \left(\partial_a+\boldsymbol{P}_-\cdot\nabla_{\boldsymbol u}
       +\frac{A_{-+}}a\partial_\alpha
       +\frac{A_{--}}a\partial_\beta\right)f.
\end{align*}
Taking $f=WU_{n_\alpha}/(U^2+V^2)$ and applying \eqref{4.45}, we obtain by \eqref{4.48}
\begin{align}\label{4.49}
\begin{split}
 a\bar\partial^-\bar\partial^+\sigma +\mathcal{A}_1\bar\partial^+\sigma
 =& \mathcal{B}_1\bar\partial^-\sigma +\mathcal{S},
\end{split}
\end{align}
where $\mathcal{B}_1$ is given in \eqref{4.42} and
\[
\begin{aligned}
\mathcal{S}=&\frac{a}{W}
\left(e_\beta\cdot\nabla_{\boldsymbol x}
+\frac{F_{-+}}a\partial_\alpha\right)
\left(\frac{WU_{n_\alpha}}{U^2+V^2}\right)
-\frac{U_{n_\beta}}{U^2+V^2}\,\mathcal{B}_1\\
&\qquad
+\frac{U_{n_\alpha}}{(U^2+V^2)\sin(2\delta)}
\left[
F_{+-}-\cos(2\delta)F_{-+}
+\frac{A_{+-}WU_{n_\alpha}}{U^2+V^2}
\right].
\end{aligned}
\]

Next we check that $\mathcal{S}=0$. For this calculation, we denote
\begin{align*}
\begin{split}
 f=&\frac{WU_{n_\alpha}}{U^2+V^2},
 \qquad
 g=\frac{WU_{n_\beta}}{U^2+V^2}, \\
\mathcal E_-
 =&\partial_a+P_-\cdot\nabla_{\boldsymbol u}
   +\frac{A_{-+}}{a}\partial_\alpha
   +\frac{A_{--}}{a}\partial_\beta, \\
X_-=&e_\beta\cdot\nabla_{\boldsymbol x}
       +\frac{F_{-+}}{a}\partial_\alpha
       -g\mathcal E_-.
\end{split}
\end{align*}
With this convention, the first-order relations read
\begin{equation}\label{4.50}
 \bar\partial^+a=f-W\bar\partial^+\sigma,
 \qquad
 \bar\partial^-a=-g+W\bar\partial^-\sigma,
\end{equation}
and for any smooth coefficient $q$, the chain rule gives
\begin{align}\label{4.51}
 \bar\partial^-q
 &=
 \left(e_\beta\cdot\nabla_{\boldsymbol x}
       +\frac{F_{-+}}{a}\partial_\alpha\right)q
 +(\bar\partial^-a)\mathcal E_-q \notag\\
 &=X_-q+W(\bar\partial^-\sigma)\mathcal E_-q.
\end{align}
Moreover, the coefficient $\mathcal{B}_1$ can be rewritten as
\begin{equation}\label{4.52}
 \mathcal{B}_1=a\mathcal E_-f-fM_-.
\end{equation}
Thus we have
\begin{align}\label{4.53}
W\mathcal{S}=
 aX_-f+fgM_-
 +\frac{f}{\sin(2\delta)}
       \bigl[F_{+-}-\cos(2\delta)F_{-+}+A_{+-}f\bigr].
\end{align}
It remains to compute the term $X_-f$.

To proceed, we define the other
characteristic direction $X_+$:
\[
 X_+
 =e_\alpha\cdot\nabla_{\boldsymbol x}
  +\frac{F_{+-}}{a}\partial_\beta
  +f\left(
    \partial_a+\boldsymbol{P}_+\cdot\nabla_{\boldsymbol u}
    +\frac{A_{++}}{a}\partial_\alpha
    +\frac{A_{+-}}{a}\partial_\beta
  \right).
\]
Then the first-order system gives
\begin{equation}\label{4.54}
\begin{aligned}
 X_+a&=f,                 & X_-a&=-g,\\
 aX_+\alpha&=A_{++}f,     & aX_-\beta&=-A_{--}g,\\
 aX_+\beta&=A_{+-}f+F_{+-},
                          & aX_-\alpha&=-A_{-+}g+F_{-+}.
\end{aligned}
\end{equation}
For convention, denote
\[
 [X_+,X_-]q=X_+(X_-q)-X_-(X_+q).
\]
We claim that $X_+$ and $X_-$ satisfy
\begin{equation}\label{4.55}
 [X_+,X_-]
 =
 \frac{X_+\beta-\cos(2\delta)X_-\alpha}
      {\sin(2\delta)}\,X_+
 +
 \frac{X_-\alpha-\cos(2\delta)X_+\beta}
      {\sin(2\delta)}\,X_-.
\end{equation}
The detailed proof of this commutator is presented in the next proposition.

Now we calculate the term $X_-f$. Recalling the definition of $\boldsymbol w=h\Gamma\boldsymbol u$ gives
\[
 X_+\boldsymbol w=\frac{G(a)}{\sqrt{1-\varepsilon x_{n_\beta}^2}}n_\beta f,\qquad
 X_-\boldsymbol w=\frac{G(a)}{\sqrt{1-\varepsilon x_{n_\alpha}^2}}n_\alpha g,
\]
from which and the relations $X_\pm n_\vartheta=-e_\vartheta X_\pm\vartheta$ and $e_\alpha\cdot n_\alpha=0$, we see that
\begin{align*}
 e_\alpha\cdot X_+(X_-\boldsymbol w)
 &=-\frac{G(a)}{\sqrt{1-\varepsilon x_{n_\alpha}^2}}g\,X_+\alpha,\\
 e_\alpha\cdot X_-(X_+\boldsymbol w)
 &=\sin(2\delta)\,X_-\!\left(\frac{G(a)}{\sqrt{1-\varepsilon x_{n_\beta}^2}}f\right)
   -\cos(2\delta)\frac{G(a)}{\sqrt{1-\varepsilon x_{n_\beta}^2}}f\,X_-\beta.
\end{align*}
Taking $\boldsymbol w$ in \eqref{4.55} and applying the above yields
\begin{align}\label{4.56}
 X_-f
 ={}&f\left[
 -\frac{X_+\beta-\cos(2\delta)X_-\alpha}{\sin(2\delta)}
 -X_-\ln\frac{G(a)}{\sqrt{1-\varepsilon x_{n_\beta}^2}}
 +\cot(2\delta)X_-\beta
 \right] \notag \\
 & -\frac{\sqrt{1-\varepsilon x_{n_\beta}^2}}{\sqrt{1-\varepsilon x_{n_\alpha}^2}}
  \frac{g\,X_+\alpha}{\sin(2\delta)}.
\end{align}
To evaluate the logarithmic derivative, use
$x_{n_\beta}=\boldsymbol x\cdot n_\beta$ and
$X_-\boldsymbol x=e_\beta$. Thus
\[
 X_-x_{n_\beta}
 =e_\beta\cdot n_\beta
  -(\boldsymbol x\cdot e_\beta)X_-\beta
 =-x_{t_\beta}X_-\beta.
\]
It follows that
\[
 X_-\log \sqrt{1-\varepsilon x_{n_\beta}^2}
 =\frac{\varepsilon x_{n_\beta}x_{t_\beta}}
        {1-\varepsilon x_{n_\beta}^2}X_-\beta,
\]
which, together with \eqref{4.54}, gives
\begin{equation}\label{4.57}
 -aX_-\ln\frac{G(a)}{\sqrt{1-\varepsilon x_{n_\beta}^2}}
 =\frac{aG'(a)}{G(a)}g
  -\frac{\varepsilon x_{n_\beta}x_{t_\beta}}
         {1-\varepsilon x_{n_\beta}^2}A_{--}g.
\end{equation}
Now
multiplying \eqref{4.56} by $a$ and inserting \eqref{4.54} and \eqref{4.57},
we obtain
\begin{align}\label{4.58}
 aX_-f
 ={}&
 \frac{f}{\sin(2\delta)}
 \bigl[\cos(2\delta)F_{-+}-F_{+-}-A_{+-}f\bigr]
 \notag\\
 &-fg\left[
 \cot(2\delta)(A_{-+}+A_{--})
 +\frac{\sqrt{1-\varepsilon x_{n_\beta}^2}}{\sqrt{1-\varepsilon x_{n_\alpha}^2}}\frac{A_{++}}{\sin(2\delta)}
 +\frac{\varepsilon x_{n_\beta}x_{t_\beta}}{1-\varepsilon x_{n_\beta}^2}A_{--}
 -\frac{aG'(a)}{G(a)}
 \right] \notag \\
 ={}&
 \frac{f}{\sin(2\delta)}
 \bigl[\cos(2\delta)F_{-+}-F_{+-}-A_{+-}f\bigr] -fgM_-.
\end{align}
We substitute \eqref{4.58} into \eqref{4.53} to achieve $W\mathcal{S}=0$, which, since $W\neq0$, implies $\mathcal{S}=0$. Hence the derivation of the first equation in \eqref{4.40} is complete. The second one can be derived similarly.
\end{proof}

We now present the detailed derivation for \eqref{4.55}.
\begin{prop}
The operators $X_+$ and $X_-$ satisfy the commutator identity
\begin{equation}\label{4.55a}
 [X_+,X_-]
 =
 \frac{X_+\beta-\cos(2\delta)X_-\alpha}
      {\sin(2\delta)}\,X_+
 +
 \frac{X_-\alpha-\cos(2\delta)X_+\beta}
      {\sin(2\delta)}\,X_-.
\end{equation}
\end{prop}
\begin{proof}
We first note that $X_+$ and $X_-$ preserve
the characteristic relations.
Indeed, by their definitions and
\eqref{4.8}-\eqref{4.11}, we have
\[
 X_\pm\left[
 a^2(1-\varepsilon x_{n_\vartheta}^2)
 -KU_{n_\vartheta}^2
 \right]=0,
 \qquad \vartheta=\alpha,\beta,
\]
whenever \eqref{4.7} holds.
Moreover, on the characteristic constraint set,
\[
 \partial_\vartheta
 \left[a^2(1-\varepsilon x_{n_\vartheta}^2)
 -KU_{n_\vartheta}^2\right]
 =2KU_{n_\vartheta}H_\vartheta\neq0
\]
by strict hyperbolicity.
Thus the two characteristic angles are smooth
functions of $(\boldsymbol x,\boldsymbol u,a)$
on the chosen branches, and their defining
relations are also preserved by the commutator
$[X_+,X_-]$.

We next divide the derivation into several steps.

\paragraph{Step 1.} By definition,
\begin{equation*}
 X_+\boldsymbol x=e_\alpha,\quad
 X_-\boldsymbol x=e_\beta,\quad
 X_+\sigma=X_-\sigma=0,\quad
 X_\pm (h\Gamma)=\varepsilon\boldsymbol x\cdot X_\pm\boldsymbol w.
\end{equation*}
In particular, \(X_\pm n_\sigma=0\). Since
\(n_\sigma\cdot\boldsymbol U=0\) with $\boldsymbol U=(U,V)$, differentiation gives
\[
 n_\sigma\cdot X_\pm\boldsymbol u
 =n_\sigma\cdot X_\pm\boldsymbol x .
\]
Using \(\boldsymbol w=h\Gamma\boldsymbol u\) and
\(n_\sigma\cdot\boldsymbol u=x_{n_\sigma}\), we obtain
\begin{equation}\label{A1}
 (n_\sigma-\varepsilon x_{n_\sigma}\boldsymbol x)
       \cdot X_\pm\boldsymbol w
 =h\Gamma\,n_\sigma\cdot X_\pm\boldsymbol x.
\end{equation}

Let \(H\) denote the
\(2\times2\) matrix determined by
\[
 He_\alpha=X_+\boldsymbol w,\qquad
 He_\beta=X_-\boldsymbol w.
\]
This matrix is well defined wherever \(\sin(2\delta)\ne0\). By the definitions of \(X_\pm\), it follows that
\[
X_+\boldsymbol w\parallel n_\beta,\qquad
X_-\boldsymbol w\parallel n_\alpha.
\]
Then we have
\[
e_\beta^{\mathsf T}He_\alpha
=e_\beta\cdot X_+\boldsymbol w=0,\qquad e_\alpha^{\mathsf T}He_\beta
=e_\alpha\cdot X_-\boldsymbol w=0,
\]
which together with the linear independence of \(e_\alpha,e_\beta\) gives
\(H^{\mathsf T}=H\).

Moreover, denote
\[
 Q=a^2(I-\varepsilon\boldsymbol x\boldsymbol x^{\mathsf T})
       -K\boldsymbol U\boldsymbol U^{\mathsf T}.
\]
Since $He_\alpha\parallel n_\beta$ and
$He_\beta\parallel n_\alpha$, one has
\[
 H=
 \frac{(X_+\boldsymbol w)\cdot n_\beta}{\sin(2\delta)}
 n_\beta n_\beta^{\mathsf T}
 -
 \frac{(X_-\boldsymbol w)\cdot n_\alpha}{\sin(2\delta)}
 n_\alpha n_\alpha^{\mathsf T}.
\]
The characteristic relations
$n_\alpha^{\mathsf T}Qn_\alpha
=n_\beta^{\mathsf T}Qn_\beta=0$
then yield $\operatorname{tr}(QH)=0$.
Therefore, by applying \eqref{A1}, we have the following algebraic characterization:
\begin{equation}\label{A2}
 H^{\mathsf T}=H,\qquad
 H(n_\sigma-\varepsilon x_{n_\sigma}\boldsymbol x)=h\Gamma n_\sigma,
 \qquad \operatorname{tr}(QH)=0 .
\end{equation}
For clarity, uniqueness in \eqref{A2} has a simple
pointwise test. The vector
\(n_\sigma-\varepsilon x_{n_\sigma}\boldsymbol x\) is nonzero,
since its scalar product with \(n_\sigma\) is
\(1-\varepsilon x_{n_\sigma}^2
 =1-\varepsilon u_{n_\sigma}^2>0\).
A symmetric matrix annihilating this vector is a scalar multiple
of \(\ell\ell^{\mathsf T}\), where \(\ell\) is any nonzero vector
perpendicular to it. The trace equation determines that scalar
uniquely precisely when \(\ell^{\mathsf T}Q\ell\ne0\), as can be checked directly. Let $J$ denote rotation through $\pi/2$ and take $\ell=JQn_\sigma$. Since $Qn_\sigma=a^2(n_\sigma-\varepsilon x_{n_\sigma}\boldsymbol x)$, this is an admissible choice. The identity $J^{\mathsf T}QJ=\operatorname{adj}(Q)$ for symmetric two-by-two matrices gives
\[
 \ell^{\mathsf T}Q\ell
 =\det(Q)\, n_\sigma^{\mathsf T}Qn_\sigma
 =\det(Q)\,a^2(1-\varepsilon x_{n_\sigma}^2)<0
\]
because strict hyperbolicity gives $\det(Q)<0$.

\paragraph{Step 2.}
Let \(X_c\) be the unique linear combination of \(X_+\) and \(X_-\)
whose planar component is
\[
 X_c\boldsymbol x=n_\sigma-\varepsilon x_{n_\sigma}\boldsymbol x.
\]
Equation \eqref{A2} immediately gives
\[
 X_c\boldsymbol w=h\Gamma n_\sigma,\qquad
 X_c(h\Gamma) =\varepsilon h\Gamma x_{n_\sigma}.
\]
Consequently,
\[
 X_c\boldsymbol u=n_\sigma-\varepsilon x_{n_\sigma}\boldsymbol u,
 \qquad
 X_c\boldsymbol U=-\varepsilon x_{n_\sigma}\boldsymbol U .
\]
Moreover, utilizing the relation \(h^2=(h\Gamma )^2-\varepsilon|\boldsymbol w|^2\) gives
\[
 hX_ch
 =h\Gamma \,X_c(h\Gamma) -\varepsilon\boldsymbol w\cdot X_c\boldsymbol w
 =\varepsilon (h\Gamma )^2(x_{n_\sigma}-n_\sigma\cdot \boldsymbol u)=0.
\]
Thus \(X_ca=0\) on the positive-sound-speed branch. It follows that
\[
 X_c(1-\varepsilon|\boldsymbol u|^2)
 =-2\varepsilon x_{n_\sigma}
       (1-\varepsilon|\boldsymbol u|^2),\qquad
 X_cK=2\varepsilon x_{n_\sigma}K .
\]
In particular,
\(X_c(K\boldsymbol U\boldsymbol U^{\mathsf T})=0\).
Differentiating \(Q\) and using $Qn_\sigma=a^2(n_\sigma-\varepsilon x_{n_\sigma}\boldsymbol x)$
yields
\begin{equation}\label{A3}
 X_cQ=-\varepsilon\bigl(
      \boldsymbol x n_\sigma^{\mathsf T}Q
      +Qn_\sigma\boldsymbol x^{\mathsf T}\bigr).
\end{equation}

We next establish the matrix identity
\begin{equation}\label{A4}
X_cH=\varepsilon\bigl(
 n_\sigma\boldsymbol x^{\mathsf T}H
 +H\boldsymbol x n_\sigma^{\mathsf T}
 +x_{n_\sigma}H\bigr).
\end{equation}
It suffices to verify the differentiated equations
\eqref{A2}, since their homogeneous system has only the
zero solution. The right-hand side of \eqref{A4} is
symmetric. For the vector equation, first observe that
\[
 X_cx_{n_\sigma}=1-\varepsilon x_{n_\sigma}^2,\qquad
 X_c(n_\sigma-\varepsilon x_{n_\sigma}\boldsymbol x)
 =-\varepsilon(1-\varepsilon x_{n_\sigma}^2)\boldsymbol x
  -\varepsilon x_{n_\sigma}X_c\boldsymbol x .
\]
Hence the differentiated vector equation requires
\begin{align*}
 (X_cH)X_c\boldsymbol x
 &=(X_c(h\Gamma) )n_\sigma-HX_c(X_c\boldsymbol x)\\
 &=2\varepsilon h\Gamma x_{n_\sigma}n_\sigma
   +\varepsilon(1-\varepsilon x_{n_\sigma}^2)H\boldsymbol x.
\end{align*}
Note that \(HX_c\boldsymbol x=h\Gamma n_\sigma\), multiplication of the proposed right-hand side of \eqref{A4} by \(X_c\boldsymbol x\) gives exactly this
expression.

For the trace equation, cyclicity of the trace and
\(\operatorname{tr}(QH)=0\) give
\begin{align*}
 &\varepsilon\operatorname{tr}\!\left[
 Q\bigl(n_\sigma\boldsymbol x^{\mathsf T}H
       +H\boldsymbol x n_\sigma^{\mathsf T}
       +x_{n_\sigma}H\bigr)\right]\\
=&
 \varepsilon\operatorname{tr}\!\left[
  \bigl(Qn_\sigma\boldsymbol x^{\mathsf T}
       +\boldsymbol x n_\sigma^{\mathsf T}Q\bigr)H\right]
 =-\operatorname{tr}((X_cQ)H).
\end{align*}
This is the derivative of \(\operatorname{tr}(QH)=0\).
Uniqueness in \eqref{A2} proves \eqref{A4}.

\paragraph{Step 3.}
Recall that
\(X_\pm\boldsymbol w=H X_\pm\boldsymbol x\) and \(X_\pm n_\sigma=0\).
Expanding the two derivatives in \([X_c,X_\pm]\) gives
\begin{align*}
 [X_c,X_\pm]\boldsymbol w-H[X_c,X_\pm]\boldsymbol x
 ={}&(X_cH)X_\pm\boldsymbol x-(X_\pm (h\Gamma) )n_\sigma
       +H\,X_\pm(X_c\boldsymbol x).
\end{align*}
The last two terms are explicit:
\begin{align*}
 X_\pm (h\Gamma )&=\varepsilon\boldsymbol x^{\mathsf T}H X_\pm\boldsymbol x,\qquad
 X_\pm(X_c\boldsymbol x)
 =-\varepsilon(n_\sigma^{\mathsf T}X_\pm\boldsymbol x)\boldsymbol x
   -\varepsilon x_{n_\sigma}X_\pm\boldsymbol x .
\end{align*}
Thus by \eqref{A4}, one finds that
\begin{align*}
 [X_c,X_\pm]\boldsymbol w-H[X_c,X_\pm]\boldsymbol x
 =\bigl[
 X_cH-\varepsilon n_\sigma\boldsymbol x^{\mathsf T}H
    -\varepsilon H\boldsymbol x n_\sigma^{\mathsf T}
    -\varepsilon x_{n_\sigma}H
 \bigr]X_\pm\boldsymbol x=0.
\end{align*}
The \(h\Gamma \) component follows separately:
\begin{align*}
 [X_c,X_\pm](h\Gamma )-\varepsilon\boldsymbol x\cdot[X_c,X_\pm]\boldsymbol w
 &=\varepsilon\bigl(
 X_c\boldsymbol x\cdot X_\pm\boldsymbol w
 -X_\pm\boldsymbol x\cdot X_c\boldsymbol w\bigr)\\
 &=\varepsilon\bigl(
 X_c\boldsymbol x\cdot H X_\pm\boldsymbol x
 -X_\pm\boldsymbol x\cdot H X_c\boldsymbol x\bigr)=0 .
\end{align*}
Thus the planar component of \([X_c,X_\pm]\) determines its
\(\boldsymbol w\) and \(h\Gamma \) components by the same relations as
for \(X_+,X_-\). These components also determine \(a\),
\(\boldsymbol u\), and the two smooth characteristic angles on the
chosen branch. Hence we have proved
\[
 [X_c,X_+],\ [X_c,X_-]\in\operatorname{span}\{X_+,X_-\}.
\]

Since \(X_c\) is a nonzero linear combination of \(X_+\) and \(X_-\),
this proves closure for \([X_+,X_-]\) itself. Indeed, for the unique smooth coefficients \(\upsilon_1,\upsilon_2\), which do not vanish simultaneously, we write
\(X_c=\upsilon_1X_++\upsilon_2X_-\) and then obtain
\begin{align*}
\begin{split}
 [X_c,X_+]=&-\upsilon_2[X_+,X_-]-(X_+\upsilon_1)X_+-(X_+\upsilon_2)X_-, \\ [X_c,X_-]=&\upsilon_1[X_+,X_-]-(X_-\upsilon_1)X_+-(X_-\upsilon_2)X_-.
\end{split}
\end{align*}

\paragraph{Step 4.}
It remains to apply the bracket to the original coordinate vector:
\[
 [X_+,X_-]\boldsymbol x
 =X_+e_\beta-X_-e_\alpha
 =(X_+\beta)n_\beta-(X_-\alpha)n_\alpha .
\]
Using
\[
 n_\beta=\frac{e_\alpha-\cos(2\delta)e_\beta}{\sin(2\delta)},
 \qquad
 n_\alpha=\frac{\cos(2\delta)e_\alpha-e_\beta}{\sin(2\delta)},
\]
we obtain
\[
 [X_+,X_-]\boldsymbol x
 =
 \frac{X_+\beta-\cos(2\delta)X_-\alpha}{\sin(2\delta)}e_\alpha
 +
 \frac{X_-\alpha-\cos(2\delta)X_+\beta}{\sin(2\delta)}e_\beta .
\]
By the closure proved above and the linear independence of
\(e_\alpha,e_\beta\), these are precisely the coefficients of
\(X_+,X_-\) in the full state-space bracket. This proves
\eqref{4.55a}.
\end{proof}

\section{The gas expansion problem}\label{S5}

In this section, we apply the characteristic decompositions provided previously to study
the problem of relativistic gas expansion from a wedge.

\subsection{Formulation of the problem}\label{S50}

Let $1<\gamma<3$. We consider a wedge positioned symmetrically about the $x$-axis, whose sharp corner lies at the origin, see Figure \ref{fig1} (a). The gas expansion problem can be formulated mathematically as seeking the solution of \eqref{1.1} with the initial data at $t=0$
\begin{align}\label{3.1}
(\rho, u, v)=
\left\{
\begin{array}{l}
(\rho_0, 0, 0),\ \qquad (x,y)\in \mathcal W_\theta, \\[6pt]
{\rm Vacuum},   \qquad (x,y)\in \mathbb{R}^2\setminus\overline{\mathcal W_\theta},
\end{array}
\right.
\end{align}
where
\[
 \mathcal W_\theta=\{(x,y):x>0,\ -x\tan\theta<y<x\tan\theta\}, \qquad 0<\theta<\pi/2.
\]
We assume that $\eps a_{0}^2<1$, where $a_0=\sqrt{p'(\rho_0)}$.

\paragraph{Normal profile of the planar rarefaction.}

Let $\boldsymbol n$ be the unit normal pointing into the initial gas. A planar fan has
$\boldsymbol u=v_n \boldsymbol n$ and depends on
$\zeta=\boldsymbol x\cdot \boldsymbol n$. The associated normal Riemann problem has
vacuum on the left and the gas at rest on the right. The head propagates
into the gas along the positive acoustic family. Within the centered fan,
the characteristic speed and simple-wave relation are
\begin{equation}\label{3.2}
 \zeta=\frac{v_n+a}{1+\varepsilon v_n a},\qquad
 \frac{{\rm d} v_n}{1-\varepsilon v_n^2}
 =\frac{a\,{\rm d}\rho}{\rho+\varepsilon p}.
\end{equation}
Note that
$$
\fr{{\rm d}\rho}{\rho}=\fr{{\rm d} a}{\kappa a},
$$
we integrate \eqref{3.2} from the head $(a,v_n)=(a_0,0)$ to obtain
\[
 \frac{\operatorname{arctanh}(\sqrt\varepsilon\,v_n(a))}{\sqrt\varepsilon}
 =\frac1\kappa\int_{a_0}^a\frac{ds}{1+\varepsilon s^2/\gamma}.
\]
Consequently,
\begin{equation}\label{3.3}
 v_n(a)=\frac1{\sqrt\varepsilon}\tanh\!\left[
 \frac{\sqrt\gamma}{\kappa}
 \left(\arctan\!\left(a\sqrt{\fr{\varepsilon}{\gamma}}\right)
       -\arctan\!\left(a_0\sqrt{\fr{\varepsilon}{\gamma}}\right)\right)\right].
\end{equation}
Thus $v_n(a)<0$ for $0\le a<a_0$. Differentiating the first relation in \eqref{3.2} yields
\[
 \zeta'(a)=\frac{(1-\varepsilon a^2)v_n'(a)+1-\varepsilon v_n(a)^2}
 {(1+\varepsilon v_n(a)a)^2}>0,
 \qquad v_n'(a)=\frac{1-\varepsilon v_n(a)^2}{\kappa(1+\varepsilon a^2/\gamma)}.
\]
Then
\[
 \zeta_{\rm vac}=v_n(0)=-\frac1{\sqrt\varepsilon}
 \tanh\!\left(\frac{\sqrt\gamma}{\kappa}\arctan\ (a_0\sqrt{\fr{\varepsilon}{\gamma}})\right).
\]
For $\zeta_{\rm vac}<\zeta<a_0$, let $a(\zeta)$ be the unique inverse of
$\zeta(a)$ in \eqref{3.2}. The complete planar solution consists of
vacuum for $\zeta\le\zeta_{\rm vac}$, the fan state
\[
 \rho= a(\zeta)^{2/(\gamma-1)},\qquad
 \boldsymbol u=v_n(a(\zeta))\boldsymbol n
\]
for $\zeta_{\rm vac}<\zeta<a_0$, and the initial gas state for $\zeta\ge a_0$.

\paragraph{The upper and lower fans.} In the upper fan, $\boldsymbol{n}=(\sin\theta,-\cos\theta)$ and $\zeta_{\rm up}=\xi\sin\theta-\eta\cos\theta$. It follows from \eqref{3.2} that
\[
 a=a(\zeta_{\rm up}),\qquad
 (\rho,u,v)=\bigl( a^{2/(\gamma-1)},\,
             v_n(a)\sin\theta,\,-v_n(a)\cos\theta\bigr).
\]
The head and vacuum edge lie on
\[
 \xi\sin\theta-\eta\cos\theta=a_0,\qquad
 \xi\sin\theta-\eta\cos\theta=\zeta_{\rm vac},
\]
respectively. Far enough along the ray, the fan occupies the interval
\[
 \xi\tan\theta-\frac{a_0}{\cos\theta}<\eta<
 \xi\tan\theta-\frac{\zeta_{\rm vac}}{\cos\theta}.
\]
Each line $\zeta_{\rm up}=\mathrm{const}$ is a straight characteristic
of inclination $\theta$.

In the lower fan, $\boldsymbol n=(\sin\theta,\cos\theta)$ and
$\zeta_{\rm low}=\xi\sin\theta+\eta\cos\theta$. Then the lower fan state is
\[
 a=a(\zeta_{\rm low}),\qquad
 (\rho,u,v)=\bigl(a^{2/(\gamma-1)},\,
             v_n(a)\sin\theta,\,v_n(a)\cos\theta\bigr).
\]
The head and vacuum edge lie on
\[
 \xi\sin\theta+\eta\cos\theta=a_0,\qquad
 \xi\sin\theta+\eta\cos\theta=\zeta_{\rm vac},
\]
respectively. Each line $\zeta_{\rm low}=\mathrm{const}$ has inclination
$-\theta$.

\paragraph{The boundary curves.}
The two heads intersect where $\zeta_{\rm up}=\zeta_{\rm low}=a_0$, hence
\[
 P=(a_0\csc\theta,0),\qquad
 (a,u,v)(P)=(a_0,0,0).
\]
Let $k_1$ denote the $\Lambda_-$-characteristic issuing from $P$ across the
upper fan, and $k_2$ the $\Lambda_+$-characteristic issuing from $P$ across
the lower fan.

We next derive the parametric expression of $k_1$. In the upper fan, the tangential and inward normal coordinates are
\[
 \chi=\xi\cos\theta+\eta\sin\theta,\qquad
 \zeta=\xi\sin\theta-\eta\cos\theta.
\]
Inverting this transformation on $k_1$ gives
\begin{equation}\label{3.4}
k_1:\ (\xi,\eta)=\Big(\chi(a)\cos\theta+\zeta(a)\sin\theta,\;
                \chi(a)\sin\theta-\zeta(a)\cos\theta\Big), \qquad 0< a\le a_0.
\end{equation}
The parametric expression of $k_2$ can be obtained by reflecting $k_1$ across $\eta=0$
\begin{equation}\label{3.5}
 k_2:\ (\xi,\eta)=\Big(\chi(a)\cos\theta+\zeta(a)\sin\theta,\;
\zeta(a)\cos\theta-\chi(a)\sin\theta\Big),
 \qquad 0< a\le a_0.
\end{equation}

Now we discuss the function $\chi(a)$. The straight characteristics in the upper fan have inclination
$\theta$. The tangent to $k_1$ has
inclination $\arctan \Lambda_-$. Its projections onto the tangential and inward
normal axes are $\cos(\theta-\arctan \Lambda_-)$ and $\sin(\theta-\arctan \Lambda_-)$,
respectively. The transverse characteristic root in the planar fan
therefore gives
\begin{equation}\label{3.5a}
 \frac{{\rm d}\chi}{{\rm d}\zeta}=\cot(\theta-\arctan \Lambda_-)
 =\frac{1}{2\chi a}\left[
 \frac{1-\varepsilon^2 a^2v_n(a)^2}{1-\varepsilon v_n(a)^2}\,\chi^2-a^2
 \right].
\end{equation}
Multiplication by $2\chi\zeta'(a)$ yields the linear initial-value problem
\begin{equation}\label{3.6}
 \frac{{\rm d}}{{\rm d}a}\chi(a)^2-
 \frac{\zeta'(a)}{a}
 \frac{1-\varepsilon^2a^2v_n(a)^2}{1-\varepsilon v_n(a)^2}\,\chi(a)^2
 =-a\zeta'(a),\qquad \chi(a_0)=a_0\cot\theta .
\end{equation}
The initial value is the tangential coordinate of $P$. Introduce the
integrating factor
\[
 I(a)=\exp\!\left[\int_a^{a_0}\frac{\zeta'(s)}{s}
 \frac{1-\varepsilon^2s^2v_n(s)^2}{1-\varepsilon v_n(s)^2}\,{\rm d}s\right].
\]
We then obtain by \eqref{3.6}
\begin{equation}\label{3.7}
 \chi(a)=\left(\frac{a_0^2\cot^2\theta+\displaystyle\int_a^{a_0}
 s\zeta'(s)I(s)\,{\rm d}s}{I(a)}\right)^{1/2},\qquad 0< a\leq a_0.
\end{equation}
The boundary curves $k_1$ and $k_2$ are determined by \eqref{3.4}, \eqref{3.5} and \eqref{3.7}.

Both curves start at $P$. The slopes at $P$ are $-\tan\theta$ and $\tan\theta$, respectively.
To calculate the vacuum endpoints, we differentiate $\zeta(a)$ at $a=0$ to obtain
\[
 \zeta'(0)=(1-\varepsilon v_n(0)^2)(1+1/\kappa).
\]
The integrand in the exponent defining $I(a)$ is therefore
$(1+1/\kappa)/a+O(1)$ near zero. Hence
$I(a)\sim C a^{-(1+1/\kappa)}$ for some $C>0$.
Since $1+1/\kappa>2$, both the numerator of $\chi(a)^2/a^2$ in
\eqref{3.7} and its denominator $a^2 I(a)$ diverge.
Taking the ratio of their derivatives gives
\begin{equation}\label{3.7a}
 \lim_{a\downarrow0}\frac{\chi(a)^2}{a^2}
 =\lim_{a\downarrow0}\frac{-\zeta'(a)}{2+aI'(a)/I(a)}
 =\frac{\zeta'(0)}{1/\kappa-1}
 =(1-\varepsilon v_n(0)^2)\frac{1+\kappa}{1-\kappa}.
\end{equation}
In particular, $\chi(a)\to0$. The continuous extensions of the curves to
vacuum have endpoints
\[
 k_1(0): (\xi,\eta)=(\zeta_{\rm vac}\sin\theta,-\zeta_{\rm vac}\cos\theta),
 \qquad
 k_2(0): (\xi,\eta)=(\zeta_{\rm vac}\sin\theta,\zeta_{\rm vac}\cos\theta).
\]

\subsection{Boundary data estimates}\label{S51}

It is easy to see that
\begin{align}\label{5.1}
\alpha|_{k_1}=\theta,\qquad \beta|_{k_2}=-\theta.
\end{align}

\begin{lem}\label{lem1}
Let \(\theta_s=\frac12\arccos\kappa\). Then
\begin{align}\label{5.2}
\beta|_{k_1}=\theta-2\delta(a),\qquad \alpha|_{k_2}=2\delta(a)-\theta,
\end{align}
where the half-angle \(\delta(a)\) satisfies
\begin{equation}\label{5.3}
 \delta(a_0)=\theta,\qquad
 \delta(0)=\frac{1}{2}\arctan\!\left(
 \sqrt{1-\varepsilon v_n(0)^2}\,\tan(2\theta_s)\right).
\end{equation}
Moreover, there exist two constants \(0<d_1\le d_2<\pi/2\), depending only on
\((\varepsilon,\gamma,a_0,\theta)\), such that
\begin{equation}\label{5.4}
 d_1\le\delta|_{k_i}\le d_2,\quad
 \sin(2\delta)|_{k_i}\ge\min\{\sin(2d_1),\sin(2d_2)\}>0
 \quad(i=1,2),
\end{equation}
for any $a\in[0,a_0]$.
\end{lem}
\begin{proof}
By \eqref{3.5a},
\begin{equation}\label{5.5}
 \cot(2\delta)=\frac{\chi'(a)}{\zeta'(a)}.
\end{equation}
Putting the expressions of $\chi(a)$ and $\zeta(a)$ presented in Section \ref{S50} in \eqref{5.5} gives
\begin{equation}\label{5.6}
 \delta(a)=\frac12\operatorname{arccot}\!\left[
 \frac12\left(\frac{\chi(a)}a\frac{1-\varepsilon^2a^2v_n(a)^2}{1-\varepsilon v_n(a)^2}-\frac a{\chi(a)}\right)\right],
 \quad \operatorname{arccot}:\mathbb R\longrightarrow(0,\pi).
\end{equation}
Note that $\chi(a_0)=a_0\cot\theta$, which means that $\delta(a_0)=\theta$.

It remains to control the quotient in \eqref{5.6} at vacuum.
By \eqref{3.7a},
\[
 \lim_{a\downarrow0}\frac{\chi(a)^2}{a^2}
 =(1-\varepsilon v_n(0)^2)\frac{1+\kappa}{1-\kappa}
 =(1-\varepsilon v_n(0)^2)\cot^2\theta_s.
\]
Inserting the above into \eqref{5.5} yields
\[
 \lim_{a\downarrow0}\cot(2\delta(a))
 =\frac{\cot(2\theta_s)}{\sqrt{1-\varepsilon v_n(0)^2}},
\]
which implies that
$$
0<\delta(0)=\lim_{a\downarrow0}\delta(a)=\frac{1}{2}\arctan\!\left(
 \sqrt{1-\varepsilon v_n(0)^2}\,\tan(2\theta_s)\right)<\theta_s.
$$

To specify the constants from the data, we take the minimum and maximum
of the continuous profile \eqref{5.6} on \([0,a_0]\)
\[
 d_1=\min_{0\le a\le a_0}\delta(a),\qquad
 d_2=\max_{0\le a\le a_0}\delta(a).
\]
By compactness,
$$
0<d_1\le d_2<\pi/2.
$$
The minimum of \(\sin s\) on \([2d_1,2d_2]\subset(0,\pi)\) is
attained at an endpoint, proving \eqref{5.4}.
\end{proof}

\subsection{Uniform estimates on the interaction region}\label{S52}

We use $\Omega$ to denote the interaction region bounded by $k_1$, $k_2$ and the vacuum boundary $a=0$. Set
$$
\Omega_\varsigma=\{(\xi,\eta)\in\Omega|\ 0<\varsigma\leq a\leq a_0\}.
$$

\begin{lem}\label{lem2}
Consider a smooth Goursat solution in $\Omega_\varsigma$ with $\sin(2\delta)>0$, for which each backward characteristic reaches its prescribed incoming edge. Then
\begin{align}\label{5.8}
\bar{\pa}^-a>0,\qquad \bar{\pa}^+a>0
\end{align}
in the interaction region, provided that $\eps |\boldsymbol x|^2<1$.
\end{lem}
\begin{proof}
Along a $+$ characteristic the first equation of \eqref{4.24} is a homogeneous linear ODE for $\bar\partial^-a$ once the coefficients are evaluated on the given solution. Its value is its incoming value times the exponential of the integral of the coefficient. The second equation gives the same formula for $\bar\partial^+a$ along a $-$ characteristic. On each compact positive-speed segment the coefficients are continuous. Both exponentials are positive, and the incoming values satisfy
\begin{align}\label{5.1a}
\bar{\pa}^-a|_{k_1}=\fr{\sin(2\delta)}{\zeta'(a)}\bigg|_{k_1}>0,\qquad \bar{\pa}^+a|_{k_2}=\fr{\sin(2\delta)}{\zeta'(a)}\bigg|_{k_2}>0.
\end{align}
\end{proof}

\begin{lem}\label{lem3}
Let $1<\gamma<3$ and $0<\theta<2\theta_s$.
There exist constants
\[
 C=C(\gamma,\theta)>0,\qquad
 \nu_0=\nu_0(\gamma,\theta)>0,
\]
which are independent of $\varepsilon$ and
the initial sound speed $a_0$, such that the following assertions hold whenever
\begin{align}\label{5.9}
0<\varepsilon a_0^2\le\nu_0<1.
\end{align}
Suppose that a smooth strictly hyperbolic
solution in $\Omega_\varsigma$ is generated by the planar
rarefaction data on $k_1$ and $k_2$, with its incoming characteristics
traced back to these curves. For each of the three quantities
$q\in\{\alpha,-\beta,\delta\}$, the following estimates hold throughout
the interaction region:
\begin{align}
 d_1-C\varepsilon a_0^2
 &\le q\le 2d_2-d_1+C\varepsilon a_0^2,
 &&0<\theta\le\theta_s,                                      \label{5.9a}\\
 2d_1-d_2-C\varepsilon a_0^2
 &\le q\le d_2+C\varepsilon a_0^2,
 &&\theta_s\le\theta<2\theta_s.                              \label{5.9b}
\end{align}
Moreover, there holds $\varepsilon|\boldsymbol x|^2\le1/2$. These bounds are uniform with respect to $\varsigma>0$.
\end{lem}

\begin{proof}
Throughout the proof, $C$ denotes a positive constant depending only
on $\gamma$ and $\theta$, whose value may change from line to line.
The constants implicit in $O(\cdot)$ have the same dependence.

\paragraph{Comparison of the boundary extrema.} By Lemma \ref{lem1}, we only need to verify that $(2\delta(a)-\theta)$ is in the target rectangular domain.
Recall that
\[
 v_n'(a)=\frac{1-\varepsilon v_n(a)^2}
                  {\kappa(1+\varepsilon a^2/\gamma)},
 \qquad v_n(a_0)=0.
\]
Consequently,
\[
 |v_n(a)|\le\frac{a_0-a}{\kappa},
 \qquad 0\le a\le a_0.
\]
Moreover, one has
\begin{align}\label{5.9c}
 \zeta'(a)=1+\frac1\kappa+O(\varepsilon a_0^2),
 \qquad \fr{1-\varepsilon^2a^2v_n^2}{1-\varepsilon v_n^2}=1+O(\varepsilon a_0^2).
\end{align}
Then the function $Y=\chi^2/a^2$ satisfies
\[
 aY'=\left(\fr{(1-\varepsilon^2a^2v_n^2)\zeta'}{1-\varepsilon v_n^2}-2\right)Y-\zeta',\qquad Y(a_0)=\cot^2\theta.
\]
At $\eps=0$, the solution is
\[
 Y_0(a)=\cot^2\theta_s+(\cot^2\theta-\cot^2\theta_s)\left(\frac{a}{a_0}\right)^{1/\kappa-1}.
\]
Thus, in the independent variable $s=\log(a_0/a)$, subtraction gives
\begin{align*}
& \frac{\mathrm d}{\mathrm ds}(Y-Y_0(a))+\left(\fr{(1-\varepsilon^2a^2v_n^2)\zeta'}{1-\varepsilon v_n^2}-2\right)(Y-Y_0(a)) \\
 =&
 \zeta'-\left(1+\frac1\kappa\right)
 -
 \left(\fr{(1-\varepsilon^2a^2v_n^2)\zeta'}{1-\varepsilon v_n^2}-2-\left(\frac1\kappa-1\right)\right)Y_0(a).
\end{align*}
It is easily seen that the right-hand side is bounded by $C\varepsilon a_0^2$ uniformly for
$s\ge0$. Since $\kappa<1$, decreasing $\nu_0$ if necessary gives
$$
\fr{(1-\varepsilon^2a^2v_n^2)\zeta'(a)}{1-\varepsilon v_n^2}-2\ge\fr{1}{2}\left(\fr{1}{\kappa}-1\right)>0.
$$
Integration from $s=0$ gives
\[
 \sup_{0<a\le a_0}|Y(a)-Y_0(a)|\le C\varepsilon a_0^2 .
\]
The range of $Y_0(a)$ is contained in a compact subinterval of
$(0,\infty)$ depending only on $\gamma,\theta$. Thus the boundary
identity
\[
 \cot(2\delta)=\frac12\left(\fr{1-\varepsilon^2a^2v_n^2}{1-\varepsilon v_n^2}\sqrt Y-\fr{1}{\sqrt Y}\right)
\]
gives the same uniform error for the boundary half-angle. Its
classical profile has endpoints $\theta$ and $\theta_s$ and takes
only values between them. Taking extrema gives
\begin{equation}\label{5.10}
 \begin{aligned}
 |d_1-\theta|+|d_2-\theta_s|
   &\le C\varepsilon a_0^2, &&\theta\le\theta_s,\\
 |d_1-\theta_s|+|d_2-\theta|
   &\le C\varepsilon a_0^2, &&\theta\ge\theta_s.
 \end{aligned}
\end{equation}
Since $d_1\le\theta\le d_2$, we have
$$
2d_1-\theta\leq 2\delta-\theta\leq 2d_2-\theta.
$$
Together with \eqref{5.10}, this shows that
$2\delta(a)-\theta$ lies in the target rectangle
up to an error of order $O(\varepsilon a_0^2)$.

\paragraph{Bounds for the velocity and the position.}
Choose a fixed angular margin $0<\eta<d_1$, depending only on
$\gamma,\theta$, smaller than one quarter of the distance of
$\{\theta,2\theta_s-\theta\}$ from $\{0,\pi/2\}$.
Starting at $P=(a_0\csc\theta,0)$, consider the patch on which
$\varepsilon|\boldsymbol x|^2<1$ and both $\alpha,-\beta$ lie in
\begin{align}\label{5.11}
 \begin{cases}
 [d_1-\eta,\,2d_2-d_1+\eta],&\theta\le\theta_s,\\
 [2d_1-d_2-\eta,\,d_2+\eta],&\theta\ge\theta_s .
 \end{cases}
\end{align}
By \eqref{5.10}, $\sin(2\delta)$, $\cos\alpha$, and $\cos\beta$ have positive
lower bounds depending only on $\gamma,\theta$. Moreover, we see by \eqref{5.8} that $a$ decreases along each characteristic oriented
from the incoming data towards vacuum.

Let $r_{{\rm rap}}$ denote the rapidity, so that
$\sqrt{\varepsilon}|\boldsymbol u|=\tanh r_{{\rm rap}}$, and let $\omega$ be
the velocity direction where $\boldsymbol u\ne0$.
By \eqref{4.26} and \eqref{eq:dB}, we have
\[
 \varepsilon|\mathrm d\boldsymbol w|^2
 -[\mathrm d(h\Gamma)]^2
 =\varepsilon G(a)^2(\mathrm da)^2.
\]
Using $h\Gamma=h\cosh r_{\rm rap}$ and
$\sqrt{\varepsilon}\boldsymbol w
=h\sinh r_{\rm rap}(\cos\omega,\sin\omega)$,
we obtain
\[
 (\mathrm dr_{\rm rap})^2
 +\sinh^2r_{\rm rap}(\mathrm d\omega)^2
 =\frac{\varepsilon G(a)^2+h'(a)^2}{h^2}
 (\mathrm da)^2.
\]
Substituting the expressions of $G(a)$ and $h'(a)$
yields
\begin{align}\label{b3}
 (\mathrm dr_{\rm rap})^2
 +\sinh^2r_{\rm rap}(\mathrm d\omega)^2
 =\frac{\varepsilon(\mathrm da)^2}
 {\kappa^2(1+\varepsilon a^2/\gamma)^2}.
\end{align}
The resulting rapidity estimate remains valid
at zero velocity. Now
integrate from $P$ first along the incoming boundary and then along
the characteristic through the point under consideration. The sound
speed decreases on both segments and $r_{{\rm rap}}(P)=0$. Therefore
\[
 |\boldsymbol u|\le\frac{r_{{\rm rap}}}{\sqrt{\varepsilon}}
 \le\int_a^{a_0}\frac{\mathrm db}{\kappa(1+\varepsilon b^2/\gamma)}
 \le\frac{a_0-a}{\kappa}.
\]
It follows from \eqref{4.7a} that
\[
 \boldsymbol u-\boldsymbol x
 =-\frac{a(\sqrt{1-\varepsilon x_{n_\beta}^2} e_\alpha+\sqrt{1-\varepsilon x_{n_\alpha}^2} e_\beta)}
          {\sqrt K\sin(2\delta)},\qquad
 K=\frac{1-\varepsilon a^2}{1-\varepsilon|\boldsymbol u|^2}.
\]
Since $\sqrt{1-\varepsilon x_{n_\alpha}^2}\le1$, $\sqrt{1-\varepsilon x_{n_\beta}^2}\le1$ and $K\ge1-\varepsilon a_0^2$, we obtain
\[
 |\boldsymbol u-\boldsymbol x|\le Ca,\qquad
 |\boldsymbol x|\le Ca_0.
\]
In particular, $\varepsilon|\boldsymbol x|^2\le1/2$ after a further
decrease of $\nu_0$.

\paragraph{The characteristic sign estimates.}
Define the corrected angles on their continuous branches by
\[
 n_{\widehat\vartheta} =(-\sin\widehat\vartheta, \cos\widehat\vartheta)
  =\frac{(I-\varepsilon\boldsymbol x\boldsymbol x^{\mathsf T})^{1/2}
               n_\vartheta}{\sqrt{1-\varepsilon x_{n_\vartheta}^2}},
 \qquad \vartheta=\alpha,\beta .
\]
The position bound gives
\begin{align}\label{5.12}
 |\widehat\vartheta-\vartheta|\le C\varepsilon a_0^2,\qquad
 \partial_\vartheta\widehat\vartheta=1+O(\varepsilon a_0^2),\qquad
 |\nabla_{\boldsymbol x}\widehat\vartheta|
       \le C\varepsilon a_0 ,
\end{align}
where the last derivative is taken at fixed $\vartheta$.
In particular, $\partial_\vartheta\widehat\vartheta>0$.
In these angles the coefficient in \eqref{4.18} reads
\[
 \Omega_{\rm rel}=
 \frac{1-\varepsilon a^2}{\kappa(1+\varepsilon a^2/\gamma)}
 \left[
 \cos(\widehat\alpha-\widehat\beta)
 -\frac{\varepsilon a^2}{1-\varepsilon a^2}
 -\frac{\kappa(1+\varepsilon a^2/\gamma)}{(1-\varepsilon a^2)^2}
 \right].
\]
The sum of the two fractions in brackets is
$\kappa+O(\varepsilon a^2)$. On the patch \eqref{5.11} the corrected angle
difference lies in $(0,\pi)$. As $\cos(2\theta_s)=\kappa$, we have
\begin{align}\label{5.13}
 \begin{aligned}
 \widehat\alpha-\widehat\beta\ge2\theta_s
    &\quad\Longrightarrow\quad \Omega_{\rm rel}\le C\varepsilon a^2,\\
 \widehat\alpha-\widehat\beta\le2\theta_s
    &\quad\Longrightarrow\quad  \Omega_{\rm rel}\geq -C\varepsilon a^2.
 \end{aligned}
\end{align}
We now apply \eqref{4.11} and \eqref{4.20} to obtain
\[
 a\bar\partial^+\alpha
   =\frac{U_{n_\alpha}}{H_\alpha}\Omega_{\rm rel}\bar\partial^+a,
 \qquad
 a\bar\partial^-\beta
   =\frac{U_{n_\beta}}{H_\beta}\Omega_{\rm rel}\bar\partial^-a.
\]
Note that
\begin{align}\label{5.13a}
\fr{U_{n_\alpha}}{a}=\fr{\sqrt{1-\varepsilon x_{n_\alpha}^2}}{\sqrt K},\qquad \fr{U_{n_\beta}}{a}=-\fr{\sqrt{1-\varepsilon x_{n_\beta}^2}}{\sqrt K},\qquad \fr{H_\vartheta}{a}=-\cot\delta+O(\varepsilon a_0^2).
\end{align}
Thus
\begin{align}\label{5.13b}
\frac{U_{n_\alpha}}{H_\alpha}<0,\qquad \frac{U_{n_\beta}}{H_\beta}>0,
\end{align}
and both ratios are
bounded in absolute value by $C$.

\paragraph{First contact.}
Define
\[
 w=K_0\varepsilon
 \left[C_0a_0^2+a_0(\xi(P)-\xi)+a_0^2-a^2\right],
\]
where $C_0$ and $K_0$ are positive constants
to be determined below.
For both $\widehat\alpha$ and $-\widehat\beta$, use the following
open intervals:
\begin{align}\label{5.14}
 \begin{split}
 \bigl(d_1-w,\;
       2d_2-d_1+2(\theta_s-d_2)+w\bigr),\quad &\theta\le\theta_s,\\[2pt]
 \bigl(2d_1-d_2+2(\theta_s-d_1)-w,\;
       d_2+w\bigr),\quad &\theta\ge\theta_s.
 \end{split}
\end{align}
Since $|\boldsymbol x|\le Ca_0$ and $0<a\le a_0$, we can fix
$C_0=C_0(\gamma,\theta)$ so that
$$
a_0^2\leq \bigl[C_0a_0^2+a_0(\xi(P)-\xi)+a_0^2-a^2\bigr]\leq Ca_0^2.
$$
By \eqref{5.10} and \eqref{5.12}, for sufficiently
large $K_0=K_0(\gamma,\theta)$,
the corrected angles $\widehat\alpha$ and $-\widehat\beta$ lie strictly inside \eqref{5.14} on the boundaries $k_1, k_2$.

Note that the two endpoints in each row of \eqref{5.14} sum to exactly $2\theta_s$.
Thus at a first contact with an upper or lower endpoint, we always have
$\widehat\alpha-\widehat\beta\ge2\theta_s$ or $\widehat\alpha-\widehat\beta\le2\theta_s$ there. By \eqref{5.13}, the preceding estimates yield
\[
 \Omega_{\rm rel}\le C\varepsilon a^2
 \quad\text{at upper contact},\qquad
 -\Omega_{\rm rel}\le C\varepsilon a^2
 \quad\text{at lower contact}.
\]

Now we write the two angle equations
in the chosen orientation:
\[
 -\bar\partial^+\alpha
 =\left|\frac{U_{n_\alpha}}{H_\alpha}\right|
   \frac{\Omega_{\rm rel}}a\,\bar\partial^+a,
 \qquad
 \bar\partial^-\beta
 =\left|\frac{U_{n_\beta}}{H_\beta}\right|
   \frac{\Omega_{\rm rel}}a\,\bar\partial^-a.
\]
The displayed left-hand sides
are precisely the forward rates of increase of $\alpha$ and $-\beta$.
At upper contact their upper bounds follow by inserting
$\Omega_{\rm rel}\le C\varepsilon a^2$. At lower contact the outward
rates have the opposite signs, so the bound on $-\Omega_{\rm rel}$
applies instead. In both cases division by $a$ leaves the factor
$C\varepsilon a$.

For the corrected angles the chain rule gives
\begin{align*}
\begin{split}
\bar\partial^+\widehat\alpha
 = (\partial_\alpha\widehat\alpha)\bar\partial^+\alpha
   + e_\alpha\cdot
      \left.\nabla_{\boldsymbol x}\widehat\alpha\right|_{\alpha\ {\rm fixed}}, \\
      \bar\partial^-\widehat\beta
 = (\partial_\beta\widehat\beta)\bar\partial^-\beta
   + e_\beta\cdot
      \left.\nabla_{\boldsymbol x}\widehat\beta\right|_{\beta\ {\rm fixed}}.
\end{split}
\end{align*}
The angular factor is positive and
bounded, since $\partial_\vartheta\widehat\vartheta
=1+O(\varepsilon a_0^2)$ for $\vartheta=\alpha,\beta$.
The position derivative at fixed angle is bounded by
$C\varepsilon|\boldsymbol x|\le C\varepsilon a_0$.
Consequently the four outward rates satisfy
\[
\begin{array}{c|c|c}
\text{contact} & \text{outward rate of the angle} & \text{upper bound}\\ \hline
\widehat\alpha\text{ at the upper barrier}
 &-\bar\partial^+\widehat\alpha&C\varepsilon(a_0+a\bar\partial^+a)\\
\widehat\alpha\text{ at the lower barrier}
 & \bar\partial^+\widehat\alpha&C\varepsilon(a_0+a\bar\partial^+a)\\
-\widehat\beta\text{ at the upper barrier}
 & \bar\partial^-\widehat\beta&C\varepsilon(a_0+a\bar\partial^-a)\\
-\widehat\beta\text{ at the lower barrier}
 &-\bar\partial^-\widehat\beta&C\varepsilon(a_0+a\bar\partial^-a).
\end{array}
\]

It remains to compare each rate with that of its barrier.
The upper endpoint contains $+w$ and the lower endpoint contains $-w$.
Differentiating in the two families gives
\[
 \begin{aligned}
 -\bar\partial^+w
 &=K_0\varepsilon(a_0\cos\alpha+2a\bar\partial^+a),\\
 -\bar\partial^-w
 &=K_0\varepsilon(a_0\cos\beta +2a\bar\partial^-a).
 \end{aligned}
\]
The positive lower bounds on both cosines depend only on
$\gamma,\theta$. Hence $K_0$ can be fixed so that each barrier speed
strictly exceeds the corresponding upper bound in the table.
At upper contact, consider the angle minus the upper endpoint. At lower contact, consider the lower endpoint minus the angle. In either case the difference is negative before first contact and vanishes at contact, so its left derivative along the characteristic oriented towards vacuum is nonnegative.
However,
that derivative equals the outward rate of the angle minus the
outward speed of the barrier, which is strictly negative.
This contradiction excludes all four contacts.

Finally, we know that $w\le C\varepsilon a_0^2$ and
$|\widehat\vartheta-\vartheta|\le C\varepsilon a_0^2$.
Using $|d_2-\theta_s|\le C\varepsilon a_0^2$ when $\theta\le\theta_s$
and $|d_1-\theta_s|\le C\varepsilon a_0^2$ when $\theta\ge\theta_s$,
we recover the bounds for $\alpha$ and $-\beta$. Their arithmetic mean
$\delta$ therefore satisfies
\[
\begin{aligned}
 d_1-C\varepsilon a_0^2&\le\delta\le 2d_2-d_1+C\varepsilon a_0^2,
 &&\theta\le\theta_s,\\
 2d_1-d_2-C\varepsilon a_0^2&\le\delta\le d_2+C\varepsilon a_0^2,
 &&\theta\ge\theta_s .
\end{aligned}
\]
By \eqref{5.10}, we can choose $\nu_0$ so that $C\nu_0<d_1$ uniformly and $C\nu_0<\eta$, which strictly improves \eqref{5.11}.
According to the construction, we see that all choices are made in terms
of $\gamma,\theta$ alone. The proof of the lemma is complete.
\end{proof}

\begin{rem}\label{rem2}
We here claim that the positive lower bounds for $\alpha$ and $-\beta$ in Lemma \ref{lem3} are invalid for the case $2\theta_s\le\theta<\pi/2$. In fact, by Lemma \ref{lem1}, the two incoming
traces satisfy
\[
 \left.\alpha\right|_{k_2}(a)
 =\left.(-\beta)\right|_{k_1}(a)
 =2\delta(a)-\theta .
\]
At the intersection $P$, where $a=a_0$, this quantity equals
$\theta>0$. At the vacuum endpoints, however, the boundary formula
gives
\[
 2\delta(0)
 =\arctan\!\left(\sqrt{1-\varepsilon v_n(0)^2}\,
                    \tan(2\theta_s)\right)
 <2\theta_s\le\theta
\]
since $\varepsilon>0$, $v_n(0)\ne0$, and $0<2\theta_s<\pi/2$.
Thus the common trace changes sign at positive sound speed, even
when $\theta=2\theta_s$. Consequently, the incoming data themselves
preclude a positive lower bound for both $\alpha$ and $-\beta$
throughout the interaction region. Nevertheless, this does not mean that the system necessarily loses hyperbolicity in the interaction region in this case. To ensure the hyperbolicity of the system, one need control $\delta$ away from both $0$ and $\pi/2$.
\end{rem}

\begin{lem}\label{lem4}
Let the hypotheses of Lemma~\ref{lem3} hold.
After decreasing $\nu_0$ if necessary, there exists
a constant $\widehat C=\widehat C(\gamma,\theta)>0$
such that, whenever $\varepsilon a_0^2\leq\nu_0$,
\[
 0<\bar\partial^+a\le \widehat{C},\qquad
 0<\bar\partial^-a\le \widehat{C}
\]
at every point of $\Omega_\varsigma$. The constants $\nu_0$ and $\widehat{C}$
are independent of $\varsigma$, $a_0$, and $\varepsilon$.
\end{lem}
\begin{proof}
Thanks to Lemmas \ref{lem2} and \ref{lem3}, we know that $\bar\partial^+a$ and $\bar\partial^-a$ are positive in $\Omega_\varsigma$. Next we derive their upper bounds.
All constants in the $O(\cdot)$ estimates below depend only on
$\gamma$ and $\theta$.

\paragraph{Boundary data.}
We recall \eqref{5.9c} to obtain
$$
\zeta'(a)\ge\fr{1}{2}\left(1+\fr{1}{\kappa}\right),
$$
which together with \eqref{5.1a} gives
\[
 \left.\bar\partial^-a\right|_{k_1}
 \leq \fr{2\kappa}{1+\kappa}, \qquad
 \left.\bar\partial^+a\right|_{k_2}
 \leq \fr{2\kappa}{1+\kappa}.
\]

\paragraph{Uniform estimates for the coefficients.}
The interior angle and position estimates give
$\delta$ in a compact subinterval of $(0,\pi/2)$ depending only on
$\gamma,\theta$, and $|\boldsymbol x|+|\boldsymbol u|\le Ca_0$.
In particular, $\sin(2\delta)$ is bounded below by Lemma \ref{lem3}.
For $\vartheta=\alpha,\beta$, we have
\begin{align*}
\begin{split}
 \sqrt{1-\varepsilon x_{n_\vartheta}^2}=1+O(\varepsilon a_0^2),\qquad \sqrt K=1+O(\varepsilon a_0^2),
\end{split}
\end{align*}
from which and \eqref{5.13a} we gain
\[
 \frac{U_{n_\alpha}}{H_\alpha}
 =-\tan\delta+O(\varepsilon a_0^2),\qquad
 \frac{U_{n_\beta}}{H_\beta}
 =\tan\delta+O(\varepsilon a_0^2).
\]
Utilizing \eqref{4.18} gives
\begin{align}\label{5.15}
\Omega_{\rm rel}=\fr{\cos(2\delta)}{\kappa}-1+O(\varepsilon a_0^2).
\end{align}
The following coefficient estimates depend only on
$|\boldsymbol x|+|\boldsymbol u|\le Ca_0$, $a\le a_0$
and a fixed compact range of $\delta$ in $(0,\pi/2)$.
Substituting into \eqref{4.20}--\eqref{4.21} gives
\begin{align}\label{c1}
\begin{split}
 A_{++}&=\left(1-\frac{\cos(2\delta)}{\kappa}\right)
 \tan\delta+O(\varepsilon a_0^2),\\
 A_{--}&=\left(\frac{\cos(2\delta)}{\kappa}-1\right)
 \tan\delta+O(\varepsilon a_0^2),\\
 A_{-+}&=\frac{1+\kappa}{\kappa}\tan\delta+O(\varepsilon a_0^2),
 \qquad A_{+-}=-\frac{1+\kappa}{\kappa}\tan\delta+O(\varepsilon a_0^2),\\
 F_{+-}&=\sin(2\delta)\tan\delta+O(\varepsilon a_0^2),
 \qquad F_{-+}=-\sin(2\delta)\tan\delta+O(\varepsilon a_0^2).
\end{split}
\end{align}
In particular,
\begin{equation}\label{5.19}
 \frac{A_{-+}}{\sin(2\delta)}\ge \frac{\kappa+1}{4\kappa},
 \qquad -\frac{A_{+-}}{\sin(2\delta)}\ge \frac{\kappa+1}{4\kappa}.
\end{equation}
The explicit relativistic terms in \eqref{4.25} are
$O(\varepsilon a_0^2)$; substituting \eqref{c1} into the
remaining terms gives
\begin{equation}\label{fw-M-rel}
 M_\pm=\frac{\kappa+\cos^2(2\delta)}
 {\kappa(1+\cos(2\delta))}+O(\varepsilon a_0^2).
\end{equation}
Thus $M_\pm\ge1/4$ for small $\varepsilon a_0^2$.
Also, for a suitable constant $\widetilde C$,
\[
 \left|\frac{F_{-+}-\cos(2\delta)F_{+-}}{\sin(2\delta)}\right|,
 \quad
 \left|\frac{\cos(2\delta)F_{-+}-F_{+-}}{\sin(2\delta)}\right|
 \le \widetilde C.
\]

\paragraph{A constant upper barrier.}
Since $\bar{\pa}^\pm a>0$ and
$M_+,M_->0$, discarding these terms in \eqref{4.24} and applying \eqref{5.19} gives
\begin{align}\label{5.21}
\begin{split}
 -a\bar\partial^+(\bar\partial^-a)
 &\le \bar\partial^-a\,\left(\widetilde{C}-\frac{\kappa+1}{4\kappa}\bar\partial^-a\right),\\
 -a\bar\partial^-(\bar\partial^+a)
 &\le \bar\partial^+a\,\left(\widetilde{C}-\frac{\kappa+1}{4\kappa}\bar\partial^+a\right).
\end{split}
\end{align}
Now choose
\[
 \widehat{C}=1+\frac{4\kappa(1+\widetilde{C})}{\kappa+1}.
\]
Along a $\Lambda_+$-characteristic issuing from $k_1$, the incoming value of
$\bar\partial^-a$ is strictly less than $\widehat{C}$. If it first reaches
$\widehat{C}$ at an interior point in $\Omega_\varsigma$, then $-a\bar\partial^+(\bar\partial^-a)\geq0$ at this point. However, it follows by \eqref{5.21} that $-a\bar\partial^+(\bar\partial^-a)<0$ at this point. This leads to a contradiction.
Along a $\Lambda_-$-characteristic issuing from $k_2$, the analysis is similar. The proof of the lemma is complete.
\end{proof}

\begin{lem}\label{lem5}
Assume that the hypotheses of Lemma \ref{lem3} hold. For sufficiently small
$\varepsilon a_0^2\le \nu_0(\gamma,\theta)$, the following conclusions
hold in the region $\Omega_\varsigma$.
\begin{enumerate}
\item
Each $\Lambda_+$-characteristic and each $\Lambda_-$-characteristic
can be written, on its interval of projection onto the $\xi$-axis,
as a graph $\eta=\eta_+(\xi)$ and $\eta=\eta_-(\xi)$, respectively.
There exist two constants $0<\mu_1<\mu_2$, depending only on $\gamma$ and $\theta$,
such that
\begin{equation}\label{5.22}
 \mu_1\le \eta_+'(\xi)=\tan\alpha\le \mu_2,
 \qquad
 -\mu_2\le \eta_-'(\xi)=\tan\beta\le -\mu_1.
\end{equation}
That is, in the interaction region, $\Lambda_+$-characteristic curves are increasing, while $\Lambda_-$-characteristic curves are decreasing.

\item
%At every point with $a>0$, the two characteristics through that
%point satisfy
%\begin{equation}\label{eq:characteristic-curvature-sign}
% \operatorname{sgn}\eta_+''=-\operatorname{sgn}\Omega_{\rm rel},
% \qquad
% \operatorname{sgn}\eta_-''=\operatorname{sgn}\Omega_{\rm rel}.
%\end{equation}
%In particular,
There exists a constant $\mu_3=\mu_3(\gamma,\theta)>0$, depending only on $\gamma$ and $\theta$, such that
\begin{equation}\label{5.25}
\begin{aligned}
 \delta\le\theta_s-\mu_3\varepsilon a_0^2
 &\quad\Longrightarrow\quad
 \eta_+''<0,\qquad \eta_-''>0,\\
 \delta\ge\theta_s+\mu_3\varepsilon a_0^2
 &\quad\Longrightarrow\quad
 \eta_+''>0,\qquad \eta_-''<0 .
\end{aligned}
\end{equation}
Consequently, every interior point of zero curvature, and hence
every interior inflection point, lies in
\begin{equation}\label{5.26}
 |\delta-\theta_s|\le \mu_3\varepsilon a_0^2.
\end{equation}
The constants $\mu_{1,2,3}$ are independent of $\varsigma$, the initial sound speed $a_0$, and $\varepsilon$.

\item
For $0<\theta<\theta_s$, the $\Lambda_+$-characteristics are strictly
concave and the $\Lambda_-$-characteristics are strictly convex
in a neighborhood of $P$ within the interaction region.
For $\theta_s\le\theta<2\theta_s$, the two curvature signs are
reversed in a neighborhood of $P$.
\end{enumerate}
\end{lem}
\begin{proof}
The proof is divided into several steps.
\paragraph{Monotonicity.}
The two numbers $\theta$ and $2\theta_s-\theta$ lie strictly between
$0$ and $\pi/2$. By the comparison of the boundary extrema in \eqref{5.10},
the endpoints in \eqref{5.9a}-\eqref{5.9b} differ by at most
$C\varepsilon a_0^2$ from these two numbers.
Hence, there
exists $\eta_0=\eta_0(\gamma,\theta)>0$ such that
\[
 \eta_0\le\alpha\le\frac{\pi}{2}-\eta_0,\qquad
 \eta_0\le-\beta\le\frac{\pi}{2}-\eta_0 .
\]
In particular, $\cos\alpha$ and $\cos\beta$ have positive lower
bounds throughout the interaction region $\Omega_\varsigma$.

Parametrize a $\Lambda_+$-characteristic by arclength $s$ in the
direction $e_\alpha=(\cos\alpha,\sin\alpha)$. Then
\[
 \frac{\mathrm d\xi}{\mathrm ds}=\cos\alpha>0,\qquad
 \frac{\mathrm d\eta}{\mathrm ds}=\sin\alpha .
\]
Thus $\xi$ is strictly increasing along the entire characteristic
segment and can be used as a parameter. Taking the ratio gives
$\eta_+'=\tan\alpha$. Along a $\Lambda_-$-characteristic the same
calculation with $e_\beta$ gives $\eta_-'=\tan\beta$.
The preceding bounds on $\alpha$ and $-\beta$ imply
\eqref{5.22}.

\paragraph{Exact curvature identities.}
Along the graph of a $\Lambda_+$-characteristic, we differentiate $\alpha$ with respect to $\xi$ to achieve
\[
 \frac{\mathrm d}{\mathrm d\xi}\alpha(\xi,\eta_+(\xi))
 =\alpha_\xi+\tan\alpha\,\alpha_\eta
 =\frac{\bar\partial^+\alpha}{\cos\alpha}.
\]
Differentiating $\eta_+'=\tan\alpha$ therefore yields
\[
 \eta_+''=\frac{\bar\partial^+\alpha}{\cos^3\alpha}.
\]
Similarly, $\eta_-''=\bar\partial^-\beta/\cos^3\beta$.
It follows from \eqref{4.11} and \eqref{4.20} that
\begin{equation}\label{5.27}
\begin{aligned}
 \eta_+''
 &=\frac{U_{n_\alpha}}{H_\alpha}
   \frac{\bar\partial^+a}{a\cos^3\alpha}\,\Omega_{\rm rel},\qquad
 \eta_-''
 =\frac{U_{n_\beta}}{H_\beta}
   \frac{\bar\partial^-a}{a\cos^3\beta}\,\Omega_{\rm rel}.
\end{aligned}
\end{equation}
By \eqref{5.8} and \eqref{5.13b}, we have
$$
\frac{U_{n_\alpha}}{H_\alpha}
   \frac{\bar\partial^+a}{a\cos^3\alpha}<0, \qquad {\rm and}\qquad \frac{U_{n_\beta}}{H_\beta}
   \frac{\bar\partial^-a}{a\cos^3\beta}>0.
$$
Thus
\begin{equation}\label{5.28}
 \operatorname{sgn}\eta_+''=-\operatorname{sgn}\Omega_{\rm rel},
 \qquad
 \operatorname{sgn}\eta_-''=\operatorname{sgn}\Omega_{\rm rel}.
\end{equation}
In particular, at a given
point the two graph curvatures vanish simultaneously, precisely when
$\Omega_{\rm rel}=0$.

Now recalling \eqref{5.15} gives
\[
 \left|\Omega_{\rm rel}
 -\frac{\cos(2\delta)-\cos(2\theta_s)}{\kappa}\right|
 \le C_1\varepsilon a_0^2,
 \qquad C_1=C_1(\gamma,\theta).
\]
Since $0<\delta<\pi/2$ and $0<\theta_s<\pi/4$, one has
$\sin(\delta+\theta_s)\ge\sin\theta_s$. Moreover,
$|\theta_s-\delta|<\pi/2$, so
$|\sin(\theta_s-\delta)|\ge 2|\theta_s-\delta|/\pi$.
It follows that
\begin{align*}
\frac{|\cos(2\delta)-\cos(2\theta_s)|}{\kappa}
 =&
 \bigg|\frac{2}{\kappa}\sin(\delta+\theta_s)\sin(\theta_s-\delta)\bigg| \\
 \geq &\frac{4\sin\theta_s}{\pi\kappa}\,|\delta-\theta_s|.
\end{align*}
Choosing $\mu_3>\pi\kappa C_1/(4\sin\theta_s)$ and utilizing \eqref{5.28}
yields \eqref{5.25}. At an interior
inflection point the continuous second derivative must vanish, which
proves \eqref{5.26}.

\paragraph{Curvature near the corner.}
At $P=(a_0\csc\theta,0)$ one has
\[
 a=a_0,\qquad \alpha=\theta,\qquad \beta=-\theta,\qquad
 x_{n_\alpha}=-a_0,\qquad x_{n_\beta}=a_0 .
\]
Thus the angular factor in \eqref{4.18} reduces to
\[
 \left.
 \frac{\cos(2\delta)-\varepsilon x_{n_\alpha}x_{n_\beta}}
 {\sqrt{1-\varepsilon x_{n_\alpha}^2}
  \sqrt{1-\varepsilon x_{n_\beta}^2}}
 \right|_P
 =
 \frac{\cos(2\theta)+\varepsilon a_0^2}{1-\varepsilon a_0^2}.
\]
Substitution into \eqref{4.18} gives
\begin{equation*}
 \Omega_{\rm rel}(P)
 =
 \frac{\cos(2\theta)}{\kappa(1+\varepsilon a_0^2/\gamma)}
 -\frac{1}{1-\varepsilon a_0^2}.
\end{equation*}
In particular,
\[
 \Omega_{\rm rel}(P)>0
 \quad\Longleftrightarrow\quad
 \cos(2\theta)>
 \kappa\,\frac{1+\varepsilon a_0^2/\gamma}{1-\varepsilon a_0^2}.
\]
For fixed $\theta<\theta_s$, the left-hand side is greater than
$\kappa$, and the inequality holds for sufficiently small
$\varepsilon a_0^2$. If $\theta\ge\theta_s$, then
$\cos(2\theta)\le\kappa$, whereas the right-hand side is strictly
greater than $\kappa$. Hence
$\Omega_{\rm rel}(P)<0$ in the latter case, including
$\theta=\theta_s$. Continuity from the interaction region preserves
each strict sign in a neighborhood of $P$. The asserted local
concavity and convexity now follow from
\eqref{5.28}.
\end{proof}

\begin{lem}\label{lem6}
Under the hypotheses of Lemmas~\ref{lem3} and~\ref{lem4}, there exists a constant
$\overline{C}=\overline{C}(\gamma,\theta)>0$, independent of $\varsigma, a_0$ and $\varepsilon$,  such that
\begin{equation}\label{5.29}
 \|(\alpha,\beta,u,v,a)\|_{C^1(\Omega_\varsigma)}
 \le \overline{C}(\gamma,\theta)\bigl(1+a_0+\varsigma^{-1}\bigr).
\end{equation}
\end{lem}
\begin{proof}
From Lemma~\ref{lem3}, we first have
$$
|\alpha|+|\beta|\le C(\gamma,\theta),\quad |\boldsymbol u|\le C(\gamma,\theta)a_0, \quad 0<a\le a_0.
$$
Thus to complete the proof of \eqref{5.29}, it suffices to establish the following gradient estimates for the variables
\begin{equation}\label{5.30}
 |\nabla u|+|\nabla v|+|\nabla a|
 +a\bigl(|\nabla\alpha|+|\nabla\beta|\bigr)
 \le C(\gamma,\theta)
 \qquad\text{in }\Omega_\varsigma
\end{equation}
for some constant $C(\gamma,\theta)>0$.

Note by the definition of $\bar{\partial}^\pm$ that for any scalar function $f\in C^1(\Omega_\varsigma)$, one has
\begin{align}\label{5.30a}
 f_\xi
 &=\frac{\sin\alpha\,\bar\partial^-f
          -\sin\beta\,\bar\partial^+f}{\sin(2\delta)},
\qquad
 f_\eta
 =\frac{\cos\beta\,\bar\partial^+f
          -\cos\alpha\,\bar\partial^-f}{\sin(2\delta)},
\end{align}
By Lemma~\ref{lem3} again, we see that $\sin(2\delta)$ admits a positive lower bound depending only on $\gamma$ and $\theta$. Thus
\begin{equation}\label{5.31}
 |\nabla f|
 \le C(\gamma,\theta)
      \bigl(|\bar\partial^+f|+|\bar\partial^-f|\bigr).
\end{equation}
In view of \eqref{5.30} and \eqref{5.31}, we only need to derive the following estimate
\begin{equation}\label{5.32}
 |\bar\partial^\pm u|+|\bar\partial^\pm v|
 +|\bar\partial^\pm a|
 +a|\bar\partial^\pm\alpha|+a|\bar\partial^\pm\beta|
 \le C(\gamma,\theta)
 \qquad\text{in }\Omega_\varsigma,
\end{equation}
where $C(\gamma,\theta)$ is independent of $\varsigma$, $a_0$, and $\varepsilon$.

We first estimate the characteristic derivatives of the physical
velocity $\boldsymbol u=(u,v)$. According to the expressions of $\boldsymbol P_\pm$, one has by Lemmas \ref{lem3} and \ref{lem4}
$$
|\boldsymbol P_+|+|\boldsymbol P_-|\le C(\gamma, \theta),
$$
which together with \eqref{4.12a} and Lemma \ref{lem4} gives
\[
 |\bar\partial^\pm u|+|\bar\partial^\pm v|
 +|\bar\partial^\pm a|\le C(\gamma, \theta)
\]
for some constant $C(\gamma, \theta)>0$ depending only on $\gamma$ and $\theta$.

Furthermore, the coefficient estimates in the proof of Lemma~\ref{lem4} give
\[
 |A_{++}|+|A_{+-}|+|A_{-+}|+|A_{--}|
 +|F_{+-}|+|F_{-+}|\le C(\gamma, \theta),
\]
uniformly for $0<a\le a_0$. Thus we obtain by the first-order identities in \eqref{4.11}
\begin{equation*}
a|\bar\partial^\pm\alpha|+a|\bar\partial^\pm\beta|
 \le C(\gamma,\theta)
 \qquad\text{in }\Omega_\varsigma.
\end{equation*}
The proof of the lemma is finished.
\end{proof}

\begin{lem}\label{lem7}
Let the hypotheses of Lemmas~\ref{lem3} and~\ref{lem4} hold. Suppose that the solution has been continued through every positive sound-speed truncation and that each level curve
$a=s$, with $0<s<a_0$, is a single arc joining $k_1$ and $k_2$.
Then every positive level $a=s$ in the interaction region is locally a
graph $\xi=\Xi_s(\eta)$ satisfying
\begin{equation}\label{ad1}
 \cot\beta<\Xi_s'(\eta)<\cot\alpha,
 \qquad |\Xi_s'(\eta)|\le C(\gamma,\theta)
\end{equation}
for some constant $C(\gamma,\theta)$ independent of $s, a_0$ and $\varepsilon$.

Let $k_1(0)$ and $k_2(0)$ denote the vacuum endpoints of the two
incoming characteristics. For every
$\eta\in\bigl(\eta(k_2(0)),\eta(k_1(0))\bigr)$, the limit
\[
 \Xi_0(\eta)=\lim_{s\downarrow0}\Xi_s(\eta)
\]
exists. The convergence is locally uniform, and the vacuum boundary
between $k_2(0)$ and $k_1(0)$ is the Lipschitz graph
$\xi=\Xi_0(\eta)$.

In the gas swept out by these levels,
\begin{align}\label{ad2}
 0<a(\xi,\eta)&\le C(\gamma,\theta)\bigl(\xi-\Xi_0(\eta)\bigr).
\end{align}
At every point $\boldsymbol x_0=(\Xi_0(\eta_0),\eta_0)$ on this
boundary, the gas-side traces satisfy
\begin{equation}\label{ad3}
 \boldsymbol u\longrightarrow\boldsymbol x_0,
 \qquad \nabla a^2\longrightarrow0 .
\end{equation}
In physical coordinates the interface satisfies the kinematic
free-boundary condition. All constants in the estimates are
independent of the level $a$, the
initial sound speed $a_0$, and $\varepsilon$.
\end{lem}
\begin{proof}
By Lemmas~\ref{lem3}, \ref{lem4} and \ref{lem6}, we know that $0<\bar\partial^+a,\bar\partial^-a\le C$, and $\alpha, -\beta$ take values
in a compact subinterval of $(0,\pi/2)$ depending only on
$\gamma,\theta$. In particular $\sin(2\delta)$ has a uniform
positive lower bound. We apply \eqref{5.30a} to obtain
\[
 a_\xi=\frac{\sin\alpha\,\bar\partial^-a-\sin\beta\,\bar\partial^+a}{\sin(2\delta)},\qquad
 a_\eta=\frac{\cos\beta\,\bar\partial^+a-\cos\alpha\,\bar\partial^-a}{\sin(2\delta)},
\]
which leads to
\[
 a_\xi>0,\qquad |\nabla a|\le C(\gamma,\theta).
\]
Thus the implicit function theorem applies at every positive level,
with $\xi$ as the dependent variable. Differentiating
$a(\Xi_s(\eta),\eta)=s$ at fixed $s$ gives
\[
 \Xi_s'=-\frac{a_\eta}{a_\xi}
 =\frac{(\sin\alpha\,\bar\partial^-a)\cot\alpha
             +((-\sin\beta)\bar\partial^+a)\cot\beta}
            {\sin\alpha\,\bar\partial^-a+(-\sin\beta)\bar\partial^+a}.
\]
The weights are strictly positive. Since $\cot\beta<0<\cot\alpha$,
this proves both assertions in \eqref{ad1}.

Along $k_1$ and $k_2$, differentiation with respect to the sound
speed gives
\[
 \frac{\mathrm d}{\mathrm da}\eta(k_1(a))
 =\left.\frac{\sin\beta}{\bar\partial^-a}\right|_{k_1(a)}<0,
 \qquad
 \frac{\mathrm d}{\mathrm da}\eta(k_2(a))
 =\left.\frac{\sin\alpha}{\bar\partial^+a}\right|_{k_2(a)}>0 .
\]
The graph intervals therefore expand as $s\downarrow0$.
Fix $\eta$ strictly between $\eta(k_2(0))$ and $\eta(k_1(0))$.
Then $\Xi_s(\eta)$ is defined for all sufficiently small $s>0$.
Differentiating $a(\Xi_s(\eta),\eta)=s$ at fixed $\eta$ gives
\[
 \partial_s\Xi_s(\eta)=\frac{1}{a_\xi(\Xi_s(\eta),\eta)}>0.
\]
Thus $\Xi_s(\eta)$ decreases as $s\downarrow0$ and is bounded
below by the position estimate $|\boldsymbol x|\le Ca_0$.
Consequently $\Xi_0(\eta)=\lim_{s\downarrow0}\Xi_s(\eta)$ exists.
The uniform slope bound passes to the limit and yields
\[
 |\Xi_0(\eta_2)-\Xi_0(\eta_1)|
 \le C(\gamma,\theta)|\eta_2-\eta_1|.
\]
To identify the endpoints, let $\eta_s=\eta(k_1(s))$.
For fixed interior $\eta$, pass to the limit in
\[
 |\Xi_s(\eta)-\xi(k_1(s))|\le C|\eta-\eta_s|.
\]
It follows that $\Xi_0$ extends to $\eta(k_1(0))$ with
value $\xi(k_1(0))$. Reflection gives the other endpoint.
The same slope bound gives uniform convergence on every compact
subinterval, by first taking the limit on a finite mesh and then
letting the mesh size tend to zero.

Fix $\eta$ and choose $0<\tilde{s}<s$ on the branch. Along the horizontal
segment swept out by the intermediate levels, the bound on $a_\xi$
gives
\[
 s-\tilde{s}
 =\int_{\Xi_{\tilde{s}}(\eta)}^{\Xi_s(\eta)}a_\xi(z,\eta)\,\mathrm dz
 \le C(\gamma,\theta)\bigl(\Xi_s(\eta)-\Xi_{\tilde{s}}(\eta)\bigr).
\]
Letting $\tilde{s}\downarrow0$ proves \eqref{ad2} at
$\xi=\Xi_s(\eta)$. It also shows that $a$ tends to zero on approach
to the graph from the gas, since $\Xi_0$ is continuous.
Moreover, $|\nabla a^2|\le2a|\nabla a|\le C(\gamma,\theta)a$, proving the
gradient trace in \eqref{ad3}.

For the velocity, the characteristic projection identity \eqref{4.7a}
and the interior angle estimate give $|\boldsymbol u-\boldsymbol x|
\le C(\gamma,\theta)a$. Thus, for any gas-side approach to $\boldsymbol x_0$,
\[
 |\boldsymbol u(\boldsymbol x)-\boldsymbol x_0|
 \le C(\gamma,\theta)a(\boldsymbol x)+|\boldsymbol x-\boldsymbol x_0|
 \longrightarrow0.
\]
For each fixed $\eta$, the corresponding point on the physical
vacuum boundary follows the trajectory
\[
 (x(t),y(t))=t\bigl(\Xi_0(\eta),\eta\bigr),\qquad t>0.
\]
Its velocity equals the gas-side trace of the fluid velocity at
that point.
In particular, wherever the interface has a unit normal, its normal
speed agrees with the normal fluid velocity. This holds almost
everywhere on the Lipschitz interface. The proof of the lemma is finished.
\end{proof}

\subsection{Higher-order estimates on the interaction region}\label{S53}

We now derive higher-order estimates on the
interaction region, which will be used to continue
the solution through every positive sound-speed level.

\begin{lem}\label{lem8}
Let the hypotheses of Lemmas~\ref{lem3} and~\ref{lem4} hold. Consider a smooth solution on the positive truncation $\Omega_\varsigma$.
There exists $\overline{C}=\overline{C}(\gamma,\theta)>0$, independent of $\varsigma, a_0$ and $\varepsilon$, such that
\begin{equation}\label{5.33}
 \|\nabla^2\alpha\|_{L^\infty(\Omega_\varsigma)}
 +\|\nabla^2\beta\|_{L^\infty(\Omega_\varsigma)}
 \le
 \frac{\overline{C}(\gamma,\theta)(1+a_0)}{\varsigma^3}
 \exp\!\left(\frac{\overline{C}(\gamma,\theta)a_0}{\varsigma}\right).
\end{equation}
In particular, $\alpha,\beta\in W^{2,\infty}(\Omega_\varsigma)$ for every fixed $\varsigma>0$.
\end{lem}
\begin{proof}

By Lemmas~\ref{lem3}, \ref{lem4} and \ref{lem6}, one obtains
\begin{align}\label{5.34}
\begin{split}
0<\bar\partial^+a, \bar\partial^-a\le C(\gamma,\theta),\quad
 |\nabla\boldsymbol u|+|\nabla a|\le C(\gamma,\theta),\\
 a(|\nabla\alpha|+|\nabla\beta|)\le C(\gamma,\theta),\quad
 \sin(2\delta)\ge \underline{c}(\gamma,\theta)>0,
\end{split}
\end{align}
for some constants $C(\gamma,\theta)$ and $\underline{c}(\gamma,\theta)$. Moreover, \eqref{5.19} gives
\[
 A_{-+}\ge \frac{1+\kappa}{4\kappa}\sin(2\delta),
 \qquad
 -A_{+-}\ge \frac{1+\kappa}{4\kappa}\sin(2\delta).
\]
Thus $A_{-+}$ and $A_{+-}$ are bounded away from zero in absolute
value, uniformly up to the vacuum. This justifies all the
quotients appearing in the expressions of $\mathcal{M}_{1,2}, \mathcal{N}_{1,2}$ in \eqref{4.36}-\eqref{4.37}.

\paragraph{Mixed derivatives.}
Consider any of the coefficient functions
\[
\mathcal G\in
\left\{
 A_{++},A_{+-},A_{-+},A_{--},
 F_{+-},F_{-+},M_+,M_-,
 \frac{F_{-+}}{A_{-+}},
 \frac{F_{+-}}{A_{+-}}
\right\}.
\]
By \eqref{4.7a} and \eqref{5.13a}, we have
\[
 \underline{c}a\leq |U_{n_\vartheta}|\leq Ca,\qquad
 \underline{c}a\leq |H_\vartheta|\leq Ca,
 \qquad \vartheta=\alpha,\beta.
\]
Regarding $(\boldsymbol x,\boldsymbol u,a,\alpha,\beta)$
as independent variables, direct differentiation
of the coefficient expressions yields
\begin{equation}\label{5.35}
\begin{aligned}
 |\mathcal G|+|\partial_\alpha\mathcal G|
 +|\partial_\beta\mathcal G|
 &\leq C(\gamma,\theta),\\
 |\nabla_{\boldsymbol x}\mathcal G|
 +|\nabla_{\boldsymbol u}\mathcal G|
 +|\partial_a\mathcal G|
 &\leq \frac{C(\gamma,\theta)}{a}.
\end{aligned}
\end{equation}
Then, by the chain rule and \eqref{5.34}, we obtain
\[
\begin{aligned}
 |\bar\partial^\pm\mathcal G|
 &\leq \frac{C}{a}
 \left(1+|\bar\partial^\pm\boldsymbol u|
          +|\bar\partial^\pm a|\right)
 +C\left(|\bar\partial^\pm\alpha|
         +|\bar\partial^\pm\beta|\right)\leq \frac{C(\gamma,\theta)}{a}.
\end{aligned}
\]
This leads to
\begin{equation}\label{5.36}
 |\mathcal M_1|+|\mathcal M_2|
 +a\bigl(|\mathcal N_1|+|\mathcal N_2|\bigr)
 \le C(\gamma,\theta)
 \qquad\text{in }\Omega_\varsigma.
\end{equation}
We combine \eqref{4.27}, \eqref{4.35}, \eqref{5.32} and \eqref{5.36} to obtain
\begin{equation}\label{5.37}
|\bar\partial^+\bar\partial^-\alpha|+|\bar\partial^-\bar\partial^+\alpha| +|\bar\partial^+\bar\partial^-\beta|
+|\bar\partial^-\bar\partial^+\beta|
\le \fr{C(\gamma,\theta)}{a^2}.
\end{equation}
Furthermore, one immediately achieves by \eqref{4.24} and \eqref{5.34}
\begin{equation}\label{5.38}
 |\bar\partial^-\bar\partial^+a|+|\bar\partial^+\bar\partial^-a|\le \fr{C(\gamma,\theta)}{a}.
\end{equation}

\paragraph{Pure derivatives.} We first derive the estimates for the pure derivatives of the sound speed $a$. We give the details for $\bar\partial^+\bar\partial^+a$.
Rewriting the second equation of \eqref{4.24} as
\[
 \bar\partial^-\bar\partial^+a=\frac1a\,\Phi,\qquad
 \Phi=\bar\partial^+a\left[
 \frac{\cos(2\delta)F_{-+}-F_{+-}}{\sin(2\delta)}
 -\frac{A_{+-}}{\sin(2\delta)}\bar\partial^+a+M_-\bar\partial^-a\right].
\]
Here $|\Phi|\le C(\gamma,\theta)$. On differentiating $\Phi$ along
$\bar\partial^+$, derivatives of its coefficients are bounded
by $C(\gamma,\theta)/a$, and $|\bar\partial^+\bar\partial^-a|\le C(\gamma,\theta)/a$. The only remaining second derivative is $\bar\partial^+\bar\partial^+a$, which enters linearly with
a bounded coefficient. Consequently,
\[
 \left|\bar\partial^+\!\left(\frac{\Phi}{a}\right)\right|
 \le \frac{C(\gamma,\theta)}{a}|\bar\partial^+\bar\partial^+a|+\frac{C(\gamma,\theta)}{a^2}.
\]
Thus one obtains
\begin{equation}\label{5.39}
|\bar\partial^+\bar\partial^-(\bar\partial^+a)|\leq \frac{C(\gamma,\theta)}{a}|\bar\partial^+\bar\partial^+a|+\frac{C(\gamma,\theta)}{a^2}.
\end{equation}

To interchange the characteristic derivatives, we utilize \eqref{4.27} to achieve
\begin{align*}
& \bar\partial^+\bar\partial^-(\bar\partial^+a)-\bar\partial^-\bar\partial^+(\bar\partial^+a)
  \\
=& \frac{\bar\partial^+\beta-\cos(2\delta)\bar\partial^-\alpha}
      {\sin(2\delta)}\,\bar\partial^+(\bar\partial^+a) +\frac{\bar\partial^-\alpha-\cos(2\delta)\bar\partial^+\beta}
       {\sin(2\delta)}\,\bar\partial^-(\bar\partial^+a),
\end{align*}
which together with \eqref{5.39} yields
\begin{equation}\label{5.40}
 |\bar\partial^-(\bar\partial^+\bar\partial^+a)|
 \le \frac{C(\gamma,\theta)}{a}|\bar\partial^+\bar\partial^+a|+\frac{C(\gamma,\theta)}{a^2}.
\end{equation}

The incoming value of the pure derivative $\bar\partial^+\bar\partial^+a$ can be determined by
tangential differentiation of the prescribed data. On $k_2$, we have
$\bar\partial^+a=\sin(2\delta)/\zeta'(a)$, and then
\[
 \left.\bar\partial^+\bar\partial^+a\right|_{k_2}
 =\frac{2\cos(2\delta)}{\zeta'(a)}\,\bar\partial^+\delta
  -\frac{\sin(2\delta)\zeta''(a)}{\zeta'(a)^2}\cdot\fr{\sin(2\delta)}{\zeta'(a)},
\]
which implies that
\[
 \left.|\bar\partial^+\bar\partial^+a|\right|_{k_2}\le \fr{C(\gamma,\theta)}{a}.
\]

To integrate \eqref{5.40}, we trace the
$\Lambda_-$-characteristic back to $k_2$. The sound speed increases on
this backward segment, so $a\ge\varsigma$ throughout. Since the $\xi$-component of its unit tangent has fixed sign and magnitude $|\cos\beta|\ge c(\gamma,\theta)>0$, its length is bounded by the span in $\xi$ divided by $c(\gamma,\theta)$. The position estimate thus bounds its length by $C(\gamma,\theta)a_0$.
Replacing $a$ by $\varsigma$ in the differential inequalities
and integrating the resulting scalar inequality gives
\begin{equation}\label{5.41}
 |\bar\partial^+\bar\partial^+a|
 \le \frac{C(\gamma,\theta)(1+a_0)}{\varsigma^2}
      \exp\!\left(\frac{C(\gamma,\theta)a_0}{\varsigma}\right).
\end{equation}
The same estimate also holds for $\bar\partial^-\bar\partial^-a$.

Now
differentiating the first two equations in \eqref{4.11} along
$\bar\partial^+$ and the last two equations along $\bar\partial^-$,
we apply the estimates $\bar\partial^+\bar\partial^+a$ and $\bar\partial^-\bar\partial^-a$ to obtain
\[
 |\bar\partial^+\bar\partial^+\alpha|
 +|\bar\partial^-\bar\partial^-\alpha|+|\bar\partial^+\bar\partial^+\beta|
 +|\bar\partial^-\bar\partial^-\beta|
 \le \frac{C(\gamma,\theta)(1+a_0)}{\varsigma^3}
      \exp\!\left(\frac{C(\gamma,\theta)a_0}{\varsigma}\right).
\]
Finally, one has for $\vartheta,\varphi\in\{\alpha,\beta\}$,
\[
 e_\vartheta^{\mathsf T}(\nabla^2 f)e_\varphi
 = e_\vartheta\cdot\nabla(e_\varphi\cdot\nabla f)
   -(e_\vartheta\cdot\nabla\varphi)(n_\varphi\cdot\nabla f).
\]
For $f=\alpha,\beta$, the product on the right is bounded by $C(\gamma,\theta)/a^2$.
The matrix with columns $e_\alpha,e_\beta$ has a uniformly bounded
inverse because $|\det(e_\alpha,e_\beta)|=\sin(2\delta)\ge \underline{c}(\gamma,\theta)$.
The mixed and pure characteristic estimates therefore give
\eqref{5.33} in Cartesian coordinates.
Moreover, applying the same identity to $a$ and using
\eqref{5.38} and \eqref{5.41}, we obtain
$|\nabla^2 a|\leq C_\varsigma$ on $a\geq\varsigma>0$.
Differentiating \eqref{4.12a} and using the preceding
estimates also gives
\[
 |\nabla^2 a|+|\nabla^2\boldsymbol u|
 \leq C_\varsigma
 \qquad\text{on }a\geq\varsigma,
\]
where $C_\varsigma$ may depend on $\gamma,\theta,a_0$ and $\varsigma$. The proof of the lemma is complete.
\end{proof}

\subsection{Proof of Theorem \ref{thm}}\label{S54}

Based on the a priori estimates established above, we now
complete the proof of Theorem~\ref{thm}.

\paragraph{Proof of Theorem \ref{thm}.}
The local existence and uniqueness of smooth solutions
near the point $P$ follow from the classical theory
for quasilinear strictly hyperbolic systems
\cite{Li-Yu}, applied to \eqref{2.9} together with
the pseudo-Bernoulli law \eqref{eq:Be}.

We next continue the local solution through every
positive sound-speed level. Fix $s>0$.
By Lemmas~\ref{lem2}--\ref{lem6} and \eqref{4.24},
we have
\[
 \left|\bar\partial^\mp
 \log\bar\partial^\pm a\right|
 \leq \frac{C}{s}
 \qquad\text{for }a\geq s.
\]
Since the incoming values of $\bar\partial^\pm a$
are bounded away from zero and the characteristic
curves have lengths bounded by $Ca_0$, integration
along the characteristics yields
\[
 \bar\partial^\pm a
 \geq \underline{c}\exp\left(-\frac{Ca_0}{s}\right)>0.
\]
It follows from \eqref{5.30a} that
\[
 a_\xi
 =\frac{\sin\alpha\,\bar\partial^-a
       -\sin\beta\,\bar\partial^+a}
       {\sin(2\delta)}
 \geq c_s>0
\]
for some constant $c_s$.
Hence each positive sound-speed level is locally
a graph $\xi=\Xi_s(\eta)$ and is uniformly
transverse to both characteristic families
on every fixed positive sound-speed layer.

For levels sufficiently close to $a_0$, the local
Goursat solution ensures that each level is a single
arc joining $k_1$ and $k_2$.
Let $s_0$ be the infimum of the sound speeds to
which the solution can be continued with every
intermediate level being a single arc joining
$k_1$ and $k_2$. Suppose that $s_0>0$.
The preceding estimates give
\[
 0<\partial_s\Xi_s(\eta)
 =\frac{1}{a_\xi(\Xi_s(\eta),\eta)}
 \leq C_{s_0},
 \qquad s>s_0.
\]
Together with the uniform slope bound obtained from
\eqref{5.30a}, this implies that the level curves
converge to a single arc joining the corresponding
points on $k_1$ and $k_2$ as $s\downarrow s_0$.

For $\phi=a,u,v,\alpha,\beta$, the preceding
second-order estimates yield
\[
 \left|\frac{\partial}{\partial s}
 \nabla \phi(\Xi_s(\eta),\eta)\right|
 =
 \left|\frac{\partial_\xi\nabla \phi}{a_\xi}\right|
 \leq C_{s_0},
\]
which together with the uniform slope bounds ensures
that the solution and its first derivatives converge
uniformly to continuous traces on the limiting arc.
Since the limiting curve remains non-characteristic
and the system remains strictly hyperbolic,
the local continuation theory \cite{LiT, Dai},
together with the prescribed data on $k_1$ and $k_2$
near its endpoints, allows us to extend the solution
beyond $a=s_0$.
On every fixed positive sound-speed layer,
the differentiated hyperbolic equations propagate
the higher regularity of the smooth incoming data.
Thus the continuation preserves smoothness.
The implicit function theorem also ensures that the
nearby sound-speed levels remain single arcs joining
the two characteristic boundaries.
This contradicts the definition of $s_0$.
Therefore, the unique smooth solution can be continued
through every positive sound-speed level, and each
such level is a single arc joining $k_1$ and $k_2$.

Finally, applying Lemma~\ref{lem7}, we obtain the
Lipschitz vacuum boundary, the continuous gas-side
velocity trace, and the kinematic condition.
The remaining properties of the characteristic
curves follow from Lemma~\ref{lem5}.
This completes the proof of Theorem~\ref{thm}.

\section{Bi-symmetric 4R Riemann problem}\label{S6}

In this section, we utilize the characteristic decompositions derived in Section \ref{S4} to solve
the bi-symmetric 4R Riemann problem for the relativistic Euler equations \eqref{1.1}.

Throughout this section, we assume $1+\sqrt2<\gamma<3$ and denote
\[
r=\frac{a_2}{a_1},\qquad \nu=\varepsilon a_1^2.
\]
Then we have
\[
 \frac{1}{\sqrt2}<\kappa<1,
 \qquad 2\theta_s<\frac{\pi}{4}=\theta.
\]
All constants below may depend on $\gamma$ and on the fixed angular margins chosen in the proof, but are independent of $r$ and $\nu$ unless explicitly stated otherwise. We always choose $r$ first and then choose $\nu$ sufficiently small.

\subsection{Bi-symmetric four rarefaction waves}\label{S61}

We first show that the Riemann data in \eqref{four-data} can give rise to four centered rarefaction waves in the self-similar plane.

\begin{lem}\label{four-fan}
For fixed $\gamma$ and $0<r<1$, if $\nu$ is sufficiently small, there is a locally unique positive $L$ near
$a_1(1-r)/(\gamma-1)$ for which the four separating half-axes generate centered rarefactions.
\end{lem}
\begin{proof}
We only give the calculation on the upper vertical half-axis, and the other three profiles can be obtained by reflection in the two diagonals and their composition. Taking the normal in the positive $\xi$ direction, the tangential component of the weighted velocity is then $w_2\equiv L$, and the fan speed is $\zeta=\xi=x/t$. Since $w_2$ is constant and $w_1$ depends only on $\xi$, the irrotationality condition $w_{1\eta}=w_{2\xi}$ is then satisfied.

It follows by \eqref{eq:dB} and \eqref{b1} that
$$
d(h\Gamma)=\varepsilon\zeta\,dw_1,\qquad
d\Big(\fr{n}{h}w_1\Big)=\zeta\,d(n\Gamma).
$$
Using the relation $(h\Gamma)^2=h^2+\varepsilon(w_1^2+L^2)$, and taking $a$ as independent
variable, we obtain
\[
 (\zeta h\Gamma-w_1)\fr{{\rm d}w_1}{{\rm d}a}=\fr{h}{\varepsilon}\fr{{\rm d}h}{{\rm d}a},\qquad
 (1-\varepsilon\zeta^2)\fr{{\rm d}w_1}{{\rm d}a}=(\zeta h\Gamma-w_1)\fr{\rm d}{{\rm d}a}\log\fr{n}{h}.
\]
Recalling \eqref{2.3a} and \eqref{2.7} yields
\begin{align}
 \zeta h\Gamma-w_1&=a h\sqrt{\fr{1-\varepsilon\zeta^2}{1-\varepsilon a^2}},
 \label{four-speed}\\
 \fr{{\rm d}w_1}{{\rm d}a}&=\frac{h}{\kappa(1+\varepsilon a^2/\gamma)}
 \sqrt{\frac{1-\varepsilon a^2}{1-\varepsilon\zeta^2}}.
 \label{four-profile}
\end{align}

For the matching argument, we normalize $a,w_1,L,\zeta$ by $a_1$. At $\nu=0$, one has $h=\Gamma=1$, and \eqref{four-speed} becomes
\[
 \tilde\zeta=\tilde w_1+\tilde a.
\]
The derivative of the residual $\tilde\zeta-\tilde w_1-\tilde a$ with respect to $\tilde\zeta$ is one. Thus, on a compact neighborhood of the classical
profile, the implicit function theorem determines
$\tilde\zeta$ smoothly in terms of
$(\tilde a,\tilde w_1,\tilde L,\nu)$ for small $\nu$.
At $\nu=0$, \eqref{four-profile} reduces to
\[
 \frac{d\tilde w_1}{d\tilde a}=\frac1\kappa.
\]
Starting from $\tilde w_1(r)=-\tilde L$, we obtain
\[
 \tilde w_1(1)=-\tilde L+\frac{1-r}{\kappa}.
\]
The endpoint matching condition $\tilde w_1(1)=\tilde L$ is therefore equivalent, at $\nu=0$, to
\[
 \mathcal F(\tilde L,0):=\frac{1-r}{\kappa}-2\tilde L=0.
\]
Its unique zero is
\[
 \tilde L_0=\frac{1-r}{2\kappa}=\frac{1-r}{\gamma-1},
 \qquad \partial_{\tilde L}\mathcal F(\tilde L_0,0)=-2\ne0.
\]
The smooth dependence of the solution of \eqref{four-profile} on its initial value and on $\nu$, followed by the implicit function theorem at this simple zero, gives a unique nearby matching value $L>0$ for all sufficiently small $\nu$.

Along the classical profile, we see that
\[
 \frac{d\tilde\zeta}{d\tilde a}
 =1+\frac1\kappa>0.
\]
By continuity, this derivative remains positive for small $\nu$. Hence the inverse profile $a=a(\zeta)$ exists and is a single centered fan. The same argument is uniform for $0\le r\le1/2$, since the classical matching roots form a compact family and the derivative of the matching function remains equal to $-2$. This proves the stated estimates.
\end{proof}

For later use, we record the consequence of Lemma~\ref{four-fan} in the form
\begin{equation}\label{6.4}
 \frac{L}{a_1}=\frac{1-r}{2\kappa}+O_\gamma(\nu),
 \qquad
 \zeta'(a)=1+\frac1\kappa+O_\gamma(\nu),
 \qquad 0\le r\le\frac12.
\end{equation}
In particular, if $r$ and then $\nu$ are sufficiently small, $L$ is comparable to $a_1$, whereas $a_2=ra_1$ is much smaller than $L$.

To construct the interaction adjacent to state I, we use the axis $e_\theta=(1,1)/\sqrt2$ as the first coordinate axis and set $\theta=\pi/4$. The two incoming characteristics are denoted by $k_1,k_2$, as in the gas expansion problem. At their intersection $P$, the two planar heads are perpendicular. Their traces have the common state I and satisfy the tangential characteristic equations because they are restrictions of the planar rarefaction profiles. Notice that $2\theta_s<\pi/4$ in the present range of
$\gamma>1+\sqrt{2}$, so one needs a separate angle estimate for this patch. Since the two incoming characteristics are transverse
at $P$ and their data satisfy the compatibility
conditions, the local Goursat theory used in
Section~\ref{S54} gives a unique local solution
near $P$.

\subsection{The first interaction}\label{S62}

\begin{lem}[Estimates of boundary data]\label{fw-in}
Let $d<\theta_s$ be positive and sufficiently close to $\theta_s$. For sufficiently small $\nu$, one has $d<\delta\le\theta$ along $k_1,k_2$ down to $a=a_2$. Moreover, for each fixed $m>0$, the incoming tangential sound-speed derivative satisfies
\begin{align}\label{b2}
 0<\bar\partial_{\rm in}a
 <\kappa\tan\delta(1+m)
\end{align}
when $\nu$ is sufficiently small. Moreover, for any fixed $d_*\in(\theta_s,\theta)$,
one has $\delta(a_2)\leq d_*$ if $r$ and subsequently
$\nu$ are sufficiently small.
\end{lem}
\begin{proof}
On $k_1$, $\alpha=\theta$. With $\tau=\log(a_1/a)$,
\eqref{4.11} gives $2d\delta/d\tau=A_{--}$.
First restrict to $\theta_s-\eta_0\le\delta\le\theta+\eta_0$,
where $\eta_0>0$ is small. By \eqref{6.4} and the
transverse angle $2\delta$ between the two characteristics,
\[
 \left|\frac{d\boldsymbol x}{da}\right|
 =\frac{\zeta'(a)}{\sin(2\delta)}\le C.
\]
Since the fan heads are $O(a_1)$ and the states satisfy
\eqref{four-speed}--\eqref{four-profile}, we have
$|\boldsymbol x|+|\boldsymbol u|\le Ca_1$.
Consequently \eqref{c1}, with $a_1$ in place of $a_0$,
yields
\begin{align}\label{6.5}
 2\frac{d\delta}{d\tau}
 =\left(\frac{\cos(2\delta)}\kappa-1\right)\tan\delta+O(\nu).
\end{align}
The error is uniform on this restricted interval.
The right-hand side is positive at $\theta_s-\eta_0$
and negative at $\theta=\pi/4$ for sufficiently small $\nu$.
As $\delta|_{\tau=0}=\theta$, the solution remains
in $(\theta_s-\eta_0,\theta]$ throughout the fan and can be
continued to $a_2$.
Choose $\eta_0<\theta_s-d$.

As in \eqref{5.1a}, $\bar\partial_{\rm in}a
=\sin(2\delta)/\zeta'(a)$, and hence
\begin{align}\label{6.6}
 \frac{\bar\partial_{\rm in}a}{\kappa\tan\delta}
 =\frac{1+\cos(2\delta)}{\kappa\zeta'(a)}.
\end{align}
By \eqref{6.4}, this ratio is at most
$(1+\cos(2(\theta_s-\eta_0)))/(1+\kappa)+O(\nu)$.
Choosing $\eta_0$ and then $\nu$ small gives \eqref{b2}.
Finally, for any fixed $d_*\in(\theta_s,\theta)$,
the right-hand side of \eqref{6.5} is bounded above by
a negative constant on $[d_*,\theta]$.
Thus $\delta\le d_*$ after a bounded $\tau$-interval
and remains so thereafter. Taking $\log(1/r)$ larger
than this interval proves the last assertion. The estimates
on $k_2$ follow by symmetry.
\end{proof}

\begin{lem}[Uniform estimates in the interaction patch]\label{fw-bar} There exist constants
$0<d<\theta_s<\theta<D<\pi/2$
and $\varkappa,\lambda_0,a_*>0$,
independent of $r$ and $\nu$, such that,
for sufficiently small $\nu$,
\[
 d<\delta<D,
 \quad
 a_*<\bar\partial^\pm a
 <\kappa\tan\delta\bigl(1+\lambda_0e^{-\varkappa\delta}\bigr),
 \quad
 |\boldsymbol x-\boldsymbol u|\le Ca,
 \quad |\boldsymbol x|\le Ca_1
\]
on the first interaction patch.
The upper derivative estimate is valid on any fixed upper angle interval ending at $D<\pi/2$, provided the angle rectangle and the corresponding incoming bounds hold.
\end{lem}
\begin{proof}
We employ a simultaneous first-contact argument
as in the proof of Lemma~\ref{lem3}.

Choose $D>\theta=\pi/4$ sufficiently close to $\theta$
such that
\[
 D<\frac{\pi}{2},\qquad
 1+2\cos(2D)-\kappa>0.
\]
Set $m=(D-\theta)/4$ and define
\begin{align}\label{6.26}
 w=K_0\varepsilon
 \left[C_0a_1^2+a_1(\xi(P)-\xi)+a_1^2-a^2\right].
\end{align}
For both $\widehat\alpha$ and $-\widehat\beta$,
we use the interval
\begin{align}\label{6.23}
 (2\theta_s-\theta-m-w,\ \theta+m+w).
\end{align}
We first work on a region where
\[
\begin{gathered}
 \varepsilon|\boldsymbol x|^2<1,\qquad
 d<\delta<D,\\
 2\theta_s-\theta-m-w
 <\widehat\alpha,-\widehat\beta<\theta+m+w,\\
 a_*<\bar\partial^\pm a
 <\kappa\tan\delta
 (1+\lambda_0e^{-\varkappa\delta}),
\end{gathered}
\]
where $d,\varkappa,\lambda_0,a_*$ will be
chosen below.

\paragraph{The position and angle estimates.}
As in Lemma~\ref{lem3}, integrating the rapidity
identity \eqref{b3} from $P$, with
$|\boldsymbol u(P)|\leq Ca_1$,
and using \eqref{4.7a}, we obtain
\begin{equation}\label{fw-position-rel}
 |\boldsymbol u|\leq Ca_1,\qquad
 |\boldsymbol x-\boldsymbol u|\leq Ca,\qquad
 |\boldsymbol x|\leq Ca_1.
\end{equation}
Consequently, $\varepsilon|\boldsymbol x|^2
\leq C\nu<1/2$ for sufficiently small $\nu$.

By the position estimate, we can choose $C_0$
sufficiently large so that
\[
 0<w\leq CK_0\nu.
\]
For fixed $K_0$ and sufficiently small $\nu$,
the corrected-angle bounds in \eqref{6.23} therefore imply
$\cos\alpha,\cos\beta\geq \underline{c}>0$.
Since the two endpoints in \eqref{6.23}
sum to $2\theta_s$, the angular contact
argument in Lemma~\ref{lem3} shows that
the outward rate at any proposed angular
contact is bounded above by
\begin{align}\label{6.24}
 C\varepsilon(a_1+a\bar\partial^\pm a).
\end{align}
On the other hand,
\begin{align}\label{6.27}
\begin{split}
 -\bar\partial^+w
 &=K_0\varepsilon
 (a_1\cos\alpha+2a\bar\partial^+a),\\
 -\bar\partial^-w
 &=K_0\varepsilon
 (a_1\cos\beta+2a\bar\partial^-a).
\end{split}
\end{align}
Choosing $C_0$ and $K_0$ sufficiently large,
and then decreasing $\nu$, excludes all
angular contacts.
In particular, by $w=O(\nu)$,
\[
 \delta\leq\theta+m+C\nu<D.
\]

\paragraph{The upper bounds for the derivatives.}
The coefficient estimates \eqref{c1} and \eqref{fw-M-rel}
apply with $a_0$ replaced by $a_1$, with errors $O(\nu)$
uniform for $d\le\delta\le D$.

It follows from \eqref{4.11} and \eqref{4.24} that
\begin{align}
 2a(-\bar\partial^+)\delta
 &=F_{+-}-(A_{++}-A_{+-})\bar\partial^+a,
 \label{fw-angle-plus-rel}\\
 2a(-\bar\partial^-)\delta
 &=-F_{-+}-(A_{-+}-A_{--})\bar\partial^-a,
 \label{fw-angle-minus-rel}
\end{align}
and
\begin{align}\label{b4}
 -a\bar\partial^-\log\bar\partial^+a
 ={}&
 \frac{F_{+-}-\cos(2\delta)F_{-+}}
 {\sin(2\delta)}
 +\frac{A_{+-}}{\sin(2\delta)}\bar\partial^+a
 -M_-\bar\partial^-a.
\end{align}

Let
\[
 f=\lambda_0e^{-\varkappa\delta},\qquad
 Q_+=\frac{\bar\partial^+a}
 {\kappa\tan\delta(1+f)}.
\]
Suppose that $Q_+$ reaches one for the first time.
At this point,
\[
 \bar\partial^+a=\kappa\tan\delta(1+f),
 \qquad
 \bar\partial^-a\leq\kappa\tan\delta(1+f).
\]
By \eqref{fw-angle-minus-rel}, \eqref{b4}, \eqref{c1}
and \eqref{fw-M-rel}, the coefficient of $\bar\partial^-a$ in
$-a\bar\partial^-\log Q_+$ is
\[
\begin{aligned}
 &-M_-+\left(\frac1{\sin(2\delta)}
 -\frac{\varkappa f}{2(1+f)}\right)(A_{-+}-A_{--})\\
=&\frac{1+\kappa-\cos(2\delta)-\cos^2(2\delta)}
 {\kappa(1+\cos(2\delta))}+O(\lambda_0+\nu).
\end{aligned}
\]
Put $z=\cos(2\delta)$. Since $1+\kappa-z-z^2$ is concave
and its values at $-1$ and $\kappa$ are $1+\kappa$ and
$1-\kappa^2$, it has a positive lower bound on
$[-1,\kappa+\tau]$ for some $\tau>0$. Choose $d<\theta_s$
so close to $\theta_s$ that $\cos(2d)<\kappa+\tau$.
Since $1+\cos(2D)>0$, the coefficient is strictly positive
for fixed $\varkappa$ and sufficiently small $\lambda_0,\nu$.
Substituting the upper bound for $\bar\partial^-a$ into
the full expression, the contribution containing $\varkappa$
in its leading part is
\[
 \frac{\varkappa f\tan^2\delta}{2(1+f)}
 \left[2(z-\kappa)-(1+2\kappa-z)f\right].
\]
The remaining leading term is $-zf\tan\delta$.
Dropping the nonpositive term quadratic in $f$ gives
\begin{equation}\label{fw-upper-contact-rel}
\begin{aligned}
 -a\bar\partial^-\log Q_+
 \leq{}&
 f\left[
 -\cos(2\delta)\tan\delta
 +\frac{\varkappa}{1+f}\tan^2\delta
 (\cos(2\delta)-\kappa)
 \right]+C(1+\varkappa)\nu.
\end{aligned}
\end{equation}

Choose
\begin{equation}\label{6.14}
 \varkappa>
 2\max_{\pi/4\leq\delta\leq D}
 \frac{-\cos(2\delta)}
 {\tan\delta(\kappa-\cos(2\delta))}.
\end{equation}
Then choose $d<\theta_s$ sufficiently close to
$\theta_s$ and $\lambda_0$ sufficiently small.
The expression in the square brackets of
\eqref{fw-upper-contact-rel} is strictly negative
on $[d,D]$.
Since $f\geq\lambda_0e^{-\varkappa D}>0$,
we obtain
\[
 -a\bar\partial^-\log Q_+<0
\]
for sufficiently small $\nu$, contradicting
the first-contact condition.
The same argument applies to $\bar\partial^-a$.

\paragraph{The lower bound for the half-angle.}
At a first contact with $\delta=d$,
we use \eqref{fw-angle-minus-rel},
\eqref{c1} and the upper derivative bound
to obtain
\begin{equation}\label{fw-lower-angle-contact}
\begin{aligned}
 2a(-\bar\partial^-)\delta
 \geq{}&
 \tan^2d\big[
 2(\cos(2d)-\kappa)-(1+2\kappa-\cos(2d))
 \lambda_0e^{-\varkappa d}
 \big]-C\nu.
\end{aligned}
\end{equation}
Since $\cos(2d)>\kappa$, choosing $\lambda_0$
sufficiently small and then decreasing $\nu$
gives $(-\bar\partial^-)\delta>0$,
which excludes a first contact with $\delta=d$.

\paragraph{The positive lower bounds for the derivatives.}
By \eqref{6.6}, we have on the incoming characteristics
\[
 \bar\partial_{\rm in}a
 \geq\frac{\kappa\sin(2d)}{2(1+\kappa)}.
\]
Moreover, since $1+2\cos(2D)-\kappa>0$,
we may choose $\lambda_0$ sufficiently small
such that
\[
\begin{aligned}
 m_0:=\min_{\delta\in[d,D]}
 \bigg\{
 &\frac{\tan\delta}{1+\cos(2\delta)}
 \big[
 1+2\cos(2\delta)-\kappa
 -(\kappa+\cos^2(2\delta))
 \lambda_0e^{-\varkappa\delta}
 \big]
 \bigg\}>0.
\end{aligned}
\]
Choose
\[
 0<a_*<
 \min\left\{
 \frac{\kappa\sin(2d)}{2(1+\kappa)},
 \frac{m_0}{4C}
 \right\}.
\]
At a first contact with $\bar\partial^+a=a_*$,
we apply \eqref{b4}, \eqref{c1} and
\eqref{fw-M-rel} to obtain
\[
 -a\bar\partial^-\log\bar\partial^+a
 \geq m_0-Ca_*-C\nu
 \geq\frac{m_0}{2}>0,
\]
which contradicts the first-contact condition.
The same argument applies to $\bar\partial^-a$.

Finally, choose the constants in the order
$D,m,\varkappa,d,\lambda_0,a_*,C_0,K_0$
and then take $\nu$ sufficiently small,
where $\theta_s-d<m/4$.
By Lemma~\ref{fw-in}, applied with a derivative margin smaller than $\lambda_0 e^{-\varkappa D}$, the angle bounds and
the prescribed incoming derivative bounds
are initially strict.
The preceding simultaneous first-contact
argument shows that all the bootstrap
inequalities hold throughout the interaction
region.

The upper derivative argument also applies
to any fixed $D<\pi/2$, upon choosing
$\varkappa,d$ and $\lambda_0$ accordingly,
since
\[
 \kappa+1-z-z^2>0
 \qquad\text{for }-1\leq z\leq\kappa.
\]
The proof of the lemma is complete.
\end{proof}

\paragraph{Characteristic labels for the two interactions.}
In each interaction label the incoming plus and minus edges
by their arclengths $s_+,s_-$ from the common point.
Extend $s_+$ constantly along the minus family and $s_-$
constantly along the plus family. Thus $s_-=0$ is the plus
edge and $s_+=0$ the minus edge. Introduce
\[
 \partial_{s_\pm}=-m_\pm\bar\partial^\pm,\qquad
 m_+(s_+,0)=m_-(0,s_-)=1 .
\]
The minus signs correspond to motion towards smaller sound
speed. It follows by \eqref{4.27} that
\begin{align*}
 0=&\left(m_+m_-\frac{\bar\partial^+\beta-\cos(2\delta)\bar\partial^-\alpha}
      {\sin(2\delta)}+\partial_{s_-}m_+\right)\bar\partial^+ \\
   &+\left(m_+m_-\frac{\bar\partial^-\alpha-\cos(2\delta)\bar\partial^+\beta}
       {\sin(2\delta)}-\partial_{s_+}m_-\right)\bar\partial^-.
\end{align*}
Independence of the two directions gives
\begin{equation}\label{net-p}
 \partial_{s_-}\log m_+=-m_-\frac{\bar\partial^+\beta-\cos(2\delta)\bar\partial^-\alpha}
      {\sin(2\delta)},\quad
 \partial_{s_+}\log m_-=m_+\frac{\bar\partial^-\alpha-\cos(2\delta)\bar\partial^+\beta}
       {\sin(2\delta)}.
\end{equation}
In particular, integration preserves positivity of the scales.
The chain rule and the determinant of $(e_\alpha,e_\beta)$ give
\begin{equation}\label{net-speed}
 a_{s_\pm}=-m_\pm \bar\partial^\pm a,\qquad
 \det D_{(s_+,s_-)}\boldsymbol x=-m_+m_-\sin(2\delta).
\end{equation}
These relations concern local charts and require no global
injectivity in the similarity plane.

For a fixed level $s$, truncate each prescribed edge at $a=s$
or at its given endpoint if that comes first. In the resulting
label rectangle retain a point together with its past rectangle
$[0,s_+]\times[0,s_-]$ as long as the solution exists there
with $a\ge s$. We use the positive-layer continuation principle
of Section~\ref{S54} at this step. Specifically, once the
fixed-layer bounds and transversality have been verified, the
solution extends at a limiting point with $a\ge s>0$ within
the prescribed label rectangle. Uniqueness gives agreement
on common past rectangles. The retained set includes its
limiting points and is compact. By \eqref{net-speed} its
minimum sound speed on each past rectangle occurs at the
upper right corner. A free boundary point with $a>s$ could
therefore be passed by continuation and continuity. Hence a
vertical slice starts at the bottom edge and ends either at
the top edge or at $a=s$. Wherever the level is reached,
\[
 \left.\frac{ds_-}{ds_+}\right|_{a=s}
 =-\frac{m_+\bar\partial^+ a}{m_-\bar\partial^- a}<0 .
\]
We use this description separately for the two choices of
incoming edges below.

\begin{lem}[Continuation on the two tails]\label{fw-rest}
The solution in the first interaction region can be
continued through every positive sound-speed level.
Each level curve $a=s$ is a single non-characteristic
arc joining the two incoming characteristics for
$a_2\leq s<a_1$, or the two outgoing characteristics
for $0<s<a_2$. Moreover,
the two outgoing characteristics reach zero sound speed
and have distinct vacuum endpoints if $r$ and subsequently
$\nu$ are sufficiently small.
\end{lem}
\begin{proof}
We first construct the patch in the characteristic labels just defined. Statements about levels at this stage
refer to the parameter patch equipped with its local physical
charts. This distinction is useful since the two angles may
have the same sign and $a_\xi$ need not be positive.

\paragraph{Step 1. Fixed positive layers.}
Use $s_+$ on $k_2$ and $s_-$ on $k_1$, with their full
lengths denoted by $S_+,S_-$. The tangential relations \eqref{eq:dB} and
\eqref{4.26} follow from the planar profiles. At $P$ the data agree and the two tangents are
perpendicular. Lemma~\ref{fw-in} and
$\bar\partial_{\rm in}a=\sin(2\delta)/\zeta'(a)$
give positive incoming lower bounds.
Lemma~\ref{fw-bar} applies on each past rectangle.
Indeed, for an upper or lower derivative contact the
backward segment for $\bar\pa^+a$ ends on $k_2$ and that for
$\bar\pa^-a$ ends on $k_1$. The backward segment for $\alpha$
ends on $k_1$ and that for $\beta$ on $k_2$.
Thus none of the comparisons needs data on an outgoing edge.

Fix $0<s<a_1$. On $a\ge s$ the estimates of that lemma
give $a_*<\bar\partial^\pm a\le C$, bounded positions and velocities,
and positive lower bounds for both cosines and $\sin(2\delta)$.
As in the wedge, these bounds keep the characteristic roots
simple on the fixed layer. Moreover, each coordinate segment
has length at most $Ca_1$ by horizontal projection.
Consequently \eqref{net-p} gives
\[
 e^{-Ca_1/s}\le m_\pm\le e^{Ca_1/s},\qquad
 |\det D_{(s_+,s_-)}\boldsymbol x|
 \ge \underline c\,e^{-2Ca_1/s}.
\]
Here and below, we use $\underline{c}$ to denote a small positive constant.
The continuation argument of Section~\ref{S54} therefore
applies on the rectangle with each incoming edge stopped
at $\max(s,a_2)$. The physical derivative estimates of
Lemmas~\ref{lem6} and~\ref{lem8} hold in its local charts
on a fixed layer, since the inverse frame uses only
$\sin(2\delta)$ and the tangential data are smooth.
For example, at fixed $\xi$, the initial variation of a
plus characteristic labelled by its starting sound speed
on $k_1$ is
\[
 \eta_{k_1}'-\tan\alpha\,\xi_{k_1}'
 =-\frac{\sin(2\delta)}{\cos\alpha\,\bar\partial^- a}.
\]
It evolves by multiplication by the exponential of the
integral of $\partial_\eta\tan\alpha$ with respect to $\xi$
in the local charts. This agrees with the nondegeneracy
of the characteristic labels.

\paragraph{Step 2. The outgoing sides and the far corner.}
For $s<a_2$ the top side $s_-=S_-$ is the outgoing
$\Lambda_+$-characteristic starting at $b$ and the right
side $s_+=S_+$ is the outgoing $\Lambda_-$-characteristic
starting at the other tail. Use only the portions already
constructed. Along either family, \eqref{4.26} gives
\begin{align}\label{6.32}
 \left|\frac{d\boldsymbol w}{da}\right|
 =g_\psi=\frac{G(a)}{\sqrt{1-\varepsilon x_{n_\psi}^2}}
 \le C_w.
\end{align}
The corresponding values of $\boldsymbol w$ are within
$C_wa_2$ of states II and IV, respectively. By \eqref{6.4}
we may choose $r$ and then $\nu$ sufficiently small that
\begin{align}\label{6.33}
 |\boldsymbol w_{\rm II}-\boldsymbol w_{\rm IV}|
 =2\sqrt2L>2C_wa_2 .
\end{align}
If $(S_+,S_-)$ belonged to the closed retained set, its
entire past rectangle would be retained. Its single value
of $\boldsymbol w$ would then belong to both disjoint balls.
This excludes the far corner even if its sound speed were
exactly $s$. The argument concerns one point in label space.
We make no inference here about the physical images of
distinct labels.

\paragraph{Step 3. Connectedness and the terminal points.}
For $a_2\le s<a_1$ both axes end at $s$. The top left
corner already has value $s$, so strict decrease in $s_+$
excludes all other points of the top edge. Each vertical
slice therefore ends at $a=s$. The implicit function theorem
and \eqref{net-speed} give a single graph joining $k_1$ to $k_2$. For $0<s<a_2$
both axes end above $s$. The top side is reached on an
interval $0\le s_+\le t_s<S_+$, since it is reached at
$b$ and the far corner is excluded. At $s_+=t_s$ its
value must be $s$. For $t_s<s_+\le S_+$ the vertical
slice stops strictly below the top, necessarily at $a=s$.
Thus a single decreasing graph joins the outgoing sides.
Its slope is finite and nonzero by \eqref{net-speed}.
In particular both outgoing sides reach every positive
level below $a_2$. By uniqueness the side traces agree
on common portions as $s$ decreases.

By \eqref{6.32} both state traces have limits as $a\downarrow0$,
which remain separated by at least $2\sqrt2L-2C_wa_2$.
Since $h\to1$ and $|\boldsymbol x-\boldsymbol u|\le Ca$,
the endpoints satisfy
\begin{align}\label{c3}
 \boldsymbol x(0)=\boldsymbol u(0)
 =\frac{\boldsymbol w(0)}
 {\sqrt{1+\varepsilon|\boldsymbol w(0)|^2}}.
\end{align}
Along a ray the radial derivative of this map is
$(1+\varepsilon|\boldsymbol w|^2)^{-3/2}>0$.
The map is injective, Lipschitz and preserves rays and
the two sides of each line through the origin. The two
physical endpoints are therefore distinct.
\end{proof}

For subsequent applications, along each sound-speed level, we choose
the tangent direction
\[
 \frac{e_\alpha}{\bar\partial^+a}
 -\frac{e_\beta}{\bar\partial^-a}.
\]
By \eqref{4.26}, we find that
\[
 \frac{\bar\partial^+w_2}{\bar\partial^+a}
 -\frac{\bar\partial^-w_2}{\bar\partial^-a}
 =g_\beta\cos\beta+g_\alpha\cos\alpha>0.
\]
Hence $w_2$ varies strictly monotonically along
each sound-speed level. In particular, each level
can be parametrized by $w_2$.

\subsection{Directions at the outgoing characteristic}\label{S63}

\begin{lem}[Directions near the outgoing characteristic]\label{fw-window}
Set $\beta_0=\theta-2\theta_s>0$. For any prescribed small
$\eta_0>0$ and any fixed $\mathfrak{C}>0$, after decreasing $r$ and then $\nu$,
one has
\[
 |\alpha-\theta|+|\beta-\beta_0|<\eta_0
\]
on the outgoing $\Lambda_+$-characteristic $\widetilde{bd}$ from the end of $k_1$.
The same estimate holds on the retained side of $\widetilde{bd}$ where
\[
 0<a\le a_2,\qquad 0\le w_2|_{\widetilde{bd}}(a)-w_2\le \mathfrak{C}a_2.
\]
Here $w_2|_{\widetilde{bd}}(a)$ is the value of $w_2$ at sound speed $a$ on $\widetilde{bd}$.
\end{lem}
\begin{proof}
We work in the symmetry coordinates of the first interaction.
By the characteristic relations for \(\boldsymbol w\) in \eqref{4.26}, one has
\begin{align}\label{b5}
\begin{split}
\bar\partial^+w_1
&=-g_\beta\sin\beta\,\bar\partial^+a,\qquad
\bar\partial^+w_2
=g_\beta\cos\beta\,\bar\partial^+a,\\
\bar\partial^-w_1
&=g_\alpha\sin\alpha\,\bar\partial^-a,\qquad \ \
\bar\partial^-w_2
=-g_\alpha\cos\alpha\,\bar\partial^-a.
\end{split}
\end{align}

From \eqref{b5} and \eqref{5.30a},
\begin{align}\label{b6}
 \frac{\partial(a,w_2)}{\partial(\xi,\eta)}
 =\frac{\bar\partial^+a\,\bar\partial^-a}{\sin(2\delta)}
 (g_\beta\cos\beta+g_\alpha\cos\alpha)>0.
\end{align}
Combined with the connectedness and monotonicity proved
in Lemma~\ref{fw-rest}, this provides coordinates $(a,w_2)$
throughout the interaction.
The chain rule gives
\begin{align}\label{c2}
 \left.\frac{\partial\boldsymbol x}{\partial w_2}\right|_a
 =\frac{e_\alpha/(\bar\partial^+a)
       -e_\beta/(\bar\partial^-a)}
       {g_\beta\cos\beta+g_\alpha\cos\alpha}.
\end{align}
The first-round lower derivative bound thus yields
$\left|\left.\partial\boldsymbol x/\partial w_2\right|_a\right|\le C$.
Applying the tangent in \eqref{c2} to the angles
and using \eqref{4.11} and the bounds from Lemma~\ref{fw-bar}
gives
\begin{equation}\label{fw-window-diff}
 \left|\left.\frac{\partial\alpha}{\partial w_2}\right|_a\right|
 +\left|\left.\frac{\partial\beta}{\partial w_2}\right|_a\right|
 \le\frac{C}{a}.
\end{equation}
All these constants are independent of $r$ and of sufficiently small
$\nu$.

Choose a fixed $s_0\in(0,1)$, sufficiently small that the incoming
angles on $k_1$ for $a_2\le a\le s_0a_1$ satisfy
$\alpha=\theta$ and $|\beta-\beta_0|<\eta_0/16$.
This follows from \eqref{6.5}, since its right-hand side
has a strict inward sign outside a fixed small interval
about $\theta_s$ until that interval is reached.
Integrating \eqref{fw-window-diff} on $a=s_0a_1$ gives
\[
 |\alpha-\theta|+|\beta-\beta_{k_1}(a)|
 \le\frac{C}{s_0a_1}(w_2|_{k_1}-w_2),
\]
and therefore strict angular margins for
$0\le w_2|_{k_1}-w_2\le c_0a_1$ with $c_0>0$ small.

For $a_2\le a\le s_0a_1$, we consider the difference
$w_2|_{k_1}(a)-w_2$. On $k_1$ the tangential sound-speed derivative
is $\bar\partial^-a$ and $\alpha=\theta$, so that
$(dw_2/da)|_{k_1}=-g_\alpha|_{k_1}\cos\theta$.
It follows that
\begin{align*}
 \frac{\bar\partial^+(w_2|_{k_1}(a)-w_2)}
      {\bar\partial^+a}
 &=-g_\alpha|_{k_1}\cos\theta-g_\beta\cos\beta\le-\underline{c}<0,\\
 \frac{\bar\partial^-(w_2|_{k_1}(a)-w_2)}
      {\bar\partial^-a}
 &=g_\alpha\cos\alpha-g_\alpha|_{k_1}\cos\theta .
\end{align*}
In a small angular rectangle about $(\theta,\beta_0)$, we use
\eqref{4.17}, \eqref{4.18} and \eqref{4.20} to obtain
$|\Omega_{\rm rel}|+|A_{++}|\le C(\eta_0+\nu)$.
Hence
\[
 \left|\frac{\bar\partial^+\alpha}{\bar\partial^+a}\right|
 \le \frac{C(\eta_0+\nu)}{a}.
\]
Drawing a $\Lambda_+$-characteristic backwards towards increasing $a$,
until it meets $k_1$ or the section $a=s_0a_1$, we see that the cost in sound speed is at most
$C(w_2|_{k_1}(a)-w_2)$. Moreover, its difference
$w_2|_{k_1}-w_2$ decreases during this tracing. We then integrate
the above inequality to arrive at
\begin{equation}\label{fw-window-alpha}
 |\alpha-\theta|
 \le\left(\frac{C}{s_0a_1}
            +\frac{C(\eta_0+\nu)}{a}\right)
          (w_2|_{k_1}(a)-w_2).
\end{equation}
Note that this estimate does not use a sound-speed lower bound independent
of $a_2$.

For the other family, use the explicit relativistic coefficient
\[
 g_\alpha=
 \frac{h\sqrt{1-\varepsilon a^2}}
 {\kappa(1+\varepsilon a^2/\gamma)
  \sqrt{1-\varepsilon x_{n_\alpha}^2}} .
\]
At fixed $a$, its dependence on position has derivative bounded by
$C\varepsilon a_1$ on the coarse state range, and its angular
derivative is bounded. The preceding bound on
$\partial\boldsymbol x/\partial w_2$ therefore gives
\[
 |g_\alpha\cos\alpha-g_\alpha|_{k_1}\cos\theta|
 \le C|\alpha-\theta|
       +C\varepsilon a_1(w_2|_{k_1}(a)-w_2).
\]
With \eqref{fw-window-alpha}, we obtain
\begin{equation}\label{fw-window-minus}
 \left|\frac{\bar\partial^-(w_2|_{k_1}(a)-w_2)}
                 {\bar\partial^-a}\right|
 \le\left(\frac{C_1}{a_1}+\frac{\iota}{a}\right)
             (w_2|_{k_1}(a)-w_2),
 \quad \iota=C_3(\eta_0+\nu).
\end{equation}
The constant $C_1$ may depend on $s_0$, whereas $C_3$ depends
only on the fixed coarse estimates. We may first choose $\eta_0$
smaller, if necessary, and then $\nu$ so that $\iota<\iota'<1$
for a fixed $\iota'>0$.

We next show that the angular estimates persist for
\begin{equation}\label{fw-window-width}
 0\le w_2|_{k_1}(a)-w_2
 \le c_0a_1\exp[-C_2(s_0-a/a_1)]
          \left(\frac{a}{s_0a_1}\right)^{\iota'},
 \qquad a_2\le a\le s_0a_1,
\end{equation}
where $C_2>C_1$. The derivative in $a$ of the right-hand side
equals that right-hand side multiplied by $C_2/a_1+\iota'/a$.
At the lateral boundary of \eqref{fw-window-width}, the
derivative of $w_2|_{k_1}-w_2$ along a $\Lambda_-$-characteristic
towards increasing $a$ is strictly less than this derivative,
by \eqref{fw-window-minus}. Along a $\Lambda_+$-characteristic it is
strictly negative. Thus both backward characteristic paths
point towards the retained part of \eqref{fw-window-width}.
In particular the backward $\Lambda_+$ path used in
\eqref{fw-window-alpha} remains in the window up to the initial
section or $k_1$.

For the angular part of the first-contact argument, take the
corrected angles $\widehat\alpha$ and $-\widehat\beta$ of
\eqref{5.12} in the intervals
\[
 \begin{split}
 \theta-\eta_0/8-w
 &<\widehat\alpha<\theta+\eta_0/8+w,\\
 -\beta_0-\eta_0/8-w
 &<-\widehat\beta<-\beta_0+\eta_0/8+w,
 \end{split}
\]
where $w$ is exactly the moving correction in
Lemma~\ref{fw-bar}. The upper endpoint of either interval plus the lower
endpoint of the other equals $2\theta_s$. To justify the
simultaneous comparison, first fix $c_0$ small enough to
give strict initial margins and exclude the opposite incident
edge as explained below. On a proposed first contact level,
the backward plus path stays in the window because its
difference decreases while the width increases with $a$.
Thus \eqref{fw-window-alpha} holds up to this level without
assuming invariance for the minus path. It now implies
\eqref{fw-window-minus}, so the backward minus path also
points strictly inside at the lateral boundary.
Hence the contact estimate \eqref{6.24} and the barrier
derivatives \eqref{6.27} apply exactly as in
Lemma~\ref{fw-bar}, enlarging $K_0$ if necessary.
They exclude angular contact.
Taking $\nu$ sufficiently small makes $w$ and the
angle corrections less than $\eta_0/32$, yielding
$|\alpha-\theta|+|\beta-\beta_0|<\eta_0$.

The initial margin follows by taking $c_0$ sufficiently small in the estimate on $a=s_0a_1$.
On the opposite incident edge the difference $w_2|_{k_1}-w_2$
is bounded below by $\underline{c}(a_1-a)$, by integration of the signed
state relations from $P$ and reflection. This edge remains
outside \eqref{fw-window-width}. Thus we apply the contradiction argument to obtain that
\eqref{fw-window-width} and the desired angular
bounds hold down to $a=a_2$ simultaneously.

For the case $0<a\le a_2$, we replace the boundary value of $w_2$ by
$w_2|_{\widetilde{bd}}(a)$. The signed state relations on $\widetilde{bd}$ and in the
first interaction give
\[
 \left|\frac{\bar\partial^\pm(w_2|_{\widetilde{bd}}(a)-w_2)}
                   {\bar\partial^\pm a}\right|\le C.
\]
Consider now the part of the retained interaction satisfying
\[
 \begin{split}
 0\le w_2|_{\widetilde{bd}}(a)-w_2\le{}&
 c_0a_1\exp[-C_2(s_0-r)](r/s_0)^{\iota'}\\
 &-C_4(a_2-a),
 \end{split}
\]
where $C_4>C$. At $a=a_2$ this agrees with
\eqref{fw-window-width}, since $\widetilde{bd}$ starts at the end of $k_1$.
The derivative of its right-hand side is $C_4>C$, so neither backward characteristic can cross the lateral boundary of the region under consideration as \(a\) increases. Starting from \(\widetilde{bd}\), the backward $\Lambda_+$-characteristic follows \(\widetilde{bd}\), while the backward $\Lambda_-$-characteristic enters the first interaction region. Thus no additional boundary data are needed on \(\widetilde{bd}\). Moreover, the values of \(w_2\) at the ends of \(k_1\) and \(k_2\) differ by at least \(\underline{c}(a_1-a_2)\), whereas the variation of \(w_2\) along either outgoing characteristic is at most \(Ca_2\). For sufficiently small \(r\), the other outgoing characteristic therefore lies outside the region under consideration. Repeating the preceding first-contact argument for the angles yields the desired estimates throughout this region.

Finally, note by $\iota'<1$ that
\[
 \frac{c_0a_1\exp[-C_2(s_0-r)](r/s_0)^{\iota'}
                 -C_4a_2}{a_2}
 =c_0\exp[-C_2(s_0-r)]s_0^{-\iota'}r^{\iota'-1}-C_4
 \longrightarrow+\infty
\]
as $r\downarrow0$. In particular, for
any fixed $\mathfrak{C}$, the region contains the asserted part
$0\le w_2|_{\widetilde{bd}}(a)-w_2\le \mathfrak{C}a_2$ for all $0<a\le a_2$.
All the constants in the widths can be fixed before choosing
$r$ and then taking $\nu$ sufficiently small. This completes
the proof.
\end{proof}

\subsection{The simple waves between the two interactions}\label{S64}

In physical coordinates, the inclination angle
$\beta$ of the $\Lambda_-$-characteristics along
$\widetilde{bd}$ is within $\eta_0$ of
\[
 \beta_* =\frac\pi2-2\theta_s.
\]
For a fixed state on $\widetilde{bd}$, let $\Lambda(a,\vartheta)$ denote the characteristic speed satisfying
\[
\Lambda(a,\vartheta)
-\boldsymbol u\cdot n_\vartheta
=
\frac a\Gamma
\sqrt{\frac{1-\varepsilon\Lambda^2(a,\vartheta)}
{1-\varepsilon a^2}}.
\]
Write $\boldsymbol x_b(a)$ for the position on $\widetilde{bd}$ and $\beta=\beta_b(a)$. Denote by $\boldsymbol x_{\rm son}(a)$ the sonic point of the corresponding constant-state characteristic lines.

\begin{lem}[The sonic point and the simple wave]\label{fw-ray}
On the segment
\[
 \boldsymbol x=\boldsymbol x_{\rm son}(a)+l e_\beta,
 \qquad 0\le l\le l_b(a)
\]
joining the sonic point to $\boldsymbol x_b(a)$, one has
\[
 \underline{c}a\le l_b(a)\le Ca,
 \qquad 0<j_0\le J:=n_\beta\cdot\boldsymbol x_a\le j_1
\]
for some constants $\underline{c}, C, j_0, j_1$.
Moreover, the half-angle $\delta$ decreases strictly as $l$ increases.
\end{lem}
\begin{proof}
For a fixed state and a fixed normal $n_\vartheta$, the corresponding characteristic line in the similarity plane is
\begin{align}\label{6.43}
 \boldsymbol x\cdot n_\vartheta=\Lambda(a,\vartheta).
\end{align}
The envelope of this one-parameter family is obtained by differentiating with respect to $\vartheta$. Since $n_\vartheta'=-e_\vartheta$, the envelope conditions are
\[
 \boldsymbol x_{\rm son}\cdot n_\beta=\Lambda(a,\beta),
 \qquad
 \boldsymbol x_{\rm son}\cdot e_\beta=-\Lambda_\vartheta(a,\beta).
\]
Therefore
\begin{align}\label{6.44}
 \boldsymbol x_{\rm son}
 =\Lambda(a,\beta)n_\beta
  -\Lambda_\vartheta(a,\beta)e_\beta.
\end{align}
To verify that this envelope point is sonic, freeze the state and
put $Q=a^2(I-\varepsilon\boldsymbol x\boldsymbol x^{\mathsf T})
-K\boldsymbol U\boldsymbol U^{\mathsf T}$. The characteristic
line equation gives $n_\beta^{\mathsf T}Qn_\beta=0$.
At the envelope the function $\boldsymbol x\cdot n_\vartheta$
and the support distance $\Lambda(a,\vartheta)$ have the same
value and first derivative at $\vartheta=\beta$.
Substitution into the quadratic characteristic equation thus
gives $\partial_\vartheta(n_\vartheta^{\mathsf T}Qn_\vartheta)
|_{\vartheta=\beta}=0$ with $\boldsymbol x$ fixed.
Hence $e_\beta^{\mathsf T}Qn_\beta=0$, so $Qn_\beta=0$ and
$\det Q=-a^2\triangle=0$.

Differentiating \eqref{6.44} along the state trace and taking
the scalar product with $n_\beta$, the two terms containing
$\beta'(a)$ cancel. Hence
\begin{align}\label{6.45}
 J_s:=n_\beta\cdot\boldsymbol x_{\rm son}'(a)
 =\left.\frac{\partial\Lambda}{\partial a}\right|_{\vartheta=\beta}.
\end{align}

We calculate $J_s$ by differentiating the speed relation. At $\vartheta=\beta$, it reads
\begin{align}\label{6.46}
 \Lambda h\Gamma-\boldsymbol w\cdot n_\beta
 =ah\sqrt{\frac{1-\varepsilon\Lambda^2}{1-\varepsilon a^2}}.
\end{align}
Due to $\boldsymbol w'(a)=g_\beta n_\beta$,
we have
\[
 \left.
 \frac{\partial}{\partial a}
 (\boldsymbol w(a)\cdot n_\vartheta)
 \right|_{\vartheta=\beta(a)}
 =
 \boldsymbol w'(a)\cdot n_\beta
 =g_\beta.
\]
Set
\[
 S(a,\vartheta)=
 \sqrt{\frac{1-\varepsilon\Lambda^2(a,\vartheta)}
 {1-\varepsilon a^2}}.
\]
Differentiating at fixed $\vartheta$ and then
setting $\vartheta=\beta(a)$ yields
\[
 \frac{\partial_a S}{S}
 =-\frac{\varepsilon\Lambda J_s}
 {1-\varepsilon\Lambda^2}
 +\frac{\varepsilon a}{1-\varepsilon a^2}.
\]
Similarly, differentiating the speed relation gives
\begin{align}\label{6.47}
 \left(h\Gamma+
 \frac{\varepsilon ah\Lambda}{1-\varepsilon\Lambda^2}S\right)J_s
 ={}&g_\beta-\Lambda(h\Gamma)' +\left(h+ah'+\frac{\varepsilon a^2h}{1-\varepsilon a^2}\right)S.
\end{align}
On the bounded state range, $g_\beta=1/\kappa+O(\nu)$, $h\Gamma=1+O(\nu)$, $(h\Gamma)'=O(\varepsilon a_1)$, and $S=1+O(\nu)$. It follows that
\begin{align}\label{6.48}
 J_s=1+\frac1\kappa+O(\nu).
\end{align}
At the other endpoint, differentiation of $\boldsymbol x_b(a)$ along the outgoing characteristic gives
\begin{align}\label{6.49}
 \boldsymbol x_b'(a)=\frac{e_{\alpha_b}}{\bar\partial^+a},
 \qquad
 J_b:=n_\beta\cdot\boldsymbol x_b'(a)
 =\frac{\sin(2\delta_b)}{\bar\partial^+a}.
\end{align}
From Lemma~\ref{fw-bar}, we can bound $J_b$ above and below by positive constants. Since
\[
 J=n_\beta\cdot\partial_a(\boldsymbol x_{\rm son}+le_\beta)
 =J_s+l\beta'(a),
\]
we know that $J$ is affine in $l$. Its values at $l=0$ and $l=l_b$ are $J_s$ and $J_b$, respectively. Thus $J$ has uniform positive upper and lower bounds throughout the segment.

We next determine the length and the variation of the half-angle. Define
\begin{align}\label{6.50}
 q(a,\vartheta)
 =\frac{\Lambda(a,\vartheta)-\boldsymbol u\cdot n_\vartheta}{a}
 =\Gamma^{-1}\sqrt{\frac{1-\varepsilon\Lambda(a,\vartheta)^2}
 {1-\varepsilon a^2}}.
\end{align}
The speed relation and $\boldsymbol w=h\Gamma\boldsymbol u$ imply the implicit equation
\begin{align}\label{6.51}
 \Gamma q
 =\sqrt{\frac{1-\varepsilon(\boldsymbol u\cdot n_\vartheta+aq)^2}
 {1-\varepsilon a^2}}.
\end{align}
In the present region, $|\boldsymbol u|+a+|\Lambda|\le Ca_1$. At $\varepsilon=0$, the positive root of \eqref{6.51} is $q=1$, and the derivative of the equation with respect to $q$ at that root is nonzero. Implicit differentiation once and twice with respect to $\vartheta$ therefore gives
\begin{align}\label{6.52}
 \|q-1\|_{C^2_\vartheta}\le C\nu.
\end{align}

The other acoustic normal is $n_{\beta-z}$, where
\[
 z=\pi-2\delta.
\]
Substitute $\boldsymbol x=\boldsymbol x_{\rm son}+le_\beta$ into its line equation \eqref{6.43}. Using \eqref{6.44} and \eqref{6.50}, we obtain
\begin{align}\label{6.53}
 \frac la
 =\frac{q(a,\beta-z)-q(a,\beta)\cos z
             +q_\vartheta(a,\beta)\sin z}{\sin z}.
\end{align}
To derive the integral form, denote the numerator by $F(z)$. Direct differentiation gives
\[
 F(0)=F'(0)=0,
 \qquad
 F''(z)+F(z)=(q+q_{\vartheta\vartheta})(a,\beta-z).
\]
Solving this scalar inhomogeneous equation with zero Cauchy data at $z=0$ yields
\begin{align}\label{6.54}
 \frac la
 =\frac1{\sin z}\int_0^z
 (q+q_{\vartheta\vartheta})(a,\beta-y)\sin(z-y)\,dy.
\end{align}
Differentiating with respect to $z$ gives
\begin{align}\label{6.55}
 \frac{d}{dz}\left(\frac la\right)
 =\frac1{\sin^2z}\int_0^z
 (q+q_{\vartheta\vartheta})(a,\beta-y)\sin y\,dy>0
\end{align}
for $0<z<\pi$, because $q+q_{\vartheta\vartheta}=1+O(\nu)>0$. Also, by \eqref{6.52},
\begin{align}\label{6.56}
 \frac la=(1+O(\nu))\tan\frac z2.
\end{align}
At the outgoing endpoint, $z=\pi-2\delta_b$, so
\[
 l_b=(1+O(\nu))a\cot\delta_b.
\]
The lower and upper bounds for $\delta_b$ imply $\underline{c}a\le l_b\le Ca$. Finally, $l/a$ is strictly increasing in $z$, while $\delta=(\pi-z)/2$; hence $\delta$ decreases strictly as $l$ increases.

Finally, we verify that the constructed strip is a
simple-wave solution of the relativistic Euler equations.
Since $\boldsymbol x_l=e_\beta$ and $n_\beta\cdot\boldsymbol x_a=J>0$,
we have $\nabla a=n_\beta/J$. On the other hand,
along the outgoing characteristic,
$d\boldsymbol w/da=g_\beta n_\beta$.
Therefore,
\[
 D\boldsymbol w=\frac{g_\beta}{J}
 n_\beta n_\beta^{\mathsf T},
\]
which immediately gives $w_{1\eta}=w_{2\xi}$.
Substituting this expression into the first equation
of \eqref{2.9}, its left-hand side becomes
\[
 \frac{g_\beta}{J}
 \left[a^2(1-\varepsilon x_{n_\beta}^2)
       -KU_{n_\beta}^2\right]=0,
\]
where we have used the characteristic relation
\eqref{4.7}.
Moreover, since $\boldsymbol x-\boldsymbol x_b(a)$
is parallel to $e_\beta$ and
$d\boldsymbol w/da$ is parallel to $n_\beta$, we have
\[
 \frac{d(h\Gamma)}{da}
 =\varepsilon\boldsymbol x_b(a)\cdot
       \frac{d\boldsymbol w}{da}
 =\varepsilon\boldsymbol x\cdot
       \frac{d\boldsymbol w}{da}.
\]
Thus the pseudo-Bernoulli relation \eqref{eq:dB}
also holds. Consequently, the constructed strip
satisfies the relativistic Euler equations, with
the state variables remaining constant along each
straight $\Lambda_-$-characteristic. The proof of the lemma is complete.
\end{proof}

\begin{lem}[Intersection, transverse edge and transfer]\label{fw-hd}
The simple-wave ray from $b$ meets the axis $\xi+\eta=0$ at a unique point $h$ before sonic tangency. The transverse characteristic $\widetilde{hd}$ remains in the simple-wave strip and satisfies
\[
 \mu a<l_{\widetilde{hd}}(a)<l_b(a) \qquad (0<a\le a_2)
\]
for some fixed $\mu>0$. Its terminal point is $d$, and
\begin{align}\label{6.58}
 \frac{\bar\partial^+a}{\kappa\tan\delta}\bigg|_{\widetilde{hd}}
 \le\max\left\{
 1+\lambda_0e^{-\varkappa d_1},
 \frac{1+\cos(2d_1)}{1+\kappa}+C\nu
 \right\},
\end{align}
where $d_1$ denotes the constant $d$ of Lemma~\ref{fw-bar} for the first interaction.
\end{lem}
\begin{proof}
Choose $d_*$ with $\theta_s<d_*<\pi/8$. By the last assertion of Lemma~\ref{fw-in}, if $r$ is sufficiently small then the half-angle at the tail point $b$ satisfies $\delta_b\le d_*$. In the original physical coordinates, the two
acoustic normals at $b$ are
\[
 n_1=(1,0),
 \qquad n_2=(-\cos(2\delta_b),\sin(2\delta_b)).
\]
The corresponding support distances from the state-II velocity are $a_2(1+O(\nu))$. Solving the two line equations gives
\begin{align}\label{6.59}
 b=\boldsymbol u_{\rm II}
   +a_2(1,\cot\delta_b)+O(\nu a_2).
\end{align}
The sonic-point formula \eqref{6.44}, together with $q=1+O(\nu)$ and $q_\vartheta=O(\nu)$, gives
\begin{align}\label{6.60}
 \boldsymbol x_{\rm son}
 =\boldsymbol u_{\rm II}
  +a_2(-\cos(2\delta_b),\sin(2\delta_b))
  +O(\nu a_2).
\end{align}
Since the two components of $\boldsymbol u_{\rm II}$ sum to zero, we have
\[
 b_1+b_2=a_2(1+\cot\delta_b)+O(\nu a_2)>\underline{c}a_2,
\]
whereas
\[
 (x_{\rm son})_1+(x_{\rm son})_2
 =a_2(\sin(2\delta_b)-\cos(2\delta_b))+O(\nu a_2)<-\underline{c}a_2.
\]
The last inequality follows from $\delta_b\le d_*<\pi/8$. The ray segment from $\boldsymbol x_{\rm son}$ to $b$ therefore crosses $\xi+\eta=0$. Its direction is $e_\beta$, and $\cos\beta+\sin\beta$ is bounded below by a positive constant in the physical coordinate frame. Thus the crossing is unique. Denote it by $h$. If $l_h$ is its coordinate on the ray, then
\[
 l_h=-\frac{(x_{\rm son})_1+(x_{\rm son})_2}{\cos\beta+\sin\beta}\ge \underline{c}a_2,
 \qquad
 l_b-l_h\ge \underline{c}a_2
\]
after decreasing $\nu$; in particular, $h$ is strictly between the sonic point and $b$. The reflected construction has the same properties; the two reflected rays are transverse because their direction determinant is bounded below by a positive multiple of $\cos(4d_*)$.

Along a transverse $\Lambda_+$-characteristic
in the coordinates $(a,l)$, differentiation of
$\boldsymbol x=\boldsymbol x_{\rm son}+le_\beta$ gives
$n_\beta\cdot d\boldsymbol x/da=J$ and
$e_\beta\cdot d\boldsymbol x/da=J\cot(2\delta)$.
Hence
\begin{align}\label{6.61}
 l'=J\cot(2\delta)-e_\beta\cdot\boldsymbol x_{\rm son}'(a).
\end{align}
By \eqref{4.11}, \eqref{4.12a} and
Lemma~\ref{fw-bar}, we have
$|\boldsymbol u'|+|a\beta'|\leq C$.
Combining \eqref{6.44} and \eqref{6.50}, we obtain
\[
 \boldsymbol x_{\rm son}
 =\boldsymbol u+a(qn_\beta-q_\vartheta e_\beta).
\]
For the derivatives along the trace at fixed $\vartheta$,
write \eqref{6.51} in the variables
$\sqrt{\varepsilon}\boldsymbol u,\sqrt{\varepsilon}a,q,\vartheta$.
The derivative of the residual with respect to $q$ stays
bounded away from zero. Its positive root and its first
angular derivative have bounded first derivatives in the
two scaled state variables. Consequently,
\[
 |q_a|+|q_{a\vartheta}|
 \le C\sqrt{\varepsilon}(1+|\boldsymbol u'|).
\]
After setting $\vartheta=\beta(a)$, the additional terms
are $q_\vartheta\beta'$ and $q_{\vartheta\vartheta}\beta'$.
Differentiating the sonic position and using \eqref{6.52}
therefore gives
\begin{align}\label{6.62}
 |\boldsymbol x_{\rm son}'|
 \leq C(1+|\boldsymbol u'|+|a\beta'|)
 \leq C.
\end{align}

Choose $\mu>0$ smaller than the fixed lower bound for $l_h/a_2$ just obtained. At the initial section $a=a_2$, the transverse characteristic starts at $h$, so $l_{\widetilde{hd}}(a_2)=l_h>\mu a_2$. At $l=\mu a$, formula \eqref{6.54} gives $z\asymp\mu$, and hence
\[
 \cot(2\delta)=-\cot z\le-\frac{\underline{c}}{\mu}.
\]
Using $J\ge j_0$ and \eqref{6.62}, we obtain
\begin{align}\label{6.63}
 l'-\mu\le-\frac{\underline{c}j_0}{\mu}+C-\mu<0
\end{align}
if $\mu$ is sufficiently small. The integration direction toward vacuum is decreasing $a$. Thus the vector field at the boundary $l=\mu a$ points into the region $l>\mu a$ in that direction. A first-contact argument gives $l_{\widetilde{hd}}>\mu a$.

The other boundary of the strip is $l=l_b(a)$. It is the other characteristic boundary in the same simple-wave coordinate chart and satisfies the same scalar characteristic equation \eqref{6.61}. At $a=a_2$, the initial values are $l_{\widetilde{hd}}(a_2)=l_h<l_b(a_2)$. If the two curves met at a later positive level, uniqueness for \eqref{6.61} on that positive layer would force them to coincide backward, contradicting these distinct initial values. Hence $l_{\widetilde{hd}}<l_b$. Since $0<l_b-l_{\widetilde{hd}}\le l_b\le Ca$, their separation tends to zero as $a\downarrow0$. The terminal point of $\widetilde{hd}$ is therefore the same vacuum endpoint $d$ as the corresponding simple-wave boundary.

For the transfer estimate, the identity $\nabla a=n_\beta/J$
from Lemma~\ref{fw-ray} gives $\bar\partial^+a=\sin(2\delta)/J$,
so
\begin{align}\label{6.64}
 \frac{\bar\partial^+a}{\kappa\tan\delta}
 =\frac{1+\cos(2\delta)}{\kappa J}.
\end{align}
Since $J\ge\min\{J_s,J_b\}$ and $\delta\ge\delta_b\ge d_1$, we have
\[
 \frac{1+\cos(2\delta)}{\kappa J}
 \le\max\left\{
 \frac{1+\cos(2d_1)}{\kappa J_s},
 \frac{1+\cos(2\delta_b)}{\kappa J_b}
 \right\}.
\]
By \eqref{6.48}, the first term is at most
$(1+\cos(2d_1))/(1+\kappa)+C\nu$; by \eqref{6.49}
and Lemma~\ref{fw-bar}, the second is at most
$1+\lambda_0e^{-\varkappa d_1}$. This proves \eqref{6.58}.
\end{proof}

\begin{lem}[Physical sides of the simple waves]\label{fw-simple}
The strip $l_{\widetilde{hd}}\le l\le l_b$ is injectively mapped into the similarity plane for $a>0$. Its interior and its reflection lie on opposite sides of the axis $\xi+\eta=0$.
\end{lem}
\begin{proof}
Since $l\ge\mu a$ by Lemma \ref{fw-hd}, we apply \eqref{6.56} to obtain that $z$ is bounded below by a positive constant $z_0$. Hence
\[
 2\delta=\pi-z\le\pi-z_0.
\]
We can choose $\eta_0<z_0/4$ in Lemma~\ref{fw-window} such that the angles $\alpha$ and $\beta$ are within the interval $(\beta_*-\eta_0, \beta_*+\eta_0+\pi-z_0)$, with a length strictly less than $\pi$. Choose a unit vector $e$ along the middle of this interval, that is
$$
e=\left(\cos\left(\beta_*+\dfrac{\pi-z_0}{2}\right), \sin\left(\beta_*+\dfrac{\pi-z_0}{2}\right)\right).
$$
Then
\begin{align}\label{6.65}
 e\cdot e_\alpha\ge \sin\fr{z_0}{4}>0,
 \qquad e\cdot e_\beta\ge \sin\fr{z_0}{4}>0.
\end{align}
Since both boundary curves $\widetilde{bd}$ and $\widetilde{hd}$ are $\Lambda_+$-characteristics, they have tangent parallel to $e_\alpha$. Moreover, one has
\[
\begin{aligned}
\frac{d}{da}(e\cdot\boldsymbol x_b)
&=\frac{e\cdot e_{\alpha_b}}
{\bar\partial^+a|_{\widetilde{bd}}}>0,\qquad
\frac{d}{da}(e\cdot\boldsymbol x_{\widetilde{hd}})
=\frac{e\cdot e_{\alpha_{\widetilde{hd}}}}
{\bar\partial^+a|_{\widetilde{hd}}}>0.
\end{aligned}
\]
Thus along either boundary their $e$-projections vary strictly monotonically with $a$.
Since both boundary projections are strictly increasing
in $a$, for each fixed value of $e\cdot\boldsymbol x$,
the admissible values of $a$ form an interval.
Along this interval,
\begin{align}\label{6.66}
 \frac{d}{da}(e^\perp\cdot\boldsymbol x)
 =\frac{J}{e\cdot e_\beta}>0,
\end{align}
where $e^\perp$ is the counterclockwise unit normal to $e$.
Hence the simple-wave parametrization is injective.

We now determine the side of the symmetry axis occupied by the strip. In the physical coordinate frame, the direction window gives
\[
 \frac\pi4<\beta<\frac\pi2,
\]
with fixed margins. Along the outgoing edge,
\[
 \frac{d\boldsymbol w}{da}=g_\beta n_\beta,
 \qquad
 n_\beta=(-\sin\beta,\cos\beta).
\]
The state at the tail of state II has $w_1+w_2=0$. Integrating from $a=a_2$ to $a=0$ yields
\begin{align}\label{6.67}
 (w_1+w_2)(d)
 =-\int_0^{a_2}g_\beta(\cos\beta-\sin\beta)\,da
 \ge \underline{c}a_2>0.
\end{align}
Since $\boldsymbol x-\boldsymbol u=O(a)$ and the vacuum trace satisfies $\boldsymbol x=\boldsymbol u$, the endpoint $d$ lies on the positive side of $\xi+\eta=0$.

On $\widetilde{hd}$, set $\tau=\log(a_2/a)$. Its tangent is $e_\alpha$, so
\begin{align}\label{6.68}
 \frac{d}{d\tau}(\xi+\eta)
 =-\frac{a(\cos\alpha+\sin\alpha)}{\bar\partial^+a},
 \qquad
 \frac{d\alpha}{d\tau}=-A_{++}.
\end{align}
At point $h$, symmetry gives $\alpha(h)=3\pi/2-\beta(h)$, and therefore $\cos\alpha(h)+\sin\alpha(h)<0$. The first quantity in \eqref{6.68} is initially positive. The only angle in the relevant interval at which its sign can change is $\alpha=3\pi/4$. At that angle,
\[
 2\delta=\alpha-\beta
 =\frac\pi4+2\theta_s+O(\eta_0)>2\theta_s,
\]
which implies that $\Omega_{\rm rel}<0$. Moreover, by $H_\alpha/U_{n_\alpha}<0$, we have $A_{++}>0$ and hence $d\alpha/d\tau<0$. The angle can cross $3\pi/4$ only in the decreasing direction. It follows that $\xi+\eta$ either increases
throughout $\widetilde{hd}$ or first increases
and then decreases.
Its value is zero at point $h$ and strictly positive at point $d$ by \eqref{6.67}. Thus it is positive on the open edge. Finally,
\[
 \partial_l(\xi+\eta)=\cos\beta+\sin\beta>0
\]
throughout the strip. Therefore its interior is contained in $\xi+\eta>0$.
\end{proof}

\subsection{The second interaction}\label{S65}

\begin{lem}\label{fw-second}
In the region between $\widetilde{hd}$ and its reflected characteristic $\widetilde{he}$, the Goursat solution continues through every positive sound-speed level. Each such level is a single arc connecting the two incoming edges and is non-characteristic.
\end{lem}
\begin{proof}
Use the axis of state II (physical direction $3\pi/4$)
as the positive horizontal axis and set
\begin{align}\label{6.69}
 B=\frac\pi4+2\theta_s<\frac\pi2.
\end{align}
Choose $m>0$ with $B+4m<\pi/2$ and $\eta_0<m/4$.
By Lemma~\ref{fw-window} and constancy of the ray direction across each simple-wave segment, $|\beta+B|<\eta_0$
on $\widetilde{hd}$, and $\alpha=-\beta$ at $h$.
At a first upward contact of $\alpha$ with $B+m$,
$2\delta\ge2B+m-\eta_0>2\theta_s$ with a fixed margin.
Then \eqref{c1} gives $A_{++}>0$ and
$d\alpha/d\log(a_2/a)=-A_{++}<0$, a contradiction.
As $\delta\ge\delta_b\ge d_1$ on the simple-wave segment,
$\alpha\ge-B-\eta_0+2d_1$. Refine $d_1$ close enough to
$\theta_s$ and use symmetry to obtain on both incoming edges
\begin{align}\label{6.70}
 2\theta_s-B-2m<\alpha,-\beta<B+2m.
\end{align}
The traces agree at $h$ and satisfy the tangential
relations verified below. Their directions are transverse
by Lemma~\ref{fw-hd}. Consequently the local construction
of Section~\ref{S54} applies.

Choose $B+3m<D_2<\pi/2$ and, as in
Lemma~\ref{fw-bar}, fix $\varkappa_2$ by \eqref{6.14}
with $D_2$ in place of $D$, then $d_2<\theta_s$ close
to $\theta_s$ and $\lambda_2>0$ sufficiently small.
With $m_2=\lambda_2e^{-\varkappa_2D_2}$, refine the first-round
constants so that
\begin{align}\label{6.71}
 d_1>d_2,\qquad
 \frac{\cos(2d_1)-\kappa}{1+\kappa}<\frac{m_2}{4},
 \qquad \lambda_0e^{-\varkappa d_1}<\frac{m_2}{4}.
\end{align}
The transfer estimate \eqref{6.58} then gives
\begin{align}\label{6.72}
 \frac{\bar\partial^+a}{\kappa\tan\delta}
 \bigg|_{\widetilde{hd}}<1+\frac{m_2}{2}
\end{align}
for small $\nu$, and similarly for $\bar\partial^-a$ on
$\widetilde{he}$. Only these tangential derivatives are
prescribed; the exterior zero transverse derivatives
are not boundary data on the interaction side.

Repeat the simultaneous first-contact argument of
Lemma~\ref{fw-bar} with $d_2,D_2,\varkappa_2,\lambda_2$
and the corrected-angle interval
\begin{align}\label{6.73}
 (2\theta_s-B-2m-w,\ B+2m+w)
\end{align}
for $\widehat\alpha$ and $-\widehat\beta$, where $w$ is
given by \eqref{6.26} with $h$ in place of $P$.
On the initial patch satisfying the proposed strict angle
and derivative bounds and $\varepsilon|\boldsymbol x|^2<1$,
the rapidity estimate
\eqref{b3} from $h$ and \eqref{4.7a} give
$|\boldsymbol u|\le Ca_1$, $|\boldsymbol x-\boldsymbol u|\le Ca$
and $\varepsilon|\boldsymbol x|^2\le C\nu<1/2$.
Choose $C_0$ large, as in Lemma~\ref{fw-bar}, so that
$0<w=O(\nu)$ for fixed $K_0$, and the interval
gives positive lower bounds for both cosines.
Its endpoints sum to $2\theta_s$, so \eqref{6.24}
and \eqref{6.27} exclude angular contacts and yield
$\delta<D_2$. By \eqref{6.72}, the upper derivative
comparison \eqref{fw-upper-contact-rel} starts strictly
below the barrier; the lower half-angle comparison
\eqref{fw-lower-angle-contact}, with the second-round
constants, excludes contact at $d_2$.
Positivity of the derivatives follows from \eqref{4.24}
as in Lemma~\ref{lem2}. Consequently,
\begin{align}\label{6.74}
 d_2<\delta<D_2,\qquad
 0<\bar\partial^\pm a<\kappa\tan\delta
 (1+\lambda_2e^{-\varkappa_2\delta}),
\end{align}
and $\sin(2\delta),\cos\alpha,\cos\beta$ have positive
lower bounds independent of the sound-speed cutoff.

We now verify the positive-layer estimates in the labels
defined before Lemma~\ref{fw-rest}. In the second frame use $s_+$ on
$\widetilde{hd}$ and $s_-$ on $\widetilde{he}$.
The arclength directions away from $h$ are $-e_\alpha$
and $-e_\beta$. In particular on $\widetilde{hd}$,
\[
 \frac{d\boldsymbol x}{ds_+}=-e_\alpha,\quad
 \frac{da}{ds_+}=-\frac{\sin(2\delta)}J,\quad
 \frac{d\boldsymbol w}{ds_+}=g_\beta n_\beta\frac{da}{ds_+},
 \quad
 \frac{d(h\Gamma)}{ds_+}
 =\varepsilon\boldsymbol x\cdot\frac{d\boldsymbol w}{ds_+}.
\]
These are the required incoming relations. Reflection gives
the minus relations on $\widetilde{he}$. At $h$ both state
traces are state II, which is invariant under this reflection.
In particular, equality of the two full gradients of the
exterior simple waves at $h$ is not required.

Fix $0<s<a_2$. On the two truncated incoming edges,
Lemma~\ref{fw-ray}, the angular separation on the retained
strip and \eqref{6.64} give
\[
 0<\underline{c}\le {\bar\pa^\pm a}_{\rm in}=\frac{\sin(2\delta)}{J}\le C,
\]
where $J$ is taken on the corresponding strip.
To see the required smoothness, $\beta_b$ and the state
on $\widetilde{bd}$ are smooth for $s\le a\le a_2$ by
the first construction. The implicit equation \eqref{6.51}
has a nonzero derivative in $q$, and \eqref{6.55} has a
strictly positive right-hand side. Here $z$ stays in a
compact subinterval of $(0,\pi)$ by $l\ge\mu a$ and
$\delta\ge d_1$. Thus \eqref{6.53} determines $\delta$
smoothly in the strip and \eqref{6.61} is a regular
ordinary differential equation on the truncated edge.
For example, along this edge
\[
 J'=J_s'+l'\beta_b'+l\beta_b'',\qquad
 \bar\partial^+\bar\partial^+a
 =\frac{\sin(2\delta)}J
 \left(\frac{2\cos(2\delta)\delta'}J
       -\frac{\sin(2\delta)J'}{J^2}\right).
\]
Here $J_s$ denotes the value at the sonic point, and primes
denote total derivatives with respect to $a$.
The right-hand sides are bounded on this fixed interval.
Reflection supplies the other tangential estimate.

The comparison just proved holds on every past rectangle.
Because the two cosines stay positive, each characteristic
segment in it has length at most $Ca_1$. The factors in
\eqref{4.24} give
\begin{align}\label{6.75}
 |\bar\partial^\mp\log\bar\partial^\pm a|\le \fr{C}{s}
 \qquad (a\ge s).
\end{align}
Starting at the appropriate incoming edge and integrating
on the opposite family now yields
\[
 \bar\partial^\pm a\ge \underline{c}\exp(-Ca_1/s),\qquad
 \exp(-Ca_1/s)\le m_\pm\le\exp(Ca_1/s).
\]
For the scales we have used \eqref{net-p} and the fact that
the coefficients of $\bar\pa^+$ in \eqref{4.27} are bounded by $C/s$.
Thus \eqref{net-speed} is available
with $-a_{s_\pm}=m_\pm \bar\partial^\pm a$ bounded away from zero
for this fixed $s$. No lower bound on $\bar\partial^\pm a$ independent
of $s$ has been used in the interior.

Stop both incoming edges at $a=s$. The retained rectangle
construction applies with the data just verified. For each
fixed $s_+$ strictly between its two end values the vertical
slice starts above $s$. It cannot reach the top at a value
at least $s$, since the top left corner already has value
$s$ and $a$ decreases strictly with $s_+$. The slice
therefore ends at exactly one point with $a=s$. These
points and the two endpoints form a single level graph
by the implicit function theorem and the slice description
preceding Lemma~\ref{fw-rest}. Its tangent is non-characteristic
by \eqref{net-speed}. Consistency on common past rectangles
proves the assertion for all $0<s<a_2$.
\end{proof}

\subsection{The vacuum boundary}\label{S66}

\begin{lem}[Uniform limit of the sound-speed levels]\label{fw-vac}
The vacuum boundary of each interaction region is a simple
arc of finite length with two distinct endpoints.
Under the same parametrization, the level curves $a=s$
converge uniformly to the vacuum boundary as $s\downarrow0$,
with an error bounded by $Cs$.
\end{lem}
\begin{proof}
By \eqref{b5}--\eqref{b6} and the connectedness of the
levels, $(a,w_2)$ are coordinates in both interactions.
The chain rule applied to \eqref{b5} gives
\begin{align}\label{b8}
\begin{split}
 \frac{\partial w_1}{\partial w_2}
 &=-\frac{g_\beta\sin\beta+g_\alpha\sin\alpha}
 {g_\beta\cos\beta+g_\alpha\cos\alpha},\\
 \frac{\partial w_1}{\partial a}
 &=\frac{g_\alpha g_\beta\sin(2\delta)}
 {g_\beta\cos\beta+g_\alpha\cos\alpha}.
\end{split}
\end{align}
The angle and coefficient bounds imply
\begin{equation}\label{b10}
 |\partial_{w_2}w_1|+|\partial_aw_1|\le C.
\end{equation}
Let $w_{2,-}(a)$ and $w_{2,+}(a)$ be the two endpoint
values in increasing order. In the first interaction these functions
are continuous and piecewise smooth, with a change of boundary at $a=a_2$.
By \eqref{b5}, on each smooth piece,
\begin{equation}\label{b11}
 |w_{2,-}'(a)|+|w_{2,+}'(a)|\le C.
\end{equation}
Parametrize the levels by
\begin{equation}\label{b12}
 w_2(a,\varsigma)=(1-\varsigma)w_{2,-}(a)
 +\varsigma w_{2,+}(a),\qquad 0\le\varsigma\le1.
\end{equation}
The chain rule and \eqref{b10}--\eqref{b12} give
$|\partial_a\boldsymbol w(a,\varsigma)|\le C$ and
$|\partial_\varsigma\boldsymbol w(a,\varsigma)|\le Ca_1$
on each smooth piece, since the endpoint separation in $w_2$
is at most $Ca_1$. The bounds integrate across $a=a_2$ by continuity. Hence there exists a Lipschitz
limit $\boldsymbol w(0,\varsigma)$ with
\begin{equation}\label{b14}
 |\boldsymbol w(a,\varsigma)-\boldsymbol w(0,\varsigma)|\le Ca.
\end{equation}
The endpoint states are distinct by Lemmas~\ref{fw-rest}
and~\ref{fw-simple}. By \eqref{b10}, their first components
differ by at most $C|w_{2,+}(a)-w_{2,-}(a)|$.
Passing to the limit shows $w_{2,+}(0)>w_{2,-}(0)$.
Thus \eqref{b12} implies that $w_2(0,\varsigma)$ is strictly
increasing, so the limiting state arc is simple.

Since $h=1+O(\varepsilon a^2)$ and
$|\boldsymbol x-\boldsymbol u|\le Ca$,
\begin{equation}\label{b15}
 \left|\boldsymbol x(a,\varsigma)-
 \frac{\boldsymbol w(a,\varsigma)}
 {\sqrt{1+\varepsilon|\boldsymbol w(a,\varsigma)|^2}}\right|
 \le Ca.
\end{equation}
By \eqref{b14} and the Lipschitz radial map \eqref{c3},
\begin{equation}\label{b16}
 |\boldsymbol x(a,\varsigma)-\boldsymbol x(0,\varsigma)|\le Ca,
\end{equation}
where $\boldsymbol x(0,\varsigma)$ is the image of
$\boldsymbol w(0,\varsigma)$ under \eqref{c3}. The map is
injective, so the physical boundary is also a simple
Lipschitz arc with distinct endpoints.
\end{proof}

\begin{lem}[The closed vacuum boundary]\label{fw-ring}
The four vacuum arcs join to form a simple closed curve of finite
length enclosing the origin.
\end{lem}
\begin{proof}
By Lemma~\ref{fw-vac}, each interaction region has a simple
rectifiable vacuum arc. In view of the injective radial
map \eqref{c3}, we establish the separation properties
in the $(w_1,w_2)$-plane.

\paragraph{Step 1. The two opposite vacuum arcs of the first
interactions do not intersect.}
We work in the symmetry coordinates of the first interaction and
first show that $\delta$ stays strictly below $\theta$ when $a$ is
sufficiently small. Keeping the coarse estimates in
Lemma~\ref{fw-bar} fixed, take any sufficiently small $m>0$.
Apply the incoming comparison of Lemma~\ref{fw-in} again
with $\eta_0<m/4$. Thus on the incoming edges
$2\delta-\theta>2\theta_s-\theta-m/2$ and
$2\delta-\theta\le\theta$. After decreasing $\nu$, the
corrected angles start strictly inside the comparison interval
of Lemma~\ref{fw-bar} with this new $m$. Repeating only
the angular comparison, without changing the coarse derivative
bounds, gives
\begin{equation}\label{fw-ring-angle}
 \alpha\leq\theta+2m,\qquad -\beta\leq\theta+2m,
\end{equation}
provided that $\nu$ is sufficiently small.

Set $d_*=(\theta+\theta_s)/2$. By the expression for $A_{++}$ in \eqref{c1}, we find by $d_*>\theta_s$ that there exists
a constant $c_1>0$ such that
\[
 A_{++}\geq c_1\qquad\text{for}\qquad d_*\leq\delta\leq D
\]
for sufficiently small $\nu$.
From \eqref{fw-angle-plus-rel} and the lower derivative
bound in Lemma~\ref{fw-bar}, we obtain
\begin{equation}\label{fw-ring-delta-der}
 \left|a\frac{\bar\partial^+\delta}{\bar\partial^+a}\right|
 \leq C.
\end{equation}

Choose $\ell_0>0$ such that
$C\ell_0<(\theta-d_*)/4$. By Lemma~\ref{fw-in}, there exists a
constant $s_1\in(0,1)$ such that $\delta\leq d_*$ on the incoming
characteristics whenever $a\leq s_1a_1$. Let
$s_0=s_1e^{-\ell_0}$ and choose
\[
 0<\eta_1<\min\left\{\frac{\theta-d_*}{4},
                         \frac{c_1\ell_0}{8}\right\}.
\]
We claim that
\begin{equation}\label{fw-ring-improved-delta}
 \delta<\theta-\eta_1\qquad\text{for}\qquad 0<a\leq s_0a_1.
\end{equation}
Suppose otherwise that $\delta\geq\theta-\eta_1$ at some point
with $a\leq s_0a_1$. Along the backward $\Lambda_+$-characteristic
starting from this point, $a$ increases. By
\eqref{fw-ring-delta-der}, before the sound speed reaches
$ae^{\ell_0}$, the variation of $\delta$ is at most $C\ell_0$.
Hence
\[
 \delta\geq\theta-\eta_1-C\ell_0>d_*.
\]
This characteristic cannot meet an incoming characteristic before
reaching $ae^{\ell_0}$, because $\delta\leq d_*$ on the incoming
characteristics for $a\leq s_1a_1$. By the continuation result
and the characteristic geometry in Lemma~\ref{fw-rest}, it
therefore reaches the level $ae^{\ell_0}$.
Along this characteristic, we have
\[
 a\frac{\bar\partial^+\alpha}{\bar\partial^+a}
 =A_{++}\geq c_1.
\]
At the starting point, it follows from \eqref{fw-ring-angle} that
$\alpha=2\delta+\beta\geq\theta-2\eta_1-2m$. Therefore,
integration along the characteristic gives
\[
 \begin{aligned}
 \alpha\big|_{ae^{\ell_0}}
 &\geq\theta-2\eta_1-2m+
             c_1\int_a^{ae^{\ell_0}}\frac{d\widetilde a}{\widetilde a}\\
 &=\theta-2\eta_1-2m+c_1\ell_0
 >\theta+2m
 \end{aligned}
\]
for $2\eta_1+4m<c_1\ell_0$. This contradicts
\eqref{fw-ring-angle}. Thus we obtain \eqref{fw-ring-improved-delta}.
Notice that $s_0$ and $\eta_1$ have been fixed using the coarse
estimates before the final choice of $m$.

To show that $w_1>0$ on the entire first vacuum arc,
use \eqref{b8} and $g_\alpha,g_\beta=1/\kappa+O(\nu)$
to obtain
\[
 \left.\frac{\partial w_1}{\partial a}\right|_{w_2}
 =\frac{\sin\delta}{\kappa\cos((\alpha+\beta)/2)}+O(\nu).
\]
On the other hand, \eqref{fw-ring-angle} implies that
\[
 \delta+\left|\frac{\alpha+\beta}{2}\right|
 =\max\{\alpha,-\beta\}\leq\theta+2m<\frac\pi2.
\]
Consequently,
\[
 \left.\frac{\partial w_1}{\partial a}\right|_{w_2}
 \leq\frac{\sin\delta}{\kappa\cos(\theta+2m-\delta)}+C\nu.
\]
Noting that
\[
 \frac{d}{d\delta}
 \left(\frac{\sin\delta}{\cos(\theta+2m-\delta)}\right)
 =\frac{\cos(\theta+2m)}{\cos^2(\theta+2m-\delta)}>0,
\]
we obtain from \eqref{fw-ring-angle} and
\eqref{fw-ring-improved-delta} that
\begin{equation}\label{fw-ring-wa}
 \begin{aligned}
 \left.\frac{\partial w_1}{\partial a}\right|_{w_2}
 &\leq\frac{\sin\theta}{\kappa}+C(m+\nu),
                      &&0<a\leq a_1,\\[4pt]
 \left.\frac{\partial w_1}{\partial a}\right|_{w_2}
 &\leq\frac{\sin\theta}{\kappa}-c_2,
                      &&0<a\leq s_0a_1,
 \end{aligned}
\end{equation}
where $c_2>0$ is independent of sufficiently small $m$ and $\nu$.
Here the second inequality follows from
\[
 \frac{\sin(\theta-\eta_1)}{\cos\eta_1}
 =\sin\theta-\cos\theta\tan\eta_1<\sin\theta.
\]

Recall that $w_1(b)=0$ and $w_2(b)=\sqrt{2}L$. On $k_1$, the
characteristic state relations give
\[
 \frac{dw_1}{da}=g_\alpha\sin\theta,\qquad
 \frac{dw_2}{da}=-g_\alpha\cos\theta.
\]
On $\widetilde{bd}$, we have
\[
 \frac{dw_1}{da}=-g_\beta\sin\beta,\qquad
 \frac{dw_2}{da}=g_\beta\cos\beta.
\]
By Lemma~\ref{fw-window}, we may take $r$ and $\nu$ sufficiently
small so that $\beta\geq\beta_0/2>0$ on $\widetilde{bd}$. Integration from
$b$ to $d$ yields
\begin{equation}\label{fw-ring-end}
 \begin{aligned}
 w_1(d)&=\int_0^{a_2}g_\beta\sin\beta\,da\geq \underline{c}a_2,\\
 0<w_2(b)-w_2(d)&=\int_0^{a_2}g_\beta\cos\beta\,da\leq Ca_2.
 \end{aligned}
\end{equation}
In particular, $w_2(d)>0$ for sufficiently small $r$ and $\nu$,
by the matching formula for $L$.

By symmetry, it suffices to consider the part of the vacuum arc
where $0\leq w_2\leq w_2(d)$. For each fixed $w_2$ in this interval,
let $a_{\rm in}$ be the sound speed at the point on $k_1$ having
the same value of $w_2$. Since $w_2$ increases strictly from $P$ to
$b$ and decreases along $\widetilde{bd}$ from $b$ to $d$, the monotonicity of
$w_2$ on each level and reflection imply that this value of $w_2$
belongs to every sound-speed level with $0<a\leq a_{\rm in}$.
Integrating along $k_1$ yields
\[
 \begin{aligned}
 w_1(a_{\rm in},w_2)
 &=\int_{a_2}^{a_{\rm in}}g_\alpha\sin\theta\,da
 \geq\left(\frac{\sin\theta}{\kappa}-C\nu\right)
                                      (a_{\rm in}-a_2).
 \end{aligned}
\]
Then, integrating \eqref{fw-ring-wa} from $a=a_{\rm in}$ to
$a=0$ at fixed $w_2$ and using the convergence in
Lemma~\ref{fw-vac}, we obtain
\[
 \begin{aligned}
 w_1(0,w_2)
 &=w_1(a_{\rm in},w_2)
    -\int_0^{a_{\rm in}}
               \left.\frac{\partial w_1}{\partial a}\right|_{w_2}da\\
 &\geq-\frac{\sin\theta}{\kappa}a_2-C(m+\nu)a_{\rm in}
             +c_2\min\{a_{\rm in},s_0a_1\}.
 \end{aligned}
\]
Since $a_{\rm in}\leq a_1$, we have
$\min\{a_{\rm in},s_0a_1\}\geq s_0a_{\rm in}$. Taking $m$ and
$\nu$ sufficiently small, we arrive at
\begin{equation}\label{fw-ring-longitudinal}
 w_1(0,w_2)\geq\frac{c_2s_0}{2}a_{\rm in}
                         -\frac{\sin\theta}{\kappa}a_2.
\end{equation}

We now consider two cases.

\smallskip
\noindent\textit{Case 1: $a_{\rm in}\geq \mathfrak{C}a_2$.}
Choose a fixed constant $\mathfrak{C}\geq4\sin\theta/(\kappa c_2s_0)$.
It follows immediately from \eqref{fw-ring-longitudinal} that
\[
 w_1(0,w_2)\geq\frac{\sin\theta}{\kappa}a_2.
\]

\smallskip
\noindent\textit{Case 2: $a_{\rm in}\leq \mathfrak{C}a_2$.}
In this case, the point under consideration is close to $d$ in
the following sense:
\[
 \begin{aligned}
 0\leq w_2(d)-w_2
 &\leq w_2(b)-w_2
 =\int_{a_2}^{a_{\rm in}}g_\alpha\cos\theta\,da
 \leq C\mathfrak{C}a_2.
 \end{aligned}
\]
Thus, by Lemma~\ref{fw-window} and the uniform convergence of
the sound-speed levels, the corresponding parts of the
positive sound-speed levels between this point and $\widetilde{bd}$ satisfy
$\alpha\geq\theta/2$ and $\beta\geq\beta_0/2$ for sufficiently
small $a>0$, taking the fixed transverse width in that lemma
larger than the above bound. It follows that
\[
 \left.\frac{\partial w_1}{\partial w_2}\right|_a
 =-\frac{g_\beta\sin\beta+g_\alpha\sin\alpha}
         {g_\beta\cos\beta+g_\alpha\cos\alpha}
 \leq-\underline{c}<0.
\]
Therefore, $w_1$ decreases as $w_2$ increases along these parts of
the sound-speed levels. Letting $a$ tend to zero, we obtain from
\eqref{fw-ring-end} that $w_1(0,w_2)\geq w_1(d)\geq \underline{c}a_2$.

Combining the two cases and using symmetry, we conclude that
$w_1\geq \underline{c}a_2$ on the entire vacuum arc of the first interaction.
By central symmetry, the opposite vacuum arc satisfies
$w_1\leq-\underline{c}a_2$ in the same coordinates. Hence these two vacuum
arcs do not intersect.

\paragraph{Step 2. The two opposite vacuum arcs of the second
interactions do not intersect.}
By Lemma~\ref{fw-rest} and the construction of the simple waves,
the two endpoints of the second-interaction vacuum arc adjacent
to state II are within distance $Ca_2$ of state II in the
$(w_1,w_2)$-plane. Moreover, by Lemma~\ref{fw-vac}, we have
\[
 \left|\left.\frac{\partial w_1}{\partial w_2}\right|_a\right|
 \leq C.
\]
Since $w_2$ varies monotonically along each sound-speed level,
integration and passage to the limit show that the limiting
vacuum arc is a Lipschitz graph with the same bound on its slope.
Therefore, the whole vacuum arc adjacent to state II lies within
a distance $Ca_2$ of state II. Similarly, the opposite vacuum arc
lies within a distance $Ca_2$ of state IV.

Recall that the distance between states II and IV in the
$(w_1,w_2)$-plane is $2\sqrt{2}L$, where
\[
 \frac{L}{a_1}=\frac{1-r}{2\kappa}+O(\nu).
\]
Hence, for sufficiently small $r=a_2/a_1$ and $\nu$, we have
$2\sqrt{2}L>2Ca_2$. It follows that these two vacuum arcs do not
intersect.

\paragraph{Step 3. Two adjacent vacuum arcs meet only at their
common endpoint.}
Consider the first-interaction vacuum arc and the second-interaction
vacuum arc with the common endpoint $d$. Let $e_*$ be the unit
vector making an angle $\pi/2-2\theta_s$ with the positive
$\xi$-axis in the original physical coordinates.

In the symmetry coordinates of the first interaction, $e_*$ makes
an angle $\beta_0$ with the horizontal axis. Thus, using the
formula for $\partial w_1/\partial w_2$ in \eqref{b8}, we have
\[
 \left.\frac{\partial(e_*\cdot\boldsymbol w)}{\partial w_2}\right|_a
 =\frac{g_\beta\sin(\beta_0-\beta)+g_\alpha\sin(\beta_0-\alpha)}
        {g_\beta\cos\beta+g_\alpha\cos\alpha}.
\]
By Lemma~\ref{fw-window}, in the part of the first interaction close
to $\widetilde{bd}$, we have $|\alpha-\theta|+|\beta-\beta_0|<\eta_0$.
Since $\theta-\beta_0=2\theta_s$, it follows that
\[
 \sin(\beta_0-\beta)=O(\eta_0),\qquad
 \sin(\beta_0-\alpha)=-\sin(2\theta_s)+O(\eta_0).
\]
Consequently, for sufficiently small $\eta_0$,
\begin{equation}\label{fw-ring-proj-first}
 \left.\frac{\partial(e_*\cdot\boldsymbol w)}{\partial w_2}
 \right|_a\leq-\underline{c}<0.
\end{equation}

In the symmetry coordinates of the second interaction, the angle of
$e_*$ with the horizontal axis is $-B$, where $B=\pi/4+2\theta_s$.
Therefore,
\[
 \left.\frac{\partial(e_*\cdot\boldsymbol w)}{\partial w_2}\right|_a
 =-\frac{g_\beta\sin(B+\beta)+g_\alpha\sin(B+\alpha)}
         {g_\beta\cos\beta+g_\alpha\cos\alpha}.
\]
By the angle estimates in Lemma~\ref{fw-second}, taking $\nu$
sufficiently small relative to its angular margin $m$, we have
\[
 \begin{aligned}
 2\theta_s-Cm&\leq B+\alpha\leq 2B+Cm,\\
 -Cm&\leq B+\beta\leq 2B-2\theta_s+Cm.
 \end{aligned}
\]
Since $2B<\pi$, for sufficiently small $m$, the first inequality
gives $\sin(B+\alpha)\geq \underline{c}>0$, whereas the second inequality
gives $\sin(B+\beta)\geq-Cm$. Hence, after decreasing $m$ if
necessary, we also have
\begin{equation}\label{fw-ring-proj-second}
 \left.\frac{\partial(e_*\cdot\boldsymbol w)}{\partial w_2}
 \right|_a\leq-\underline{c}<0
\end{equation}
throughout the second interaction.

Notice that, along each sound-speed level in the first interaction,
$w_2$ decreases as we move from $\widetilde{bd}$ into the interaction region.
In the second interaction, $w_2$ increases as we move from $\widetilde{hd}$
into the interaction region. Indeed, by the formula for
$\partial\boldsymbol x/\partial w_2$ in \eqref{c2},
these directions are proportional to
$e_\beta/(\bar\partial^-a)-e_\alpha/(\bar\partial^+a)$ and
$e_\alpha/(\bar\partial^+a)-e_\beta/(\bar\partial^-a)$,
respectively, in the corresponding symmetry coordinates.

Moreover, the points on $\widetilde{bd}$ and $\widetilde{hd}$ with the same sound speed
$a$ have the same state, since they are connected by a
constant-state characteristic in the simple wave. Integrating
\eqref{fw-ring-proj-first} along a sound-speed level of the first
interaction gives
\[
 e_*\cdot(\boldsymbol w-\boldsymbol w|_{bd})
 \geq \underline{c}(w_2|_{\widetilde{bd}}-w_2)
\]
in the region where \eqref{fw-ring-proj-first} holds. Similarly,
integrating \eqref{fw-ring-proj-second} along a sound-speed level
of the second interaction gives
\[
 e_*\cdot(\boldsymbol w-\boldsymbol w|_{\widetilde{hd}})
 \leq-\underline{c}(w_2-w_2|_{hd}).
\]
Letting $a$ tend to zero, we obtain
\[
 e_*\cdot(\boldsymbol w-\boldsymbol w(d))>0
\]
on the part of the first vacuum arc under consideration, except at
$d$, while
\[
 e_*\cdot(\boldsymbol w-\boldsymbol w(d))<0
\]
on the second vacuum arc, except at $d$. These inequalities show
that the two parts lie on opposite sides of the straight line
through $\boldsymbol w(d)$ perpendicular to $e_*$.

It remains to check that no other part of the first vacuum arc
can intersect the second vacuum arc. Indeed, as shown in Step 2,
the whole second vacuum arc lies within a distance $Ca_2$ of state
II and hence within a distance $Ca_2$ of $\boldsymbol w(d)$,
with a possibly larger constant $C$. If a point of the first
vacuum arc belongs to this region, then in its symmetry coordinates
\[
 0\leq w_2(d)-w_2\leq Ca_2.
\]
By the monotonicity of $w_2$ along the vacuum arc, the same
inequality holds for all points between this point and $d$.
Taking the fixed transverse width in Lemma~\ref{fw-window} larger
than this bound, the uniform convergence in Lemma~\ref{fw-vac}
ensures that \eqref{fw-ring-proj-first} applies on the
corresponding positive sound-speed levels for sufficiently small
$a>0$, before passing to the limit.

The preceding two strict inequalities consequently exclude any
intersection other than $d$. By symmetry, the same conclusion
holds for the other three pairs of adjacent vacuum arcs.

\paragraph{Step 4. The four vacuum arcs form a closed curve
enclosing the origin.}
By the previous three steps, the four vacuum arcs in the
$(w_1,w_2)$-plane meet only at their common endpoints.
By the mapping in \eqref{c3}, the vacuum arcs in the
$(\xi,\eta)$-plane still meet at their
common endpoints and have no other intersections.
By Lemma~\ref{fw-vac}, each vacuum arc is simple and has finite
length. Hence the four vacuum arcs together form a simple closed
curve of finite length in the $(\xi,\eta)$-plane.

By Step 1,
the two vacuum arcs of the first interactions lie respectively
in the regions
\[
 \frac{\xi+\eta}{\sqrt{2}}\geq \underline{c}a_2
 \qquad\text{and}\qquad
 \frac{\xi+\eta}{\sqrt{2}}\leq-\underline{c}a_2.
\]
Thus neither of them intersects the straight line $\xi+\eta=0$.

By Step 2, the two vacuum arcs of the second interactions lie
near states II and IV in the $(w_1,w_2)$-plane, respectively.
In particular, for sufficiently small $r$, each of them lies in
the positive longitudinal half-plane of its own symmetry
coordinates and stays away from the origin. By
Lemma~\ref{fw-vac}, $w_2$ varies strictly monotonically along each
of these arcs, and by symmetry their endpoint values of $w_2$
have opposite signs. Thus each of them crosses its positive
symmetry ray exactly once.

By the ray-preserving property of \eqref{c3},
the vacuum arc corresponding to state II
crosses the physical ray
\[
 \xi+\eta=0,\qquad \eta>0
\]
exactly once, while the other three vacuum arcs do not intersect
this ray. The intersection is a crossing, not a tangency: in the
$(w_1,w_2)$-plane the arc is locally a graph over $w_2$, and the
radial map is a homeomorphism on its image.

By the Jordan curve theorem, the part of this ray beyond the
crossing is in the unbounded component of the complement of the
closed curve, whereas the part between the crossing and the
origin is in the bounded component. Since none of the four arcs
contains the origin, the origin lies inside the closed curve.
This completes the proof.
\end{proof}

\subsection{Proof of Theorem~\ref{four-global}}\label{S67}

\begin{lem}[Multiplicity in the similarity plane]\label{fw-degree}
The positive-density regions constructed above cover the exterior of the closed vacuum region exactly once.
\end{lem}
\begin{proof}
We first specify the unbounded pieces in the original
similarity coordinates. Write $\zeta_i=\zeta(a_i)$ for the
upper vertical fan. Then $\zeta_2<\zeta_1$,
$P=(\zeta_1,\zeta_1)$ and $b_1=\zeta_2$.
The upper incoming curve is a graph
$\eta=K_1(\xi)$ on $[\zeta_2,\zeta_1]$, since there
$\xi=\zeta(a)$ and $\zeta'(a)>0$. Use the closed pieces
\[
 \begin{aligned}
 &\xi\ge\zeta_1,\quad\eta\ge\zeta_1
       &&\text{for state I},\\
 &\zeta_2\le\xi\le\zeta_1,\quad\eta\ge K_1(\xi)
       &&\text{for the upper fan}.
 \end{aligned}
\]
The other fans are obtained by the two diagonal reflections
and their composition. In particular, let $b'=(-b_2,-b_1)$
be the reflection of $b$ in $\xi+\eta=0$. The boundary
of state II consists, in order, of the horizontal ray
$\eta=-\zeta_2$, $\xi\le-b_2$, the segments $\widetilde{b'h},\widetilde{hb}$,
and the vertical ray $\xi=\zeta_2$, $\eta\ge b_2$.
To check that this prescription is unambiguous put
$z=\xi+\eta$ and $y_*=\eta-\xi$. From $h$ to $b$
the direction is $e_\beta$ with $\pi/4<\beta<\pi/2$,
so $z$ increases strictly from zero to $b_1+b_2>0$.
Reflection changes $z$ to $-z$ and preserves $y_*$.
The two rays continue these intervals to infinity.
Thus the whole boundary is a single continuous piecewise
linear graph $y_*=H_*(z)$. Use $y_*\ge H_*(z)$ for state II.
States III and IV follow by central symmetry.
For $z\ge b_1+b_2$ the inequality for state II is
$\xi\le\zeta_2$, and for $z\le-(b_1+b_2)$ it is
$\eta\ge-\zeta_2$.

Use a separate copy of each closed gas piece with the
vacuum points omitted. For an interaction use its characteristic
parameter domain, or equivalently its $(a,w_2)$ domain.
For a simple wave use the retained strip of Lemma~\ref{fw-simple}.
Identify corresponding points only on the prescribed common
edges and at their junctions. Along the curved characteristic
edges use equal sound speed, and along a straight common
edge use equal position. These identifications agree at the
endpoints and match both positions and states. Denote the
resulting space by $\mathcal G$ and its position map by $\mathcal P$.
Two labels merely having the same position in the plane
are not identified by this prescription.

\paragraph{Step 1. Local one-to-one property in the similarity plane.}
In the interaction regions, local invertibility follows
from \eqref{b6}. In the simple waves,
$|\partial(\xi,\eta)/\partial(a,l)|=J>0$ by
Lemma~\ref{fw-ray}. The constant-state and planar fan
regions already have physical coordinates.

We next consider the common boundaries of these regions.
Along $\widetilde{bd}$, the direction $e_\beta$ points into the first
interaction region, while the direction $-e_\beta$ points
into the simple wave region. Similarly, along $\widetilde{hd}$, the
direction $-e_\beta$ points into the second interaction
region, while the direction $e_\beta$ points into the
simple wave region.
Since $\widetilde{bd}$ and $\widetilde{hd}$ are $\Lambda_+$-characteristics and
$\sin(\alpha-\beta)>0$, the directions $e_\beta$ and
$-e_\beta$ are transversal to these two boundaries.
Therefore, the two regions connected along each common
boundary lie locally on opposite sides of that boundary.
For the upper fan, the tangent on $k_1$ towards $P$ is
$e_\beta$ in the original frame, where
$\beta=\pi/2-2\delta$ and $\cos\beta>0$.
The upward vector has positive scalar product with $n_\beta$.
The direction into the interaction is $-e_\alpha$, whose
scalar product with $n_\beta$ is $-\sin(2\delta)<0$.
These are opposite sides. Along $\widetilde{hb}$ the state-II side
has positive $n_\beta$ component since
$n_\beta\cdot(-1,1)=\sin\beta+\cos\beta>0$.
The simple wave lies locally on the negative side since
$n_\beta\cdot\boldsymbol x_a=J>0$ and $a$ decreases
from $a_2$. At a fan head or an unperturbed tail the
opposite sides follow directly from the inequalities
defining the pieces. Reflection verifies the remaining edges.

It remains to check the junction points $P,b,h$. At point $P$, the two characteristic directions divide a
neighborhood of $P$ into four parts. In circular order,
these parts belong to state I, one planar rarefaction
wave, the first interaction region, and the other
planar rarefaction wave, respectively.

At point $b$, the four curves leading towards $P$, towards $h$,
towards $d$, and along the unperturbed planar tail have
tangent directions
\[
 e_\beta,\qquad -e_\beta,\qquad
 -e_\alpha,\qquad e_\alpha,
\]
respectively. In the clockwise order
$e_\alpha,e_\beta,-e_\alpha,-e_\beta$, the four parts
belong to the planar rarefaction wave, the first
interaction region, the simple wave region, and state II.

At point $h$, the two straight characteristics leading towards
$b$ and its reflected point have directions $e_\beta$
and $e_\alpha$, respectively, while the two incoming
characteristics of the second interaction have directions
$-e_\alpha$ and $-e_\beta$. The transversality at $h$
follows from $\cos(4\delta_b)>0$. Thus, in a sufficiently
small neighborhood of $h$, state II, the two simple waves,
and the second interaction region occupy four different
parts in their prescribed circular order.

By reflection, the same argument applies to the other
junction points. Consequently, after identifying the
corresponding common boundaries of the constructed
regions, the map into the similarity plane is locally
one-to-one at every positive-density point. In particular,
points on the common boundaries are counted only once.

Since the adjacent regions occupy complementary sides of each common boundary, and the sectors at the junction points occur in the prescribed circular order, the glued neighborhoods are mapped homeomorphically onto neighborhoods of their physical images. Thus the physical mapping is locally open and locally one-to-one at every positive-density point.

\paragraph{Step 2. Unique coverage of the exterior of the vacuum
region.}
Here is the compactness argument for the map $\mathcal P$.
For $s>0$ and $R>0$ consider the part where $a\ge s$
and $|\mathcal P|\le R$. The interaction domains on the layer
are compact directly in $(a,w_2)$ coordinates. Indeed, for
corner sound speed $a_{\rm top}$ the full layer before imposing
the closed position bound is
\[
 s\le a\le a_{\rm top},\qquad
 w_{2,-}(a)\le w_2\le w_{2,+}(a).
\]
The two endpoint functions are continuous by Lemma~\ref{fw-vac},
including at the change of boundary in the first interaction.
At the corner they coincide, and continuity of the position
there follows from the local solution. Restriction to
$|\mathcal P|\le R$ preserves compactness. The simple-wave strips are closed between
continuous end functions on compact intervals, and the
outer pieces just defined are closed in the plane.
Consequently the indicated part is the image of a finite
disjoint union of compact sets under the edge identifications.
On this finite union the equivalence relation is closed:
it consists of the diagonals, the graphs of the finitely
many continuous edge matchings in both directions and the
finite junction identifications. The resulting compact
quotient is Hausdorff. This also separates any two distinct
gas points by taking $s$ smaller and $R$ larger so that
both lie in its relative open part $a>s$, $|\mathcal P|<R$.

If positions stay bounded and $a\to0$, a subsequence
belongs to one fixed kind of patch. The outer pieces have
$a\ge a_2$. In an interaction the uniform convergence of
Lemma~\ref{fw-vac} places all limiting positions on the
vacuum curve. In a simple wave the distance to
$\boldsymbol x_b(a)$ is at most $Ca$, giving the same
conclusion. Hence the inverse image of any compact set
disjoint from the vacuum curve has a positive lower bound
for $a$ and is compact.

Fix a point off the curve. Its fiber is discrete by Step 1
and compact by the preceding argument, hence finite.
Take disjoint inverse neighborhoods of its points and
a closed disc about the point missing the curve.
The portion of the inverse image of this disc outside
the neighborhoods is compact and its image misses the
center. Shrinking the disc avoids that image, and shrinking
again inside all the local images leaves exactly one
inverse in each neighborhood. For an empty fiber the
first shrinking already suffices. The multiplicity is
therefore locally constant on the complement.

For completeness, choose $M$ larger than the absolute
coordinates of the bounded interaction and simple-wave
pieces, the extrema of the four fan edge graphs, and
$|\zeta_i|$. Increase $M$ also to contain the finite
segments of the state boundaries in the square $[-M,M]^2$.
On a horizontal line $\eta>M$, state II occupies
$\xi\le\zeta_2$, the upper fan occupies
$\zeta_2\le\xi\le\zeta_1$, and state I occupies
$\xi\ge\zeta_1$. Indeed the boundary of state II meets
this line only on its vertical ray, with the indicated
side. The two fans along the horizontal half-axes have bounded $\eta$,
the lower fan lies below this line, and state IV lies
below it by the reflected graph description. The common
endpoints have already been identified. By reflection the
same count holds outside each of the other three sides of
the square. This proves multiplicity one far away.
The unbounded component is connected by Lemma~\ref{fw-ring},
so every point of it has precisely one preimage.

\paragraph{Step 3. Absence of positive-density preimages inside
the vacuum region.}
In the symmetry coordinates of the second interaction
adjacent to state II, the same chain rule as in
\eqref{c2}, using \eqref{b5}, gives
\begin{equation}\label{fw-degree-xi-a}
 \left.\frac{\partial\xi}{\partial a}\right|_{w_2}
 =\frac{
 \dfrac{g_\alpha\cos^2\alpha}{\bar\partial^+a}
 +\dfrac{g_\beta\cos^2\beta}{\bar\partial^-a}
 }{g_\alpha\cos\alpha+g_\beta\cos\beta}>0.
\end{equation}
It follows from the Jacobian inequality in Step 1 that
\begin{equation}\label{fw-degree-eta-w2}
 \left.\frac{\partial\eta}{\partial w_2}\right|_\xi
 =
 \frac{\displaystyle
              \frac{\partial(\xi,\eta)}{\partial(a,w_2)}}
      {\displaystyle\left.\frac{\partial\xi}{\partial a}
                                  \right|_{w_2}}>0.
\end{equation}
These inequalities require only $\bar\partial^\pm a>0$
for $a>0$.

By symmetry, $\eta(a,0)=0$. Thus
\eqref{fw-degree-xi-a} implies that $\xi(a,0)>\xi(0,0)$
for $a>0$. By Lemma~\ref{fw-ring}, the positive symmetry
ray intersects the vacuum boundary exactly once, at
$(\xi(0,0),0)$. Therefore the exterior points
$(\xi(a,0),0)$ tend to this point as $a\downarrow0$.
If $(\xi(0,0),0)$ had a positive-density preimage, its
neighborhood would be mapped onto an open neighborhood
of $(\xi(0,0),0)$. The exterior points $(\xi(a,0),0)$
for sufficiently small $a>0$ would then have another
preimage in this neighborhood, with sound speed bounded
away from zero. This contradicts Step 2. Hence
\begin{equation}\label{fw-degree-axis-endpoint}
 (\xi(0,0),0)\text{ has no positive-density preimage.}
\end{equation}

We next show that nearby points on the symmetry ray inside
the vacuum region cannot have preimages in the part of
the second interaction close to $(a,w_2)=(0,0)$. Indeed,
by the nondegeneracy of the limiting vacuum arc and its
symmetry, we can choose small fixed $s>0$ and $c_3>0$
so that $0\leq a\leq s$, $|w_2|\leq c_3a_2$ is contained
in the $(a,w_2)$ coordinates of this interaction and its
vacuum limit. Since $\xi(s,0)>\xi(0,0)$, we may further
choose $c_3$ so that
\begin{equation}\label{fw-degree-upper-section}
 \xi(s,w_2)>\xi(0,0),\qquad |w_2|\leq c_3a_2.
\end{equation}
Consider a point $(\xi,0)$ with $0<\xi<\xi(0,0)$ close to
$(\xi(0,0),0)$. Suppose it has a preimage with
$0<a\leq s$ and $|w_2|<c_3a_2$. Since
$\xi(a,0)>\xi(0,0)$, we must have $w_2\neq0$. By
reflection, we may assume $w_2>0$.
Along the curve of fixed $\xi$, we decrease $w_2$.
By \eqref{fw-degree-xi-a}, $a$ is uniquely determined by
$w_2$ whenever $\xi(0,w_2)<\xi<\xi(s,w_2)$.
By \eqref{fw-degree-upper-section}, this curve cannot
meet $a=s$; it also cannot meet $w_2=0$, since
$\xi(0,0)>\xi$. More precisely, the interval of admissible
positive $w_2$ values containing the assumed preimage has
a strictly positive left endpoint, where $\xi(0,w_2)=\xi$.
The strict monotonicity in $a$ and continuity at $a=0$
show that the curve reaches $a=0$ at this endpoint.

However, thanks to \eqref{c3}, we know on the vacuum boundary,
\[
 \eta(0,w_2)=
 \frac{w_2}{\sqrt{1+\varepsilon|\boldsymbol w(0,w_2)|^2}}>0
 \qquad (w_2>0).
\]
By \eqref{fw-degree-eta-w2}, $\eta$ increases as $w_2$
increases on the fixed-$\xi$ curve. Thus the assumed
preimage must satisfy $\eta>0$, contrary to $\eta=0$.
This proves the claim.

Suppose now that some point inside the vacuum region has a
positive-density preimage. Since the interior of the vacuum
curve is connected and the number of preimages is locally
constant by Step 2, every interior point has a positive-density
preimage. In particular, choose points $(\xi_j,0)$ inside
the vacuum region on the positive symmetry ray such that
$\xi_j\to\xi(0,0)$, and choose one preimage for each of them.

If a subsequence of these preimages had sound speeds bounded
away from zero, it would converge, after a further
subsequence, to a positive-density preimage of
$(\xi(0,0),0)$, contradicting
\eqref{fw-degree-axis-endpoint}. Hence their sound speeds
tend to zero. Since $(\xi(0,0),0)$ belongs only to the
interior of the second-interaction vacuum arc, the uniform
convergence in Lemma~\ref{fw-vac} and the separation of the
vacuum arcs in Lemma~\ref{fw-ring} imply that these
preimages must approach $(a,w_2)=(0,0)$ in this interaction.
Indeed, no other vacuum arc or simple-wave endpoint contains
$(\xi(0,0),0)$, and $w_2$ is one-to-one along this vacuum
arc.
For sufficiently large $j$, these preimages therefore lie
in $0<a\leq s$, $|w_2|<c_3a_2$. This contradicts the
claim above. Hence no point inside the vacuum region has a
positive-density preimage.

Finally, no point on the vacuum boundary can have a
positive-density preimage either. Otherwise, the local
openness established in Step 1 would imply that some point
inside the vacuum region also has a positive-density
preimage.

Combining the above conclusions, we obtain the desired result.
\end{proof}

Next we complete the proof of Theorem~\ref{four-global}.

\begin{proof}[\textbf{Proof of Theorem~\ref{four-global}}]
The proof is divided into two steps.

\paragraph{Step 1. The choice of the constants.}
We first explain how to choose the small constants in the
preceding lemmas. For fixed $\gamma$, we use the estimates
for the first interaction to determine the transversal
intersection at $h$ and the constant $\mu>0$ in the lower
bound $\mu a$ for the distance to the sonic point.
We then choose the angle and derivative bounds for the
second interaction, together with the corresponding
bounds required for the first interaction in
Lemma~\ref{fw-second}. Next, we fix the constants in
Lemma~\ref{fw-ring} and choose the angle bound in
Lemma~\ref{fw-window} so that it holds throughout the
required region of width $\mathfrak{C}a_2$.

After fixing all these constants, we take $r_*>0$
sufficiently small to ensure that the incoming half-angle
reaches the required bound $d_*$ before the sound speed
decreases to $a_2$, the two outgoing terminal states
remain separated, and the region required in
Lemma~\ref{fw-window} is sufficiently large.
For each fixed $r\in(0,r_*)$, we take $\nu$ sufficiently
small so that all the preceding estimates for the
relativistic Euler equations hold simultaneously.
Notice that no further restriction on $\nu$ is needed
when the sound speed tends to zero.

By Lemma~\ref{fw-ring}, the four vacuum arcs form a
simple closed curve enclosing the origin.
By Lemma~\ref{fw-degree}, the constructed positive-density
regions cover the exterior of this curve exactly once.

\paragraph{Step 2. Verification of the weak formulation and
the initial data.}
Finally, we show that the solution constructed above is a global
weak solution of the relativistic Euler equations.
For convenience, we write \eqref{1.1} in the conservation form
\[
 \partial_t\mathcal{Q}+\sum_{j=1}^2\partial_j\mathcal{F}_j=0,
\]
where
\[
 \begin{aligned}
 \mathcal{Q}&=\left(
 (\rho+\varepsilon p)\Gamma^2-\varepsilon p,\,
 (\rho+\varepsilon p)\Gamma^2\boldsymbol u
 \right),\\
 \mathcal{F}_j&=\left(
 (\rho+\varepsilon p)\Gamma^2u_j,\,
 (\rho+\varepsilon p)\Gamma^2\boldsymbol u u_j+pe_j
 \right),
 \end{aligned}
\]
where $u_1=u$, $u_2=v$, and
$e_1=(1,0)$, $e_2=(0,1)$. In the closed vacuum region,
we set $\mathcal{Q}=\mathcal{F}_j=0$.

\paragraph{The conservation laws in the gas region.}
In each open gas region, the constructed solution satisfies
\eqref{1.1}. Moreover, the states on the two sides of every
common boundary are equal. Hence
\[
 [\mathcal{Q}]=0,\qquad [\mathcal{F}_j]=0.
\]
Therefore, when we integrate the conservation laws over
the individual regions and add the resulting identities
together, the boundary integrals along their common
boundaries cancel each other.

For the finitely many junction points, we remove
discs of radius $b$ in the similarity plane.
Since $\mathcal Q$ and $\mathcal F_j$ are bounded,
the corresponding boundary integrals on any
fixed time interval $[\mathfrak{t},T]$, with $\mathfrak{t}>0$,
are bounded by $Cb$ and hence tend to zero
as $b\to0$. Thus we conclude that the conservation
laws hold in the whole gas region in the sense of
distributions.

\paragraph{The conservation laws across
the vacuum boundary.}
Let $\partial\mathcal V$ denote the closed vacuum boundary
in the similarity plane. Since the velocity and the
Lorentz factor are bounded and $p=\rho^\gamma/\gamma$,
we have
\[
 |\mathcal{Q}|+\sum_{j=1}^2|\mathcal{F}_j|\leq C\rho.
\]
By the compactness argument in Lemma~\ref{fw-degree}
and the fact that no point on the vacuum boundary
has a positive-density preimage, $\rho$ tends to
zero uniformly as the vacuum boundary is approached
from the gas region. Consequently,
\[
 \mathcal{Q}\to0,\qquad \mathcal{F}_j\to0
\]
uniformly near the vacuum boundary.

To show that the extension of the solution by zero
still satisfies the conservation laws, we first consider
test functions vanishing near the vacuum boundary.
Recall that $\partial\mathcal V$ is a closed curve of
finite length. By covering this curve with $O(1/b)$
discs of radius $3b$, we see that the area of its
$2b$-neighborhood in the similarity plane is bounded
by $Cb$. Moreover, in this neighborhood, we have
\[
 |\mathcal{Q}|+\sum_{j=1}^2|\mathcal{F}_j|\leq\Theta(b),
 \qquad \Theta(b)\to0\quad\text{as }b\to0.
\]

Let $\varphi_b$ be a cutoff function in the similarity
plane such that
\[
 \varphi_b(\xi,\eta)=
 \begin{cases}
 0,
 &\operatorname{dist}((\xi,\eta),\partial\mathcal V)
 \leq b,\\[3pt]
 1,
 &\operatorname{dist}((\xi,\eta),\partial\mathcal V)
 \geq2b,
 \end{cases}
\]
with $0\leq\varphi_b\leq1$ and
\[
 |\nabla_{\xi,\eta}\varphi_b|\leq\frac{C}{b}.
\]
For any smooth test function $\psi$ with compact
support in a positive time interval $[\mathfrak{t},T]$, we use
\[
 \psi(t,x,y)\varphi_b(x/t,y/t)
\]
as a test function in the conservation laws away from
the vacuum boundary. This Lipschitz test function is
justified by smooth approximation.

Since $\xi=x/t$, $\eta=y/t$ and $(\xi,\eta)$ stays bounded on the support of the
derivatives of $\varphi_b$, we obtain
\[
 \left|\partial_t\varphi_b(x/t,y/t)\right|
 +\left|\partial_x\varphi_b(x/t,y/t)\right|
 +\left|\partial_y\varphi_b(x/t,y/t)\right|
 \leq\frac{C}{tb}.
\]
Moreover, using $dx\,dy=t^2\,d\xi\,d\eta$
and the fact that the area of the $2b$-neighborhood
of $\partial\mathcal V$ is bounded by $Cb$, we see
that the additional integrals arising from differentiating
the cutoff function are bounded by
\[
 \begin{aligned}
 &C\|\psi\|_\infty
 \int_{\mathfrak{t}}^T
 \Theta(b)\frac{1}{tb}\,t^2b\,dt=
 C\|\psi\|_\infty\Theta(b)
 \int_{\mathfrak{t}}^T t\,dt
 \longrightarrow0
 \end{aligned}
\]
as $b$ tends to zero.
Letting $b\to0$, we obtain
\[
 \int_0^\infty\int_{\mathbb R^2}
 \left(
 \mathcal{Q}\cdot\partial_t\psi
 +\sum_{j=1}^2\mathcal{F}_j\cdot\partial_j\psi
 \right)\,dx\,dy\,dt=0
\]
for every
$\psi\in C_c^\infty((0,\infty)\times\mathbb R^2;
\mathbb R^3)$.
Thus the solution satisfies the conservation laws in
the whole space, including the vacuum region and its
boundary.

\paragraph{Verification of the initial data.}
It remains to show that the constructed solution
satisfies the prescribed Riemann initial data.

Since the interaction regions, the simple waves and the central vacuum
are contained in a bounded region of the similarity
plane, their total area in the physical plane is bounded
by $Ct^2$.
Outside this region, the solution differs from the initial
state only in four strips along the initial dividing rays.
Since the speeds of the planar rarefaction waves are
bounded, the widths of these strips are bounded by $Ct$.
Therefore, in any fixed disc $B_R$, the area of the region
where the solution differs from the initial state is
bounded by $C(Rt+t^2)$.
Since $\mathcal{Q}$ is bounded, we obtain
\[
 \|\mathcal{Q}(t)-\mathcal{Q}(0)\|_{L^1(B_R)}
 \leq C(Rt+t^2)\longrightarrow0
 \qquad\text{as }t\downarrow0.
\]
Hence the constructed solution attains the initial data
in $L^1_{\rm loc}(\mathbb R^2)$.

Using a smooth time cutoff increasing from zero to one
on $(b,2b)$ in the preceding weak formulation, and
letting $b$ tend to zero, we obtain from the strong
convergence to the initial data that
\[
 \begin{aligned}
 &\int_0^\infty\int_{\mathbb R^2}
 \left(
 \mathcal{Q}\cdot\partial_t\psi
 +\sum_{j=1}^2\mathcal{F}_j\cdot\partial_j\psi
 \right)\,dx\,dy\,dt+
 \int_{\mathbb R^2}
 \mathcal{Q}(0)\cdot\psi(0)\,dx\,dy=0
 \end{aligned}
\]
for every
$\psi\in C_c^\infty([0,\infty)\times\mathbb R^2;
\mathbb R^3)$.
This proves that the constructed self-similar solution
is a global weak solution of the relativistic Euler
equations with the prescribed four-state Riemann initial
data. The proof of Theorem \ref{four-global} is complete.
\end{proof}

\section*{Data Availability Statement}
No data were used for the research described in the paper.

\section*{Statements and Declarations}

The authors declare that they have no conflict of interest.

\section*{Acknowledgements}

\begingroup\emergencystretch=3em Y. Hu was partially supported by the Natural Science Foundation of Zhejiang Province of China (LMS25A010014) and the National Natural Science Foundation of China (12171130). Y. Zhang was partially supported by the Guangxi Natural Science Foundation (2026GXNSFFA00640002,
2024GXNSFDA010071), the National Natural Science Foundation of China (12271114), and the Key Laboratory of Mathematical Model and Application (Guangxi Normal University), Education Department of
Guangxi Zhuang Autonomous Region.\par\endgroup

\section*{AI use declaration}

The authors acknowledge the use of generative AI tools in
developing and checking mathematical arguments and in drafting and revising the
manuscript. The authors take full responsibility for the mathematical content.

\end{document}